\pdfoutput=1
\documentclass[11pt,oneside,reqno]{amsart}

\usepackage[a4paper,total={450pt,675pt}]{geometry}
\usepackage[T1]{fontenc}
\usepackage[utf8]{inputenc}
\usepackage{lmodern}
\usepackage[american]{babel}
\usepackage{amsmath,amssymb,booktabs,array}
\usepackage[dvipsnames]{xcolor}
\definecolor{LinkColor}{HTML}{344F70}
\usepackage{tikz}
\usepackage{tikz-cd}
\usepackage{enumitem}
\setlist[itemize]{label=\textbullet}
\usepackage[
  colorlinks=true,
  linkcolor=LinkColor,
  citecolor=JungleGreen,
  urlcolor=NavyBlue,
  bookmarksnumbered=true,
  pdftitle={Multiplicity and Stability of Brake Orbits: A Floer-Theoretic Approach via Localization},
  pdfauthor={Ruiliang Gao and Xiaorui Li}]{hyperref}

\makeatletter
\def\@tocline#1#2#3#4#5#6#7{\relax
  \ifnum #1>\c@tocdepth 
  \else
    \par \addpenalty\@secpenalty\addvspace{#2}%
    \begingroup \hyphenpenalty\@M
    \@ifempty{#4}{%
      \@tempdima\csname r@tocindent\number#1\endcsname\relax
    }{%
      \@tempdima#4\relax
    }%
    \parindent\z@ \leftskip#3\relax
    \advance\leftskip\@tempdima\relax
    \rightskip\@pnumwidth plus4em \parfillskip-\@pnumwidth
    #5\leavevmode\hskip-\@tempdima
      \ifcase #1
       \or\or \hskip 2em \or \hskip 2em \else \hskip 3em \fi%
      #6\nobreak\relax
    \dotfill\hbox to\@pnumwidth{\@tocpagenum{#7}}\par
    \nobreak
    \endgroup
  \fi}
\makeatother

\newcommand{\arxivref}[1]{\href{https://arxiv.org/abs/#1}{arXiv:#1}}

\usepackage[fixlanguage]{babelbib}
\selectbiblanguage{american}
\setbibliographyfont{jtitle}{\textup}
\setbibliographyfont{journal}{\emph}
\renewcommand{\btxauthorcolon}{,}

\usepackage[capitalize,nameinlink]{cleveref}
\crefname{section}{Section}{Sections}
\Crefname{section}{Section}{Sections}
\crefname{subsection}{Section}{Sections}
\Crefname{subsection}{Section}{Sections}
\crefname{subsubsection}{Subsection}{Subsections}
\Crefname{subsubsection}{Subsection}{Subsections}
\crefname{appendix}{Appendix}{Appendices}
\Crefname{appendix}{Appendix}{Appendices}
\crefname{theorem}{Theorem}{Theorems}
\Crefname{theorem}{Theorem}{Theorems}
\crefname{lemma}{Lemma}{Lemmas}
\Crefname{lemma}{Lemma}{Lemmas}
\crefname{proposition}{Proposition}{Propositions}
\Crefname{proposition}{Proposition}{Propositions}
\crefname{corollary}{Corollary}{Corollaries}
\Crefname{corollary}{Corollary}{Corollaries}
\crefname{remark}{Remark}{Remarks}
\Crefname{remark}{Remark}{Remarks}
\crefname{definition}{Definition}{Definitions}
\Crefname{definition}{Definition}{Definitions}
\crefname{example}{Example}{Examples}
\Crefname{example}{Example}{Examples}
\crefname{mainresult}{Theorem}{Theorems}
\Crefname{mainresult}{Theorem}{Theorems}

\newtheorem{mainresult}{Theorem}

\newtheorem{theorem}{Theorem}[section]
\newtheorem{corollary}[theorem]{Corollary}
\newtheorem{lemma}[theorem]{Lemma}
\newtheorem{proposition}[theorem]{Proposition}
\theoremstyle{definition}
\newtheorem{remark}[theorem]{Remark}
\newtheorem{definition}[theorem]{Definition}

\newtheorem*{conjecture}{Conjecture}
\numberwithin{equation}{section}

\newcommand{\R}{\mathbb R}
\newcommand{\C}{\mathbb C}
\newcommand{\Z}{\mathbb Z}
\newcommand{\N}{\mathbb N}

\newcommand{\CZ}{\mathrm{CZ}}
\newcommand{\F}{\mathbb F_2}
\newcommand{\HW}{\mathrm{HW}}
\newcommand{\HF}{\mathrm{HF}}
\newcommand{\RS}{\mathrm{RS}}
\newcommand{\Fix}{\operatorname{Fix}}
\newcommand{\A}{\mathcal A}
\newcommand{\loc}{\mathrm{loc}}
\newcommand{\fix}{\mathrm{fix}}
\newcommand{\Hom}{\operatorname{Hom}}
\newcommand{\abs}[1]{\left\lvert#1\right\rvert}
\newcommand{\norm}[1]{\left\lVert#1\right\rVert}
\newcommand{\step}[2]{\par\smallskip\noindent\textit{Step #1. #2.}\enspace}

\makeatletter
\newcommand{\aideclarationheading}{\@startsection{section}{2}%
  \z@{.5\linespacing\@plus.7\linespacing}{-.5em}%
  {\normalfont\bfseries}}
\makeatother
\allowdisplaybreaks[2]

\begin{document}
\begin{sloppypar}
\title[Multiplicity and stability of brake orbits]{Multiplicity and Stability of Brake Orbits:\\ A Floer-Theoretic Approach via Localization}

\author{Ruiliang Gao}
\address{
\noindent\textsc{Ruiliang Gao:}
\textnormal{\href{mailto:rlgao97@bnu.edu.cn}
{\texttt{rlgao97@bnu.edu.cn}}}\newline
Key Laboratory of Mathematics and Complex Systems
(Ministry of Education)\newline
School of Mathematical Sciences, Beijing Normal University, China}

\author{Xiaorui Li}
\address{
\noindent\textsc{Xiaorui Li:}
\textnormal{\href{mailto:lixiaorui@sdu.edu.cn}
{\texttt{lixiaorui@sdu.edu.cn}}}\newline
School of Mathematics, Shandong University, China}
\date{}

\begin{abstract}
Let $W\subset\C^n$ be a star-shaped domain invariant under complex conjugation, with real dynamically convex boundary. We prove that $\partial W$ carries at least three prime brake orbits for $n\ge3$, without assuming nondegeneracy or central symmetry. In ambient dimension six, this establishes the lower bound predicted by the Seifert conjecture. If all Reeb chords are nondegenerate, we obtain at least $n$ prime brake orbits and an exact counting formula in the finite case. We also study how finiteness constrains the stability of brake orbits. Without any nondegeneracy assumption, we prove that if there are finitely many prime brake orbits, none is hyperbolic and at least two are irrationally elliptic. The proofs use rank-one filtered wrapped Floer homology over $\F$, a transfer of specified local classes under halving via Seidel--Smith localization, and common index jump theory.
\end{abstract}


\makeatletter
\@namedef{subjclassname@2020}{\textnormal{2020}
    \textit{Mathematics Subject Classification}}
\makeatother

\maketitle
\begingroup
\hypersetup{linkcolor=NavyBlue}
\tableofcontents
\clearpage
\endgroup

\section{Introduction}\label{sec:intro}
\subsection{Setup and background}\label{subsec:setup}
Let $W\subset\C^n$, $n\ge2$, be a \emph{real star-shaped domain}, i.e., a compact domain with smooth boundary, strictly star-shaped about the origin and invariant under $\rho(z):=\bar z$. Put
\[
 Y:=\partial W,\qquad
 \lambda:=\tfrac12\textstyle\sum_j(x_j\,\mathrm{d}y_j-y_j\,\mathrm{d}x_j),
 \qquad \omega:=\mathrm{d}\lambda,\qquad \alpha:=\lambda|_Y.
\]
The real locus $L:=W\cap\R^n$ is an exact Lagrangian disk with Legendrian boundary $\Lambda:=\partial L$.
Let $R_\alpha$ be the Reeb vector field of $\alpha$ and $\varphi_\alpha^t$ its flow.
Since $\rho^*\alpha=-\alpha$, the Reeb flow is \emph{reversible} with respect to $\rho$, i.e.,
\[
 \rho\varphi_\alpha^t=\varphi_\alpha^{-t}\rho.
\]

A Reeb chord $c:[0,T]\to Y$ from $\Lambda$ to itself has action
$\A(c):=\int_c\alpha=T$. By reversibility, $c$ extends to a
$2T$-periodic Reeb orbit $y$ by setting
\begin{equation}\label{eq:chord-doubling}
 y(T+t):=\rho(c(T-t)),\qquad 0\le t\le T.
\end{equation}
The resulting orbit satisfies $y(-t)=\rho(y(t))$ and is called a
\emph{brake orbit}.
We view $c^2$ as a doubled Reeb chord for Lagrangian indices and local
wrapped Floer homology (see \cref{subsec:action-window}), and as the
closed orbit $y$ for periodic indices.
A brake orbit is prime if its period is minimal, and a Reeb chord is prime
if its double is prime. We count prime brake orbits up to time translation.

A prime brake orbit $\gamma$ of period $T_\gamma$ meets $\Lambda$ at exactly
two real points $p,q$. Let $c_p,c_q$ be the prime Reeb chords starting at
$p,q$, respectively. For either chord $c$, the iterate $c^k$ has the same
initial point as $c$, has duration $ka_\gamma$ with $a_\gamma:=T_\gamma/2$,
and doubles to $\gamma^k$. Time reversal
followed by $\rho$ exchanges $c_p^k,c_q^k$ for odd $k$ and fixes each for even $k$.

Seifert's multiplicity question for natural mechanical systems
\cite{Seifert48} motivates the following conjecture for reversible
Reeb flows.

\begin{conjecture}[Reeb-flow version of the Seifert conjecture]
Let $W\subset\C^n$ be a compact real star-shaped domain.
Then the Reeb flow on $\partial W$ carries at least $n$ prime brake orbits.
\end{conjecture}

In the Hamiltonian setting, much of the work on Seifert's conjecture
has focused on the role of geometric conditions on the energy hypersurface.
Early multiplicity results were obtained under various pinching conditions
by van Groesen \cite{VanGroesen88}, Szulkin \cite{Szulkin89}, and
Ambrosetti, Benci and Long \cite{ABL93}. On centrally symmetric reversible
convex hypersurfaces,
Long, Zhang and Zhu \cite{LZZ06}, Liu and Zhang \cite{LZ}, and Zhang and
Liu \cite{ZL13,ZL14} improved the lower bounds by index iteration.
Liu and Zhang \cite{LZEven} proved the conjectured bound of $n$ in this setting.
For natural mechanical systems, Giamb\`o, Giannoni and Piccione
\cite{GGP15,GGP20} used orthogonal geodesic chords.

In the contact setting, Frauenfelder and Kang \cite{FK16} proved the
two-or-infinity dichotomy
for brake orbits on dynamically convex real star-shaped hypersurfaces in
$\C^2$. Liu and Zhang \cite{LZ19} obtained multiplicity results under
central symmetry and dynamical convexity. Kim, Kim and Kwon \cite{KKK}
introduced equivariant wrapped Floer homology to study brake orbits.
Liu and Xie \cite{LiuXie} proved multiplicity results for brake Reeb
orbits on real prequantization bundles.

\subsection{Main results}
For a Reeb chord $c$, let $i_{L_j}(c)$ and $\nu_{L_j}(c)$ denote its
$L_j$-index and $L_j$-nullity, respectively, for $j=0,1$
(see \cref{subsec:indices}).
Following \cite[Def.~4.4]{KKK}, we call $Y$ \emph{real dynamically convex} if
\[
 i_{L_0}(c),\ i_{L_1}(c)\ge1
\]
for every Reeb chord $c$, including all iterates at both real points.
By \cite{KKK}, every strictly convex $Y$ is real dynamically convex.

\begin{mainresult}\label{thm:three}
Suppose $Y$ is real dynamically convex and $n\ge3$. Then $Y$ carries at least three prime brake orbits.
\end{mainresult}

For $n=3$, \cref{thm:three} proves the conjecture under real dynamical
convexity without any nondegeneracy assumption. This includes the
strictly convex case without central symmetry.

\begin{definition}[Nondegeneracy]\label[definition]{def:nondegeneracy}
A Reeb chord $c:[0,T]\to Y$ from $\Lambda$ to itself is called
\emph{nondegenerate} (or \emph{$L_0$-nondegenerate}) if
\[
 \mathrm{d}(\varphi_\alpha^T)_{c(0)}(T_{c(0)}\Lambda)
 \pitchfork T_{c(T)}\Lambda
 \qquad\text{in }\ker\alpha_{c(T)}
\]
(equivalently, $\nu_{L_0}(c)=0$ in the notation of \cref{subsec:indices}).
A chord $c$ is \emph{$L_1$-nondegenerate} if $\nu_{L_1}(c)=0$.
We call $\alpha$ \emph{$L_0$-nondegenerate} if every Reeb chord,
including every iterate, is nondegenerate.
\end{definition}

\begin{mainresult}\label{thm:transverse}
Suppose $Y$ is real dynamically convex and $\alpha$ is $L_0$-nondegenerate. Then:
\begin{enumerate}[label=\textup{(\roman*)},nosep]
 \item $Y$ carries at least $n$ prime brake orbits.
 \item If the set $\mathcal P$ of prime brake orbits on $Y$ is finite, then
 \begin{equation}\label{eq:transverse-count}
  \#\mathcal P=n+\sum_{\gamma\in\mathcal P}
      \bigl\lvert i_{L_0}(c_p^2)-i_{L_0}(c_q^2)\bigr\rvert,
 \end{equation}
 where $c_p,c_q$ are the two prime Reeb chords of $\gamma$.
\end{enumerate}
\end{mainresult}

Kim, Kim and Kwon \cite{KKK} state the same lower bound under real
dynamical convexity and nondegeneracy of all closed Reeb orbits.
For a brake orbit, nondegeneracy as a closed orbit is equivalent to
both $L_0$- and $L_1$-nondegeneracy of the corresponding chord
\cite[Prop.~4.3]{KKK}. \Cref{thm:transverse}\textup{(i)} requires only $L_0$-nondegeneracy of all
Reeb chords.

When $\mathcal P$ is finite, \eqref{eq:transverse-count} expresses
$\#\mathcal P-n$ as the sum of the \emph{$L_0$-index discrepancies}
of the prime brake orbits, where the discrepancy of $\gamma$ is
\[
 \delta_{L_0}(\gamma):=\bigl\lvert i_{L_0}(c_p^2)-i_{L_0}(c_q^2)\bigr\rvert.
\]
This absolute difference is the same at every even iterate
(see \eqref{eq:evenlower}).
Thus in \cref{thm:transverse}\textup{(ii)}, $\#\mathcal P=n$ precisely when the two
chord indices agree at every even iterate of every prime brake orbit.

The discrepancy $\delta_{L_0}(\gamma)$ can be computed using the H\"ormander
index and expressed by the signature of a symmetric form on the generalized
eigenspaces corresponding to real Floquet multipliers less than $-1$
(see \cref{app:negative}).

\begin{corollary}\label[corollary]{cor:negative-free}
Suppose that $Y$ is real dynamically convex and $\alpha$ is
$L_0$-nondegenerate. If no prime brake orbit has a negative real
Floquet multiplier, then
\[
                         \#\mathcal P\in\{n,\infty\}.
\]
\end{corollary}
\begin{proof}
Suppose that $\mathcal P$ is finite. By the assumption on the Floquet
multipliers, $\delta_{L_0}(\gamma)=0$ for every prime brake orbit $\gamma$
(see \cref{prop:signature-difference}). Hence \eqref{eq:transverse-count}
gives $\#\mathcal P=n$.
\end{proof}

In particular, under real dynamical convexity and $L_0$-nondegeneracy,
\cref{cor:negative-free} gives $\#\mathcal P\in\{n,\infty\}$ whenever
all prime brake orbits are elliptic, since
\cref{rem:exclude-minus-one} rules out the multiplier $-1$.
This observation motivates our study of the stability of brake orbits.

Let $P_\gamma$ denote the restricted linearized return map of a prime
brake orbit $\gamma$. We call $\gamma$ \emph{hyperbolic} if $P_\gamma$
has no eigenvalue on the unit circle and \emph{elliptic} if all its
eigenvalues lie on the unit circle. We call $\gamma$ \emph{irrationally
elliptic} if $P_\gamma$ is symplectically conjugate to a direct sum of
planar rotations through angles $2\pi\alpha_1,\ldots,2\pi\alpha_{n-1}$
with each $\alpha_j\notin\mathbb Q$.

\begin{mainresult}\label{thm:stability}
Suppose $Y$ is real dynamically convex and carries finitely many prime brake orbits. Then:
\begin{enumerate}[label=\textup{(\roman*)},nosep]
 \item None of them is hyperbolic.
 \item At least two of them are irrationally elliptic.
\end{enumerate}
\end{mainresult}

\Cref{thm:stability}\textup{(i)} says equivalently that a single hyperbolic
prime brake orbit forces infinitely many prime brake orbits under real
dynamical convexity. A similar phenomenon has been established for closed
Reeb orbits by \c{C}ineli, Ginzburg, G\"urel and Mazzucchelli
\cite{CGGM} and for geodesic flows on Finsler spheres by
Shelukhin and Zhang \cite{SZ26}.

Li, Liu and Wang \cite{LLW25} obtained two irrationally
elliptic orbits on a dynamically convex star-shaped hypersurface with
exactly $n$ prime closed Reeb orbits. \Cref{thm:stability}\textup{(ii)}
assumes that there are finitely many prime brake orbits and places no
restriction on the number of other prime closed Reeb orbits.
For $n\geq3$, these two finiteness assumptions are genuinely different
(see \cite[Example~1.5]{RankOne}).

As Liu, Long and Zhang point out in their survey \cite{LLZ21},
relatively little is known about the stability of brake orbits
compared with their multiplicity.
Stability criteria for brake orbits have been developed using Morse
index theory \cite{HWY20}, and the stability of certain symmetric
periodic orbits has also been studied in celestial mechanics
\cite{FM,HLOSY25}. A general result in this direction is due to Fan
and Zhang \cite{FZ17}. They proved that if a centrally symmetric
reversible compact convex hypersurface in $\R^{2n\geq6}$ carries
exactly $n$ prime brake orbits, then at least $n-2$ of them have
irrational mean indices. These orbits are therefore non-hyperbolic,
although irrationality of the mean index alone does not imply ellipticity.

\subsection{Outline of the proofs}
Suppose that $Y$ is real dynamically convex and carries finitely many
prime brake orbits. Then all Reeb chords are isolated. A chord is
\emph{visible} if its local wrapped Floer homology over $\F$ is nonzero.
An action or an iterated brake orbit is visible if at least one of its
chords is visible.

The filtered wrapped Floer homology groups $\HW_*^{<\tau}(W,L;\F)$,
$\tau>0$, form a graded persistence module under the maps induced by
inclusions of action sublevels. At every $\tau>0$, the sum of the
dimensions over all degrees is one. Thus exactly
one bar contains $\tau$, and we denote its degree by $d(\tau)$
(\cref{prop:visible}\textup{(i)}).
Each visible action $A$ is carried by a unique visible iterated brake
orbit, and the local homology groups at its two real points have total
rank two (\cref{prop:visible}\textup{(ii)}). At $A$, the incoming bar of degree $d^-$
dies and a new bar of degree $d^+$ is born. We call $\kappa:=d^-+1$
the \emph{killing degree} and $\beta:=d^+$ the \emph{birth degree}. Thus
\[
 d^+-d^-=1+\beta-\kappa.
\]
We call $A$ \emph{pure} if $\beta=\kappa$.

The common index jump theorem (CIJT) gives a common jump $R$ and an
even iteration number $K_\gamma$ for each prime brake orbit $\gamma$ with a visible
iterate. We can choose these iterates so that all the actions
$K_\gamma a_\gamma$ lie in an arbitrarily short window $(C-\eta,C)$.
We call this choice a \emph{CIJT event}.
For either chord $c$ of $\gamma$,
the local homology of $c^{K_\gamma}$ is supported in
the \emph{CIJT interval} $[R-(n-1),R]$ (\cref{cor:cijt}).

We can choose the event so that $d(C-\eta)=R-n$ and $d(C)=R$
(see \cref{lem:window}). Let $A_1<\cdots<A_N$ be the visible actions in the window,
with killing and birth degrees $\kappa_s,\beta_s$ at $A_s$.
Each prime brake orbit contributes at most one visible action to the
window. Summing the degree changes across the window gives
\[
 \#\mathcal P\ge N=n+\sum_{s=1}^{N}(\kappa_s-\beta_s).
\]

To compare the birth and killing degrees, we first observe a difference
between odd and even iterates. Reversal forces every visible odd iterate
to be pure, whereas at even iterates reversal alone need not determine
the birth degree (see \cref{prop:local}\textup{(ii)} and the discussion
in \cref{app:indices}). Since the CIJT selects even iterates, we ask
what information about the birth degree persists under successive
doublings from an odd iterate.

Fix a prime Reeb chord $c$ of $\gamma$. In the finite-slope models of
\cref{subsec:finite-models}, $j_k^*$ restricts functionals on the window
homology at $ka_\gamma$ to the one-dimensional subspace representing
the new bar. Whenever the local cohomology of $c^k$ has rank one,
denote its generator by $e^k$. \mbox{Thus $j_k^*(e^k)\ne0$
implies $\beta=\deg e^k$.} At a visible odd iterate, reversal gives this
nonvanishing for either choice of $c$ (\cref{lem:odd-image}).
To propagate it under doubling, we develop the following
\emph{\mbox{halving transfer}} \mbox{(\cref{prop:halving})}, proved using
Seidel--Smith localization \cite{SS}: if the local cohomology of $c^{2k}$
has rank one (and hence so does that of $c^k$ by \eqref{eq:smith}) and
$\deg e^{2k}$ does not exceed the birth degree at $2ka_\gamma$, then
\begin{equation}\label{eq:intro-transfer}
 j_{2k}^*(e^{2k})=0\quad\Longrightarrow\quad j_k^*(e^k)=0 .
\end{equation}

Under $L_0$-nondegeneracy, the local homology of each chord $c$ has
rank one in degree $i_{L_0}(c)$. For each $\gamma$ we may choose one
of its two prime Reeb chords, say $c$, so that at every even iterate
its $L_0$-index is no larger than that of the other chord
(see \eqref{eq:evenlower}). Hence the degree condition in \eqref{eq:intro-transfer} holds
at every doubling. Starting from the odd part of $K_\gamma$ and
repeatedly applying the contrapositive of \eqref{eq:intro-transfer},
we obtain $\beta_s\le\kappa_s$ (\cref{cor:ordered-birth}).
Each prime brake orbit contributes exactly
once, and $\kappa_s-\beta_s=\delta_{L_0}(\gamma_s)$ for the orbit
$\gamma_s$ contributing $A_s$. This proves \cref{thm:transverse}.

For \cref{thm:three}, we show that the first and last visible actions
in the chosen window are distinct and pure (\cref{prop:edge}\textup{(ii)}).
Each contributes one to the total degree change $n$. For $n\ge3$,
the remaining change $n-2>0$ forces a third visible action.

For \cref{thm:stability}\textup{(i)}, we show that every iterate of a
hyperbolic prime brake orbit is visible and uniformly separated in
action from all other visible actions (\cref{prop:gap}). A sufficiently
short CIJT window containing such an iterate would therefore have only
one visible action, contradicting \cref{prop:edge}\textup{(ii)}.

For \cref{thm:stability}\textup{(ii)}, we choose two CIJT events in which
the same prime brake orbits contribute visible actions in opposite orders
(\cref{lem:reverse-events}). For each orbit exchanging first and last
positions, \eqref{eq:common-iteration} shows that the $L_0$-indices of
two iterates of the same prime chord attain opposite endpoints of the
respective CIJT intervals. Splitting-number estimates show that both
prime brake orbits are irrationally elliptic.


\section{Preliminaries}\label{sec:preliminaries}
\subsection{Indices and iteration theory}\label{subsec:indices}
Let $c:[0,T]\to Y$ be a Reeb chord and put $\xi:=\ker\alpha$.
Choose a capping half-disk in $Y$ bounded by $c$ and a path in $\Lambda$
from $c(T)$ to $c(0)$. Such a capping exists since $\Lambda$ is connected
and $Y$ is simply connected. Choose a symplectic trivialization of
$(\xi,\mathrm{d}\alpha)$ over the half-disk which, along the real
boundary arc, takes the $(+1)$-eigenspace $T\Lambda$ and the
$(-1)$-eigenspace of $\mathrm{d}\rho|_\xi$ to
$L_0:=\R^{n-1}\times\{0\}$ and $L_1:=\{0\}\times\R^{n-1}$, respectively.

Write $\tau_t:\xi_{c(t)}\to\R^{2(n-1)}$ for this trivialization along $c$.
The linearized Reeb flow on $\xi$ determines the symplectic path
\[
 \Phi_c(t):=\tau_t\circ\mathrm{d}(\varphi_\alpha^t)_{c(0)}
 \big|_{\xi_{c(0)}}\circ\tau_0^{-1},\qquad 0\le t\le T.
\]
Writing $\mu_{\RS}$ for the Robbin--Salamon index of a pair of
Lagrangian paths \cite{RS}, we define the $L_j$-nullity and $L_j$-index
of Liu--Zhang \cite{LZ} for $j=0,1$ by
\[
 \nu_{L_j}(c):=\dim\bigl(\Phi_c(T)L_j\cap L_j\bigr),\qquad
 i_{L_j}(c):=\mu_{\RS}(\Phi_c L_j,L_j)-\frac{n-1+\nu_{L_j}(c)}{2}.
\]
Gluing two capping half-disks along $c$ and doubling the resulting
disk by reflection gives a sphere in $Y$. Since $c_1(\xi)$ vanishes on
this sphere, the indices are independent of the capping and the
adapted trivialization (cf.~\cite[Sec.~3.3]{FK16}).

For a closed Reeb orbit $\gamma$, let $\mu_-(\gamma)$ and
$\widehat\mu_{\CZ}(\gamma)$ be the lower and mean Conley--Zehnder
indices of the linearized Reeb flow on $\xi$ in a capping
trivialization. For a Reeb chord $c$, put
$\widehat i_{L_0}(c):=\lim_{k\to\infty}i_{L_0}(c^k)/k$.
For a prime brake orbit $\gamma$ with prime Reeb chords $c_p,c_q$,
the mean index formula of Liu--Zhang \cite{LZ} gives
\[
 \Delta_\gamma:=\widehat i_{L_0}(c_p)=\widehat i_{L_0}(c_q)
           =\tfrac12\widehat\mu_{\CZ}(\gamma).
\]
\par
\noindent By the doubling and brake Bott formulas \cite[Sec.~4]{LZ},
for positive even integers $k,\ell$
and either prime Reeb chord $c$ of $\gamma$,
\begin{equation}\label{eq:even-periodic}
 i_{L_0}(c^k)-i_{L_0}(c^\ell)
 =\frac12\bigl(\mu_-(\gamma^k)-\mu_-(\gamma^\ell)\bigr).
\end{equation}
Comparing $c_p$ and $c_q$ at $\ell=2$ and using the nullity formula
gives, for every even $k\ge2$,
\begin{align}
 &i_{L_0}(c_p^k)-i_{L_0}(c_q^k)
    =i_{L_0}(c_p^2)-i_{L_0}(c_q^2),\label{eq:evenlower}\\
 &\nu_{L_0}(c_p^k)-\nu_{L_0}(c_q^k)
    =\nu_{L_0}(c_p^2)-\nu_{L_0}(c_q^2).\label{eq:evenkernel}
\end{align}
The upper $L_0$-indices $i_{L_0}+\nu_{L_0}$ thus have constant
difference for even $k$.
For odd $k$, reflection gives equal $L_j$-indices and nullities at the
two real points for $j=0,1$ (see \cite[Cor.~4.5]{ZWZ}).

\begin{lemma}\label[lemma]{lem:growth}
If a Reeb chord $c$ satisfies $i_{L_0}(c)\ge1$, then
\begin{equation}\label{eq:growth}
 i_{L_0}(c^k)\ge k,\qquad k\ge1.
\end{equation}
For any Reeb chord $c$ and even $k\ge2$,
\begin{equation}\label{eq:even-mean}
 k\widehat i_{L_0}(c)-(n-1)\le i_{L_0}(c^k)
 \le i_{L_0}(c^k)+\nu_{L_0}(c^k)\le k\widehat i_{L_0}(c).
\end{equation}
\end{lemma}
\begin{proof}
By \cite[Cor.~3.16, (41)--(42)]{ZWZ}, both $i_{L_0}$ and
$i_{L_0}+\nu_{L_0}$ are superadditive under concatenation, and the
additivity defect of $i_{L_0}$ is at most $n-1$. Applying these
estimates to successive reflected segments (see \eqref{eq:chord-doubling})
gives \eqref{eq:growth},
and passing to the limit for powers of $c^k$ with $k$ even gives
\eqref{eq:even-mean}.
\end{proof}

The \emph{Reeb chord spectrum} $\mathcal S(\alpha,\Lambda)$ is the set
of all Reeb chord actions. A positive number $\tau$ is called
\emph{regular} if $\tau\notin\mathcal S(\alpha,\Lambda)$.
We denote by $S^+_{P_\gamma}(1)$ the positive
splitting number of $P_\gamma$ at $1$ \cite{Long02}.

We use the common index jump theorem (CIJT) in the form given in
\cite[Thm.~2.8 and its proof]{RankOne}, which combines the common index
jump theorems of Long--Zhu \cite[Thm.~4.3]{LongZhu02} and Liu--Zhang
\cite[Thm.~1.5]{LZ} with the action matching of \c{C}ineli, Ginzburg
and G\"urel \cite[Thm.~3.3]{CGG}.

For the rest of this section, assume that $Y$ is real dynamically
convex and carries finitely many prime brake orbits. Since
$\Delta_\gamma>0$ by \eqref{eq:growth}, the hypotheses of the CIJT
are satisfied. Moreover, \cite[Prop.~1.3]{RankOne} gives a common
$\sigma>0$ such that
\begin{equation}\label{eq:ratio}
 a_\gamma=\sigma\Delta_\gamma\qquad
 \text{for every prime brake orbit $\gamma$ with a visible iterate.}
\end{equation}
For the notion of visibility, see \cref{subsec:action-window}.
Thus all prime brake orbits with a visible iterate belong to a single
cluster, and we obtain the following form of the CIJT.

\begin{theorem}[Common index jump theorem]\label[theorem]{thm:cijt}
Fix a sufficiently small $0<\eta<1$ and an integer $D\ge1$.
For arbitrarily large even integers $R>0$, there exist a common action
window $(C-\eta,C)$ with regular endpoints and positive even integers
$K_\gamma$, one for each prime brake orbit $\gamma$ with a visible
iterate, such that the following hold.

\par\smallskip\noindent\hypertarget{lc:mean}{\textup{(LC1)}} The mean $L_0$-indices satisfy
\[
 |K_\gamma\Delta_\gamma-R|<\eta/2.
\]
\par\smallskip\noindent\hypertarget{lc:adjacent}{\textup{(LC2)}} For either prime Reeb chord $c$ of $\gamma$, we have
\[
\begin{aligned}
 \mu_-(\gamma^{K_\gamma+1})&=2R+\mu_-(\gamma),\\
 \mu_-(\gamma^{K_\gamma-1})&=2R-\mu_-(\gamma)-2S^+_{P_\gamma}(1),\\
 i_{L_0}(c^{K_\gamma+1})&=R+i_{L_0}(c),\\
 i_{L_0}(c^{K_\gamma-1})&=R-(n-1)-i_{L_1}(c)-S^+_{P_\gamma}(1).
\end{aligned}
\]
\par\smallskip\noindent\hypertarget{lc:action}{\textup{(LC3)}} The actions satisfy
\[
 \begin{aligned}
 C-\eta&<K_\gamma a_\gamma<C,\\
 ka_\gamma&<C-\eta &&(1\le k<K_\gamma),\\
 ka_\gamma&>C &&(k>K_\gamma).
 \end{aligned}
\]
\par\smallskip\noindent\hypertarget{lc:sequences}{\textup{(LC4)}} The integer $D$ divides every $K_\gamma$.
\end{theorem}

We call the simultaneous choice $\{C,R,(K_\gamma)_\gamma\}$ in
\cref{thm:cijt} a \emph{CIJT event}. We refer to $(C-\eta,C)$ as the
\emph{CIJT window} and to $[R-(n-1),R]$ as the \emph{CIJT interval}.

The next corollary follows from \eqref{eq:even-mean},
\hyperlink{lc:mean}{\textup{(LC1)}}--\hyperlink{lc:adjacent}{\textup{(LC2)}}
and the strict growth of both $i_{L_0}$ and $i_{L_0}+\nu_{L_0}$
under iteration.

\begin{corollary}\label[corollary]{cor:cijt}
Fix a CIJT event. For each $\gamma$ in this event
and either of its prime Reeb chords $c$, we have
\begin{subequations}
\begin{align}
 i_{L_0}(c^k)+\nu_{L_0}(c^k)&\le R-1 &&(1\le k<K_\gamma),\label{eq:earlier}\\
 R-(n-1)\le i_{L_0}(c^k)&\le i_{L_0}(c^k)+\nu_{L_0}(c^k)\le R
 &&(k=K_\gamma),\label{eq:selected}\\
 i_{L_0}(c^k)&\ge R+1 &&(k>K_\gamma).\label{eq:later}
\end{align}
\end{subequations}
\end{corollary}

\subsection{Filtered wrapped Floer homology}\label{subsec:action-window}
We briefly recall the filtered and local wrapped Floer homology groups used
below. The filtered wrapped Floer homology $\HW_*^{<\tau}(W,L;\F)$ is
defined as the direct limit of the Floer homology groups filtered by action
$<\tau$ over admissible Hamiltonians, with respect to continuation maps
\cite[Sec.~2.1.4]{KKK}. We include the constant chords.

Since every Reeb chord is an iterate of one of finitely many prime Reeb chords,
$\mathcal S(\alpha,\Lambda)$ is locally finite and all Reeb chords are isolated.
The local wrapped Floer homology $\HW_*^{\loc}(c;\F)$ of an isolated Reeb
chord $c$ is the local Floer homology of its Hamiltonian lift for a radial
Hamiltonian whose profile is strictly convex near the lift
(cf.~\cite[Sec.~4]{ML}). Recall that $c$ is \emph{visible} if this group
is nonzero. An action or an iterated brake orbit is visible if at least
one of its chords is visible.

Unless a degree is specified, the dimension of a graded group means its total dimension.
For each $\tau>0$, write
\[
 V_d(\tau):=\HW^{<\tau}_d(W,L;\F),\qquad V(\tau):=\bigoplus_{d\in\Z}V_d(\tau).
\]
The maps induced by inclusions of action sublevels make $V$ a graded
persistence module. We call the intervals in its barcode \emph{bars}.

We recall the main result of \cite{RankOne} and its consequences for visibility.

\begin{proposition}[{\cite[Thm.~A and Cor.~1.2]{RankOne}}]\label[proposition]{prop:visible}
\leavevmode
\begin{enumerate}[label=\textup{(\roman*)},nosep]
\item For every $\tau>0$, $V(\tau)$ is one-dimensional and concentrated
in a single degree, denoted by $d(\tau)$.
\item Visible actions are unbounded. Each visible action is carried by a
unique visible iterated brake orbit, and the local wrapped Floer
homology groups of its two chords have total rank two.
\end{enumerate}
\end{proposition}

For regular cutoffs $0<a<b$, write
\[
 E_d^{[a,b)}:=\HW_d^{[a,b)}(W,L;\F),\qquad
 E^{[a,b)}:=\bigoplus_{d\in\Z}E_d^{[a,b)}.
\]
Let $f_d\colon V_d(a)\to V_d(b)$ be the persistence map induced by inclusion and put
$f:=\bigoplus_d f_d$. The action filtration gives the long exact sequence
\[
 \cdots\to V_d(a)\xrightarrow{f_d}V_d(b)\to E_d^{[a,b)}
 \xrightarrow{\partial}V_{d-1}(a)\xrightarrow{f_{d-1}}V_{d-1}(b)\to\cdots,
\]
where $\partial$ is the connecting homomorphism. Exactness yields
\[
 0\to\operatorname{coker} f_d\to E_d^{[a,b)}\xrightarrow{\partial}\ker f_{d-1}\to 0.
\]
Summing dimensions over $d$ gives
\begin{equation}\label{eq:s5-window}
 \dim_{\F}E^{[a,b)}=\dim_{\F}V(b)+\dim_{\F}V(a)-2\operatorname{rank} f
 =2-2\operatorname{rank} f.
\end{equation}

Given $A\in\mathcal S(\alpha,\Lambda)$, choose positive regular cutoffs $s^-<A<s^+$
so that $[s^-,s^+]\cap\mathcal S(\alpha,\Lambda)=\{A\}$. Write
\[
 V^{\pm}:=V(s^{\pm}),\qquad E(A):=E^{[s^-,s^+)}.
\]
We may move either cutoff within its spectral gap.
Local excision at the isolated chords (cf.~the argument for
\cite[(5.13)]{ML}) gives
\begin{equation}\label{eq:local-sum}
 E(A)\cong\bigoplus_{\A(c)=A}\HW_*^{\loc}(c;\F).
\end{equation}
Thus $A$ is visible exactly when $E(A)\ne0$. By \eqref{eq:s5-window}, the persistence map
$V^-\to V^+$ is an isomorphism at an invisible action. At a visible action, the map
vanishes and $\dim_{\F}E(A)=2$. In this case, the long exact sequence reduces in
each degree $d$ to
\begin{equation}\label{eq:local-connection}
 0\longrightarrow V^+_d\xrightarrow{\iota_A}E(A)_d
 \xrightarrow{\partial_A} V^-_{d-1}\longrightarrow0.
\end{equation}
The connecting homomorphism records the death of the incoming bar. Its kernel
represents the new bar in the window.

\begin{definition}\label[definition]{def:birth-kill}
At a visible action $A$, put $d^-:=d(s^-)$ and $d^+:=d(s^+)$.
The \emph{killing degree} $\kappa$ and the \emph{birth degree} $\beta$ are
\[
 \kappa:=d^-+1,\qquad \beta:=d^+.
\]
We call $A$ a \emph{pure visible action} if $\beta=\kappa$.
\end{definition}
By \eqref{eq:local-connection}, $\partial_A$ is nonzero in degree $\kappa$
and its kernel lies in degree $\beta$. Thus purity means concentration in one degree.
The degree of the filtered group changes by
\begin{equation}\label{eq:birth-change}
 d^+-d^-=1+\beta-\kappa.
\end{equation}

To compare the birth degree $\beta$ and the killing degree $\kappa$ in
\eqref{eq:birth-change}, we will use the local decomposition \eqref{eq:local-sum}.
We first recall some basic properties of local wrapped Floer homology.

A positive integer $k$ is \emph{admissible} for $P$ if every eigenvalue
$z$ of $P$ with $z^k=1$ equals $1$. Write $r(c):=\dim_{\F}\HW_*^{\loc}(c;\F)$.
We call $[i_{L_0}(c),i_{L_0}(c)+\nu_{L_0}(c)]$ the \emph{local grading interval} of $c$.

The even case of \textup{(iii)} in the following proposition extends
\cite[Prop.~3.12]{RankOne} and is proved immediately after \cref{lem:extreme}.

\begin{proposition}[{cf.~\cite[Sec.~3.2 and Lem.~6.1]{RankOne}}]\label[proposition]{prop:local}
Let $c$ be a Reeb chord, possibly iterated.
\begin{enumerate}[label=\textup{(\roman*)},nosep]
\item The local wrapped Floer homology of $c$ is supported in its local grading interval.
If $c$ is nondegenerate, it is one-dimensional in degree $i_{L_0}(c)$.
\item For odd $k$, reflection induces the graded isomorphism
$\HW_*^{\loc}(c_p^k;\F)\cong\HW_*^{\loc}(c_q^k;\F)$ at the two real points.
\item If $k$ is admissible for the restricted linearized return map of $c^2$, then
\begin{equation}\label{eq:admissible}
 \HW_{*+i_{L_0}(c^k)}^{\loc}(c^k;\F)\cong
 \HW_{*+i_{L_0}(c)}^{\loc}(c;\F).
\end{equation}
\item The local ranks satisfy
\begin{equation}\label{eq:smith}
 r(c)\le r(c^2),\qquad r(c)\equiv r(c^2)\pmod 2 .
\end{equation}
\end{enumerate}
\end{proposition}

We next ask which local homology classes represent the new bar at a visible
action and which kill the incoming bar. By \cref{prop:visible}\textup{(ii)},
the two local homology groups have ranks either $(1,1)$ or $(2,0)$.
At an odd iterate, only the $(1,1)$ case occurs by \cref{prop:local}\textup{(ii)}.
In the $(2,0)$ case, both the birth and the killing degrees are supported by
the same chord.

To apply Seidel--Smith localization \cite{SS} in \cref{sec:transfer}, we work with
cochains. For a chain complex $(C_*,\mathrm{d}_F)$, we use the graded dual
\[
 (C^\vee)^d:=\Hom_{\F}(C_d,\F),\qquad
 (\delta\varphi)(x):=\varphi(\mathrm{d}_F x),
\]
where $\varphi\in(C^\vee)^d$ and $x\in C_{d+1}$. Thus $\delta$ raises degree by one.

We assign each dual Floer generator $x^\vee$ the same degree and action as $x$.
Since $\mathrm{d}_F$ decreases action, $\delta$ increases it.
A cutoff is \emph{regular} for a Floer complex if it lies outside its action
spectrum. A \emph{common regular cutoff} for two complexes lies outside both
action spectra. For any regular cutoff $a$, the cochains that vanish on
$C_*^{<a}$ therefore form a subcomplex of
$C^\vee$. In the finite-dimensional models used below, this subcomplex is spanned
by the dual generators $x^\vee$ with action greater than $a$.

At a visible action $A$, dualizing \eqref{eq:local-connection} gives
\[
 0\to(V_{d-1}^-)^\vee\xrightarrow{\partial_A^\vee}(E(A)_d)^\vee
 \xrightarrow{\iota_A^\vee}(V_d^+)^\vee\to0.
\]
Set $B(A):=V^+$. In all degrees together, $\iota_A^\vee$ gives the degree-zero map
\[
 j_A^*\colon E(A)^\vee\longrightarrow B(A)^\vee,\qquad
 j_A^*(\varphi):=\varphi\circ\iota_A.
\]
It is surjective, and the dual sequence gives
\begin{equation}\label{eq:kernel-connection}
 \ker j_A^*=\operatorname{im}\partial_A^\vee.
\end{equation}

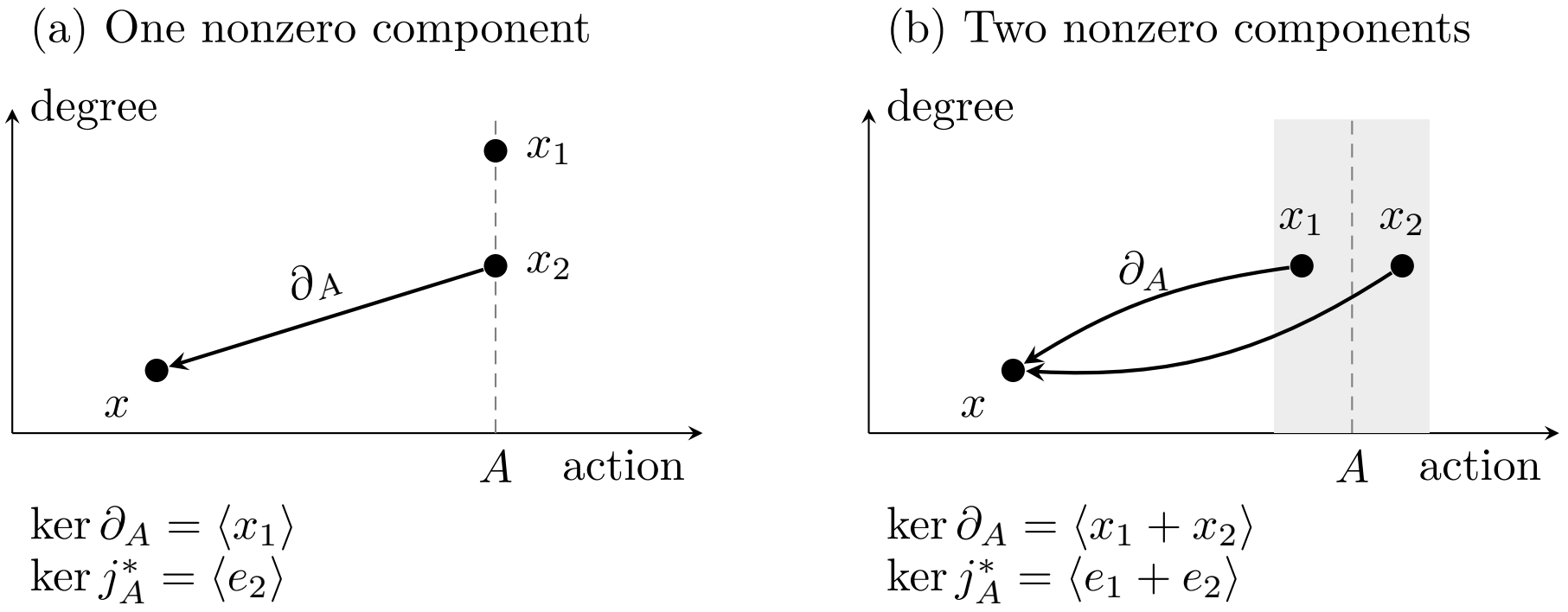
\begin{figure}[!htbp]
\centering
\begin{tikzpicture}[x=0.96cm,y=0.80cm,>=stealth,
  every node/.style={font=\small},arrow/.style={->,thick},
  dot/.style={circle,fill=black,inner sep=1.8pt}]
  \begin{scope}
    \node[anchor=west] at (0,4.20) {\textup{(a)} One nonzero component};
    \draw[->] (0,0.35)--(5.5,0.35) node[below left] {action};
    \draw[->] (0,0.35)--(0,3.45) node[right] {degree};
    \draw[densely dashed,gray] (3.85,0.35)--(3.85,3.35);
    \node[below] at (3.85,0.35) {$A$};
    \node[dot,label=below left:$x$] (old1) at (1.15,0.95) {};
    \node[dot,label=right:$x_2$] (q1) at (3.85,1.95) {};
    \node[dot,label=right:$x_1$] (p1) at (3.85,3.05) {};
    \draw[arrow] (q1)--(old1) node[midway,above,sloped] {$\partial_A$};
    \node[anchor=west] at (0,-0.55) {$\ker\partial_A=\langle x_1\rangle$};
    \node[anchor=west] at (0,-1.05) {$\ker j_A^*=\langle e_2\rangle$};
  \end{scope}
  \begin{scope}[xshift=6.55cm]
    \node[anchor=west] at (0,4.20) {\textup{(b)} Two nonzero components};
    \draw[->] (0,0.35)--(5.5,0.35) node[below left] {action};
    \draw[->] (0,0.35)--(0,3.45) node[right] {degree};
    \fill[black!7] (3.23,0.35) rectangle (4.47,3.35);
    \draw[densely dashed,gray] (3.85,0.35)--(3.85,3.35);
    \node[below] at (3.85,0.35) {$A$};
    \node[dot,label=below left:$x$] (old2) at (1.15,0.95) {};
    \node[dot,label=above:$x_1$] (p2) at (3.45,1.95) {};
    \node[dot,label=above:$x_2$] (q2) at (4.25,1.95) {};
    \draw[arrow,bend right=12] (p2) to (old2);
    \draw[arrow,bend left=18] (q2) to (old2);
    \node at (2.2,1.9) {$\partial_A$};
    \node[anchor=west] at (0,-0.55) {$\ker\partial_A=\langle x_1+x_2\rangle$};
    \node[anchor=west] at (0,-1.05) {$\ker j_A^*=\langle e_1+e_2\rangle$};
  \end{scope}
\end{tikzpicture}
\caption{Arrows show nonzero components of $\partial_A$ in the basis $x_1,x_2$.
Here $x$ generates the incoming bar. In (a), $\beta>\kappa$ is shown, but
neither $\beta=\kappa$ nor $\beta<\kappa$ is excluded by this configuration.
In (b), necessarily $\beta=\kappa$, and the shaded band represents a single
action level.}
\label{fig:local-arrows}
\end{figure}

Let $x_1,x_2$ be a homogeneous basis of $E(A)$ with dual basis $e_1,e_2$.
Up to exchanging $x_1$ and $x_2$, there are two possibilities for the nonzero
components of $\partial_A$ in this basis, as shown in \cref{fig:local-arrows}.
If $j_A^*(e_2)=0$, then $e_2$
vanishes on the line $\operatorname{im}\iota_A=\ker\partial_A$, so this line
is $\langle x_1\rangle$. Thus $x_1$ represents the new bar and $x_2$ kills
the incoming bar. If both $j_A^*(e_1)$ and $j_A^*(e_2)$ are nonzero, then
$\partial_A x_1=\partial_A x_2\ne0$ over $\F$. Both basis elements kill
the incoming bar and their sum represents the new bar.

When $\beta=\kappa$, the distinction between the two cases depends on the
choice of basis. Indeed, replacing $x_1$ by $x_1+x_2$ in
\cref{fig:local-arrows}\textup{(b)} gives \cref{fig:local-arrows}\textup{(a)}.
In the $(1,1)$ case, however, each of the two local summands in
\eqref{eq:local-sum} has a unique nonzero element over $\F$.
They form a distinguished basis $x_p,x_q$, with dual basis $e_p,e_q$.
Thus it is meaningful to ask whether one or both of the two chords kill
the incoming bar, even when their local generators have the same degree.

Equivalently, we ask whether $\ker j_A^*$ contains either $e_p$ or $e_q$.
For odd iterates, we show in \cref{subsec:finite-models} that neither belongs
to the kernel (\cref{lem:odd-image}). For even iterates, we address this
question in \cref{sec:transfer} (\cref{prop:halving} and \cref{cor:ordered-birth}).

\subsection{Finite-slope models and reversal}\label{subsec:finite-models}
Filtered wrapped Floer homology can be computed using the Lagrangian Floer homology
of a Hamiltonian with finite slope (see \cref{lem:finite-slope}). In this
subsection, we show that the arguments in \cref{subsec:action-window} carry over to
the finite-slope model so that we can apply Seidel--Smith localization.

Write $M:=\widehat W$ and $\widehat L:=\Fix(\rho)\subset M$. On the cylindrical end,
$\lambda=r\alpha$. We use the forward Hamiltonian flow with
$\iota_{X_H}\omega=-\mathrm{d}H$ and grade nondegenerate Hamiltonian chords
by $\abs{x}:=\mu_{\RS}(x)-n/2$ (cf.~\cite[Def.~2.5]{KKK} after time reversal).
Choose a $\rho$-invariant Hamiltonian $H$ that vanishes on the compact core $W$ and satisfies
$H(r,y)=h(r)$ on the cylindrical end. Thus $X_H=h'(r)R_\alpha$ on the end. We
require $h$ to be convex, strictly convex on the bending interval, and affine near
infinity. In the core, we take a $C^2$-small Morse function as the perturbation.

Normalize the primitive of $\lambda$ on $\widehat L$ to be zero. For a Reeb chord of
length $s$ less than the final slope of $H$, the corresponding Hamiltonian chord in
the bending interval has radial coordinate $r$ satisfying $h'(r)=s$ and Hamiltonian
action
\begin{equation}\label{eq:fold-action-profile}
 a_H(s):=rs-h(r),\qquad a_H'(s)=r,\qquad a_{2H}(2s)=2a_H(s).
\end{equation}
Adding a constant to the Hamiltonian shifts all action cutoffs uniformly.

\begin{lemma}[Finite-slope comparison]\label[lemma]{lem:finite-slope}
Let $\tau$ be the regular final slope of $H$. We write $\HF_*(H)$ for the homology
of the Floer complex over $\F$ generated by Hamiltonian chords of $H$ from $\widehat
L$ to itself. For every regular length $s\in(0,\tau)$ in the range of $h'$, there
are graded isomorphisms
\[
 \HF_*(H)\cong\HW_*^{<\tau}(W,L;\F),\qquad \HF_*^{<a_H(s)}(H)\cong\HW_*^{<s}(W,L;\F).
\]
In both cases, the Floer complexes include the generators arising from the Morse
perturbation of the constant chords on $L$. We choose all perturbations sufficiently
small for the given cutoff.
\end{lemma}

\begin{proof}
The first isomorphism is the finite-slope computation of~\cite[Prop.~2.13]{KKK}.
Changing the profile on a compact set gives ordinary graded continuation
isomorphisms.

For the second isomorphism, let $r_s$ be the unique radius with $h'(r_s)=s$ and set
\[
    W_{r_s}:=W\cup_Y\bigl([1,r_s]\times Y\bigr).
\]
Choose an open interval $I\subset(0,\tau)\setminus\mathcal S(\alpha,\Lambda)$
containing $s$. On a collar of $\partial W_{r_s}$, the slope $h'$ takes values in
$I$, so the collar contains no Hamiltonian chords. Before perturbation, the constant
chords in $W$ have action zero, and by \eqref{eq:fold-action-profile} a nonconstant
chord at radius $r$ has action $a_H(h'(r))<a_H(s)$ precisely when $r<r_s$. Thus the
generators below $a_H(s)$ are exactly the chords contained in $W_{r_s}$. This
remains true after a sufficiently small regular perturbation supported away from the
collar.

Choose a Hamiltonian $K$ that agrees with $H$ on a neighborhood of $W_{r_s}$ and is
of the form $K=g(r)$ for $r\ge r_s$, where $g$ is convex and affine near infinity.
Choose $g'$ to take values in $I$, so that $K$ has no chords outside $W_{r_s}$. Use
the same Floer data on $W_{r_s}$ in both models, with the almost complex structure
of contact type near $\partial W_{r_s}$.

Applying Stokes' theorem as in~\cite[Lem.~7.2]{AS} shows that in either model every
Floer strip with both asymptotic chords in $W_{r_s}$ lies entirely in $W_{r_s}$. For
this calculation we may shift both Hamiltonians by a constant so that
$H(r_s)=K(r_s)=r_s h'(r_s)$. If necessary, we apply the argument at nearby regular
cutting radii and pass to the limit. Hence the subcomplex of $H$ below $a_H(s)$
coincides with the full Floer complex of $K$. The second isomorphism follows by
applying the first to $K$ and using continuation from its final slope to $s$ within
$I$. Ordinary filtered continuation makes the result independent of the regular data
used at the internal cutoff.
\end{proof}

Fix a prime brake orbit $\gamma$ and an iteration number $k$. Set $T:=ka_\gamma$ and
choose a regular final slope $\tau>T$ with $(T,\tau]\cap \mathcal
S(\alpha,\Lambda)=\varnothing$. Denote
\[
    a_{\mathrm{top}}:=a_H(ka_\gamma).
\]
Choose a regular length $0<s<T$ sufficiently close to $T$ so that
$[s,\tau]\cap\mathcal S(\alpha,\Lambda)=\{T\}$. Set $b_-:=a_H(s)$ and choose
$b_+>a_{\mathrm{top}}$. We call $[b_-,b_+)$ the \emph{top action window}. We take
perturbations sufficiently small to preserve both cutoffs and to keep all actions
below $b_+$. Let $E_k$ be the homology of the top action window in this finite-slope
model, and let $B_k$ be the full Floer homology of $H$. Inclusion of the upper
action cochains induces
\[
 j_k^*\colon E_k^\vee\longrightarrow B_k^\vee.
\]

By \cref{lem:finite-slope},
\[
 \HF_*(H)\cong V(\tau),\qquad \HF_*^{<b_-}(H)\cong V(s).
\]
All four groups have total dimension $1$. By local excision, the Floer homology of
the top action window splits as a direct sum of the local Floer homology groups of
the Hamiltonian chords in that window. Continuation in the plane spanned by
$R_\alpha$ and $\partial_r$, together with~\cite[Prop.~3.7]{RankOne}, identifies
these summands with the local Floer homology groups of the corresponding based Reeb
chords. If $\gamma^k$ is visible, uniqueness in \cref{prop:visible}\textup{(ii)} gives
\begin{equation}\label{eq:finite-sum}
 E_k\cong\HW_*^{\loc}(c_p^k;\F)\oplus\HW_*^{\loc}(c_q^k;\F).
\end{equation}
At a visible action the top window thus has rank two. Then the corresponding exact
sequence has the form \eqref{eq:local-connection}, so $j_k^*$ is onto and satisfies
the analogue of~\eqref{eq:kernel-connection}. In particular, $B_k$ is concentrated
in the birth degree at action $ka_{\gamma}$.

If the local Floer cohomology of $c_p^k$ is one-dimensional, we denote its generator
by $e_p^k$, and similarly for $q$.

\begin{lemma}[Reversal in a finite-slope model]\label[lemma]{lem:odd-image}
If $k$ is odd and both local summands at $c_p^k$ and $c_q^k$ are one-dimensional, then
\[
 j_k^*(e_p^k)=j_k^*(e_q^k)\ne 0.
\]
\end{lemma}

\begin{proof}
For odd $k$, the reflection in \eqref{eq:chord-doubling} exchanges
$c_p^k$ and $c_q^k$.
For regular Floer data $(H_t,J_t)$, reversal sends a Hamiltonian chord $x$ to $\bar
x(t):=\rho(x(1-t))$ for the conjugate data $\bar H_t:=H_{1-t}\circ\rho$, $\bar
J_t:=-\rho^*J_{1-t}$ \cite[Sec.~3.3.1]{KKK}. Since $\rho^*\lambda=-\lambda$ and the
primitive on $\widehat L$ is zero, $\A_{\bar H}(\bar x)=\A_H(x)$. Similarly,
$u(s,t)\mapsto\rho(u(s,1-t))$ identifies the two strip equations and preserves the
$s$-coordinate, so it intertwines the differentials. The resulting chain isomorphism
preserves both sublevels and commutes with projection from the larger sublevel to
the quotient.

So far, reversal gives a filtration-preserving isomorphism between $\HF_*(H,J)$ and
$\HF_*(\bar H,\bar J)$. To obtain an automorphism of the original Floer homology, we
identify the conjugate data with the original data by continuation.
We shall obtain the following commutative diagram, where the vertical maps
are induced by projection to the top action window and bars refer to the
conjugate data.
\[
\begin{tikzcd}[column sep=5.8em,row sep=2.1em]
 B_k \arrow[r,"\text{reversal}"] \arrow[d,"\pi_k"']
 & \overline{B}_k \arrow[r,"\text{continuation}"] \arrow[d,"\overline{\pi}_k"]
 & B_k \arrow[d,"\pi_k"] \\
 E_k \arrow[r,"\text{reversal}"']
 & \overline{E}_k \arrow[r,"\text{continuation}"']
 & E_k
\end{tikzcd}
\]
On the bottom row, reversal exchanges the two local summands in
\eqref{eq:finite-sum}, while continuation preserves the summand corresponding
to each chord.

Although continuation maps need not preserve the action filtration, their action
shift can be made arbitrarily small since $H_t$ and $\bar H_t$ are small
perturbations of the same $\rho$-invariant radial Hamiltonian. Indeed, for each of
the two regular cutoffs $a$, one can choose $\epsilon>0$ such that the interval
$[a-\epsilon,a+\epsilon]$ remains free of action values after perturbation. Taking
the continuation action shift smaller than $\epsilon$, we obtain
\[
    \HF_*^{<a}(\bar H,\bar J)\xrightarrow{\text{continuation}}\HF_*^{<a+\epsilon}(H,J)=\HF_*^{<a}(H,J).
\]
Thus the continuation map preserves both chosen sublevels and induces a map on their
quotient. We choose the perturbations sufficiently small so that the reverse
continuation and the chain homotopies from both compositions to the identity also
preserve the two sublevels. The reverse continuation gives the inverse on homology.
The right square commutes by naturality of the projection to the quotient.

To see that continuation preserves each local summand, we rule out
continuation strips joining generators in different summands. Choose disjoint isolating neighborhoods in \emph{path space} of all
the Hamiltonian lifts at action $a_{\mathrm{top}}$. For a sequence of continuation
strips joining generators that converge to chords of this action, the energy is
bounded by the perturbed action difference plus the continuation error, both tending
to zero as the perturbations shrink. If such strips left the isolating neighborhood
of their initial chord, we could translate them in the $s$-direction so that the
first exit occurs at $s=0$. By Floer compactness, a subsequence would converge
locally to a zero-energy strip for the unperturbed Hamiltonian. Such a strip is
independent of $s$, so its slice at $s=0$ would be a Hamiltonian chord on the
boundary of the isolating neighborhood, contradicting isolation. Thus leaving the
neighborhood costs a uniformly positive amount of energy. Continuation maps
therefore identify each conjugate local group with the original group at the same
chord.

Let $r_B$ and $r_E$ be the duals of the composites in the top and bottom rows,
respectively. Since $\pi_k^\vee=j_k^*$, dualizing the outer rectangle gives
$j_k^*r_E=r_Bj_k^*$. Over $\F$, a one-dimensional vector space has a unique
nonzero element. Thus $r_E(e_p^k)=e_q^k$ and $r_B=\mathrm{id}$. Hence
$j_k^*(e_q^k)=j_k^*(e_p^k)$, and their common image is nonzero by surjectivity
of $j_k^*$.
\end{proof}


\par
\section{Localization and halving transfer}\label{sec:transfer}
Throughout this section $Y$ is real dynamically convex and carries
finitely many prime brake orbits.

The halving transfer grew out of our study of hyperbolic brake orbits
(see \cref{app:indices}). For such an orbit, both local homology groups
have rank one at every iterate. At odd iterates, reversal forces both
local generators to kill the incoming bar (\cref{lem:odd-image}).
At even iterates with distinct $L_0$-indices, only one does. This led us
to ask under what conditions the vanishing of $j_{2k}^*(e_q^{2k})$
implies that of $j_k^*(e_q^k)$ at the same real point $q$.

Fix a prime brake orbit $\gamma$ and $k\ge1$.
In the finite-slope models of \cref{subsec:finite-models}, choose
a radial Hamiltonian $H$ with regular final slope $\tau>ka_\gamma$
so close to $ka_\gamma$ that $(ka_\gamma,\tau]$ and $(2ka_\gamma,2\tau]$
contain no Reeb chord actions. The largest actions of $H$ and $2H$ are
$a_H(ka_\gamma)$ and $a_{2H}(2ka_\gamma)=2a_H(ka_\gamma)$, respectively.

\begin{proposition}[Halving transfer for a prescribed local class]\label[proposition]{prop:halving}
Suppose that the local cohomology groups at $c_q^{2k}$ and $c_q^k$
are one-dimensional, with generators $e_q^{2k}$ and $e_q^k$, respectively.
Let $\beta$ be the birth degree at Reeb action $2ka_\gamma$.
If $\deg e_q^{2k}\le \beta$, then
\[
                  j_{2k}^*(e_q^{2k})=0
                  \quad\Longrightarrow\quad j_k^*(e_q^k)=0 .
\]
\end{proposition}

\noindent\emph{Idea of the proof.} Folding the chords of $2H$ at their midpoints turns
reversal into the exchange of the two factors of $M\times M$ (\cref{subsec:folding}). The
first half of a fixed chord gives a chord of $H$ with the same initial point. Thus a single
fixed intersection represents $c_q^{2k}$ in the ambient space and $c_q^k$ in the fixed
locus.

Since $c_p^{2k}$ and $c_q^{2k}$ have the same action, we use a small invariant perturbation
to raise the action at $q$ in both complexes. \Cref{lem:regular-invariant-data} allows us to
choose regular invariant Floer data while preserving the resulting action gap. By
\cref{lem:isolate-local-summand}, a common cutoff in this gap isolates the local summand at
$q$ in each complex. The inclusions of the subcomplexes above this cutoff induce precisely
the restrictions $j_{2k}^*|_{\F e_q^{2k}}$ and $j_k^*|_{\F e_q^k}$, respectively.

On the ambient side, the upper subcomplex and the full complex have one-dimensional ordinary
cohomology in degrees $d:=\deg e_q^{2k}$ and $\beta$, respectively. Let $u$ denote
the degree-one generator of $H^*(B(\Z/2);\F)$. The long exact sequence
for multiplication by $u$ shows that their Borel cohomology groups are free of rank one over
$\F[[u]]$, with generators in the same degrees. Modulo $u$, the Borel inclusion map reduces
to $j_{2k}^*|_{\F e_q^{2k}}$, which vanishes by hypothesis. The image of the degree-$d$
generator is therefore divisible by $u$. Since $|u|=1$, a nonzero image would require
$d\ge\beta+1$, contrary to $d\le\beta$. Thus the Borel map vanishes \emph{before} we invert
$u$.

We now invert $u$. By \cref{lem:filtered-localization}, the Seidel--Smith localization
isomorphisms~\cite{SS} commute with the inclusion maps. Hence the inclusion on the fixed
locus induces the zero map over $\F((u))$ and therefore over $\F$. This gives
$j_k^*(e_q^k)=0$.

For the corresponding dimension estimate on the full filtered groups at regular
cutoffs $s$ and $2s$, see \cite[Thm.~C]{RankOne}.
For an earlier application of localization to finite-slope wrapped Floer groups
see \cite[Thm.~2.10]{KimKwonSmith}.

\subsection{Seidel--Smith localization and folding}\label{subsec:ss-conditions}
\subsubsection{Seidel--Smith localization theorem}\label{subsec:ss-theorem}
We recall precisely the form of Seidel--Smith localization that will be used. Let
$(X,\mathrm{d}\lambda_X)$ be an exact symplectic manifold with a compatible almost complex
structure $J_X$, let $\sigma$ be a symplectic involution, and let $A,B$ be Lagrangian
submanifolds. Write $Z:=X^\sigma$, $A^\sigma:=A\cap Z$ and $B^\sigma:=B\cap Z$. The geometric
hypotheses in \cite[Secs.~3a, 3b and Definition~18]{SS} are the following.

\begin{enumerate}[label=(SS\arabic*),ref=(SS\arabic*)]
\item \label{enu:ss1}\emph{Exactness and compact intersection.} The restrictions of
$\lambda_X$ to $A$ and $B$ admit primitives, and $A\cap B$ is compact. The perturbing
Hamiltonians have compact support, and the almost complex structures agree with $J_X$
outside a compact subset.

\item \label{enu:ss2}\emph{Convexity at infinity relative to the boundaries.} There is an
exhaustion by relatively compact open sets $U_1\subset U_2\subset\cdots$ such that, for any
compact connected Riemann surface with boundary, a nonconstant $J_X$-holomorphic map $v$
whose boundary lies in $A\cup B\cup U_j$ has image contained in $U_{j+1}$. Constant maps are
included when anchored in $U_j$. In particular, $X$ itself satisfies the corresponding
convexity condition at infinity. For noncompact Lagrangians, this condition also gives a
common compact region for the relevant Floer solutions.

\item \label{enu:ss3}\emph{Symplectic invariance.} The involution preserves $\lambda_X$,
$\mathrm{d}\lambda_X$ and $J_X$, and preserves $A$ and $B$ separately. The fixed locus $Z$
is symplectic, and $A^\sigma,B^\sigma$ are Lagrangian in $Z$. The exactness and compactness
conditions are inherited by $(X^{\sigma},A^{\sigma},B^{\sigma})$.

\item \label{enu:ss4}\emph{Stable normal trivialization.} Let $N^-$ be the complex vector
bundle over $Z$ formed by the negative eigenspaces of $\mathrm{d}\sigma$, of complex rank
$r$. Write $N_A^-$ and $N_B^-$ for the negative eigenspaces in the two Lagrangian tangent
bundles along their fixed parts. One can find an integer $N\geq0$ and a unitary bundle
trivialization
\[
 \Psi:N^-\oplus\underline{\mathbb C}^{N} \longrightarrow Z\times\mathbb C^{r+N}.
\]
Here $\underline{\C}^N$ is the trivial bundle $Z\times \C^N$. There are also homotopies of
Lagrangian subbundles, over $A^\sigma$ and $B^\sigma$ separately, which take
$N_A^-\oplus\mathbb R^N$ to $\Psi^{-1}(\mathbb R^{r+N})$ and $N_B^-\oplus i\mathbb R^N$ to
$\Psi^{-1}(i\mathbb R^{r+N})$.
\end{enumerate}

Let $G:=\Z/2$ act by $\sigma$. We write $\HF_{\rm Borel}$ for the $G$-equivariant Floer
cohomology with coefficients in $\F$. Recall that $H^*(BG;\F)=\F[u]$, with $|u|=1$.
We work over the $u$-adic completion $R:=\F[[u]]$ and write $\mathbb K:=R[u^{-1}]=\F((u))$.

Under these hypotheses, \cite[Thm.~20]{SS} constructs $R$-linear maps, indexed by
sufficiently large integers $\ell$,
\[
 \Lambda^{(\ell)}: \HF_{\rm Borel}(A,B)\longrightarrow \HF(A^\sigma,B^\sigma)[[u]], \qquad \Lambda^{(\ell+1)}=u\Lambda^{(\ell)} .
\]
Each map becomes an isomorphism over $\mathbb K$. The target is the ordinary Floer
cohomology in $Z$ with coefficients extended from $\F$ to $R$.

For later use, we recall the construction of regular invariant data in \cite[Sec.~3e,
(63)--(64)]{SS}. We describe the normal form when $N=0$, as will be verified in
\cref{subsec:folding}. For a relatively compact open subset $U\subset Z$, there is a
$\sigma$-invariant open neighborhood $\mathcal{U}\subset X$ of $U$ and an equivariant
symplectic embedding
\begin{equation}\label{eq:normal-chart}
 \Phi:\mathcal U\longrightarrow Z\times\mathbb C^r, \qquad Z=X^\sigma,
\end{equation}
where the target has the product symplectic structure and the involution
$(x,z)\mapsto(x,-z)$. The embedding satisfies $\Phi(x)=(x,0)$ on $\mathcal U\cap Z$, and its
normal derivative is given by the unitary trivialization $\Psi$ from \ref{enu:ss4}. We can
deform $A,B$ by compactly supported invariant exact Lagrangian isotopies, constant on their
fixed parts, to Lagrangians $\widetilde A,\widetilde B$ satisfying
\begin{equation}\label{eq:normal-boundaries}
 \widetilde A\cap\mathcal U=\Phi^{-1}(A^\sigma\times\mathbb R^r),\qquad \widetilde B\cap\mathcal U=\Phi^{-1}(B^\sigma\times i\mathbb R^r).
\end{equation}
We now use this local product structure to construct regular equivariant Floer data. Fix a
time-dependent Hamiltonian and almost complex structure $(H^\sigma,J^\sigma)$ on $Z$ which
are suitable for defining the Floer cohomology inside the fixed point set. We require all
moduli spaces of Floer strips in $Z$ to be regular for these data. Take $U$ large enough to
contain all fixed generators and the images of all fixed Floer strips for these data. In
addition to the usual requirements, the equivariant Floer data $(\widetilde H,\widetilde J)$
on $X$ must satisfy the following two conditions in the coordinates of
\eqref{eq:normal-chart}.
\begin{enumerate}[label=(F\arabic*),ref=(F\arabic*)]
\item\label{cond:H} $\widetilde H\vert_{U\times\{0\}}=H^{\sigma}$ and the Hessian of
$\widetilde H(t,\cdot)$ in the normal directions to the fixed point set vanishes along
$U\times\{0\}$.
\item\label{cond:J} Along $U\times \{0\}$, $\widetilde J$ agrees with the pullback of the
product structure $J^{\sigma}\oplus i$. Moreover, the first derivatives of these two
structures also agree along $U\times\{0\}$.
\end{enumerate}
Under these conditions, the linearization at a fixed strip splits into the regular operator
on the fixed locus and an invertible normal Cauchy--Riemann operator with Lagrangian
boundary conditions $\mathbb R^r$ and $i\mathbb R^r$. For strips not contained in the fixed
locus, regularity follows for generic invariant data satisfying \ref{cond:H} and
\ref{cond:J} by \cite[Lem.~19]{SS}.

In addition to \ref{enu:ss1}--\ref{enu:ss4} and the regularity conditions above, our
application uses two properties which we prove below.

\begin{enumerate}
\item The integer grading must be preserved by $\sigma$, so that the Borel differential has
degree one with $|u|=1$.
\item We need the localization chain map to preserve the action filtration and to commute
with the inclusions of the upper action subcomplexes into the full complexes. Moreover, in
constructing regular equivariant Floer data, we must preserve the action gaps that isolate
the prescribed local summand.
\end{enumerate}

\subsubsection{Folding at the midpoint}\label{subsec:folding}
We set $\phi:=\phi_H^1$ and $K:=\phi(\widehat{L})$.
Consider the product space $X:=M\times M$ with $\lambda_X:=\lambda\oplus \lambda$. There is a
symplectic involution given by $\sigma:X\to X$, $\sigma(z,w):=(w,z)$ for $(z,w)\in M\times
M$. Define the following ordered pair of exact Lagrangians
\[
       A:=K\times K,\quad B=\Gamma_{\rho}:=\{(z,\rho z):z\in M\}.
\]
Reversibility gives $\rho\phi\rho=\phi^{-1}$ and hence $\rho K=\phi^{-1}(\widehat L)$. Thus
\[
    A\cap B\cong K\cap\rho K\cong\phi^2(\widehat L)\cap\widehat L.
\]
The first identification sends $(z,\rho z)$ to $z$, and the second sends $z$ to $\phi z$.
Thus $(z,\rho z)\in A\cap B$ determines a chord of $2H$ in $M$ with initial point
$\phi^{-1}z$, midpoint $z$ and endpoint $\phi z$. We call the reverse construction
\emph{folding at the midpoint}. Unfolding strips as described below gives
\[
       \HF_X(A,B)\cong \HF_{\widehat{W}}(K,\rho K).
\]
The subscripts indicate where the Floer groups are defined. We explain how this isomorphism
respects the action filtration and the integer grading.

Since $\lambda\vert_{\widehat L}=0$, we take the primitive $f_K$ of $\lambda\vert_K$ given by
\[
       f_K(\phi(x)):=\int_0^1 (\lambda(X_H)-H)(\phi_H^t(x))\,\mathrm{d}t,\qquad x\in\widehat L.
\]
On $A=K\times K$ we take $f_A(z,w):=f_K(z)+f_K(w)$. Since $\rho^*\lambda=-\lambda$, we have
$\lambda_X\vert_B=0$ and take $f_B=0$. For the ordered pair $(A,B)$ in $X$, the action of an
intersection point $(z,\rho z)\in A\cap B$ is
\[
    \A_X(z,\rho z):=f_A(z,\rho z)-f_B(z,\rho z)=f_K(z)+f_K(\rho z).
\]
This is also the action of $z\in K\cap\rho K$, since $-f_K\circ\rho$ is a primitive on $\rho K$.

Let $y(t):=\phi_H^{2t-1}(z)$, $t\in[0,1]$, be the corresponding chord of $2H$. The paths
$t\mapsto y(t/2)$ and $t\mapsto\rho(y(1-t/2))$ are trajectories of $H$ starting on $\widehat
L$ and ending at $z$ and $\rho z$, respectively. Since $H\circ\rho=H$ and
$\rho^*\lambda=-\lambda$, the two halves of $y$ contribute $f_K(z)$ and $f_K(\rho z)$ to its
action. Hence $\A_{2H}(y)=\A_X(z,\rho z)$.

The fixed locus $Z$ of $\sigma$ is the diagonal, naturally identified with $(M,2\omega)$.
Under this identification, the pair $(A^\sigma,B^\sigma)$ becomes $(K,\widehat L)$, with
restricted primitives $2f_K$ and $0$, respectively. In particular,
\[
 (A\cap B)^\sigma =\{(z,z):z\in K\cap\widehat L\}.
\]

For a fixed intersection $(z,z)$, we have $\rho z=z$ and hence $\A_X(z,z)=2f_K(z)$. Since
$z\in\widehat L$, the first half of $y$ gives a chord of $H$ from $\widehat L$ to itself,
\[
 x(t):=y(t/2)=\phi_H^{t-1}(z),\qquad t\in[0,1].
\]
The two chords start at $\phi^{-1}(z)$, and $\A_H(x)=f_K(z)$. Thus
\[
 \A_{2H}(y)=\A_X(z,z)=2f_K(z)=2\A_H(x).
\]
Consequently, for any action cutoff $a$,
\[
 \A_X(z,z)>a
 \quad\Longleftrightarrow\quad
 \A_H(x)>\frac{a}{2}.
\]

Now consider the Reeb chord $c_q^k$. Let $r_*$ be determined by $h'(r_*)=ka_\gamma$ and set
$q_0:=(r_*,q)\in\widehat L$. Then the fixed intersection
\[
 x_q:=(\phi(q_0),\phi(q_0))
\]
corresponds to $c_q^{2k}$ in $X$ and to $c_q^k$ in $Z$. We label $x_q$ by the common initial
point $q$ of the two Reeb chords, even when $k$ is odd and $\phi(q_0)=(r_*,p)$.

We describe the differentials using the forward convention of
\cref{subsec:finite-models}. If $u$ solves the homological
strip equation, then $v(s,t):=u(-s,t)$ solves
\[
 \partial_s v+J_t(v)(\partial_t v-X_H(v))=0,\qquad
 \frac{\mathrm{d}}{\mathrm{d}s}\A_H(v(s,\cdot))
       =\int_0^1|\partial_s v|_{J_t}^2\,\mathrm{d}t .
\]
Thus the dual complex has increasing action. This is the convention
of \cite[(50)--(51)]{SS} with their Hamiltonian equal to $-H$.
The change $w(s,t):=\phi_H^{1-t}v(s,t)$ gives the pair $(K,\widehat L)$.
Reversing $s$ interchanges the asymptotes and preserves the initial
point of each chord.

For the ambient pair, unfold a product strip $(u_1,u_2)$ by using
$u_1(s,t)$ on the first half and $\rho u_2(s,2-t)$ on the second.
The graph condition matches the traces at $t=1$. The resulting pair
is $(K,\rho K)$, taken by $\phi$ to $(\phi^2\widehat L,\widehat L)$.
This identification also matches the linearized operators
(see \cite[Sec.~5.1]{WehrheimWoodward}).
For degenerate intersections, one may perturb the graph $B$ to
$\Gamma_{\rho\circ\psi}$ for a small compactly supported Hamiltonian
diffeomorphism $\psi$. This changes the actions. Let $F_\psi$ be the
unique compactly supported function satisfying
$\psi^*\lambda-\lambda=\mathrm{d}F_\psi$. Since $\rho^*\lambda=-\lambda$,
the graph $\Gamma_{\rho\circ\psi}$ admits the primitive $-F_\psi$.
The primitive on $\psi^{-1}\rho K$ is $-f_K\circ\rho\circ\psi-F_\psi$.
Hence under the identification
\[
       (K\times K)\cap \Gamma_{\rho\circ\psi}\cong K\cap \psi^{-1}\rho K,
\]
the corresponding intersections have the same action, given by
\[
       f_K(z)+f_K(\rho\psi(z))+F_{\psi}(z).
\]
This perturbation is used only for the ordinary Floer comparison.
Indeed, the exchange of factors sends the graph of $\rho\circ\psi$
to that of its inverse, so the perturbed graph need not be invariant.
For localization we use the invariant perturbations of
\cref{lem:isolate-local-summand}.
As detailed there, small ordinary continuations preserve the local summands at
$a_{2H}(2ka_\gamma)$ by energy separation at isolated chords
\cite[Secs.~4--5]{ML}.

That $\sigma$ preserves the integer grading follows from the
naturality of the relative Maslov index \cite{RS}. For this argument take the
pair $A,B$ after an invariant Hamiltonian perturbation making the
intersections transverse. Given $x,y\in A\cap B$, choose paths in
$A$ and $B$ from $x$ to $y$. In the standard trivialization of
$TX$ over $X\cong\C^{2n}$, denote the corresponding paths of tangent
planes by $\Lambda_0$ and $\Lambda_1$. The relative Maslov index
\[
   \mu(x,y):=\mu(\Lambda_0,\Lambda_1)
\]
is well defined since both $A$ and $B$ are contractible. With our
grading convention, $\mu(x,y)=\abs{x}-\abs{y}$. Since $\sigma$ is a
symplectomorphism preserving $A$ and $B$, naturality of the Maslov
index gives
\[
       \mu(\sigma x,\sigma y)=\mu(x,y).
\]
Taking $y=\sigma x$ and using $\sigma^2=\mathrm{id}$ gives
$\abs{\sigma x}=\abs{x}$.

For the absolute gradings, we use the graded Lagrangian formalism of
\cite{Sei}. The standard squared complex volume gives a grading
structure on $X\cong\C^{2n}$. The complex determinant of the interchange
of the two factors is $(-1)^n$. Its squared phase is $1$, so the lift
with zero phase shift has order two. It preserves the gradings of the
invariant Lagrangians $A,B$, and we transport these gradings under
invariant Hamiltonian isotopies. On the ambient and fixed sides we
normalize the gradings separately by the real capping gradings of the
$2H$ and $H$ models, respectively.

\begin{remark}
Unfolding preserves the relative Maslov index of the long chords.
Namely, for $z_0,z_1\in K\cap\rho K$, we have
\[
       \mu(z_0,z_1)=\mu((z_0,\rho z_0),(z_1,\rho z_1)).
\]
Indeed, the symplectic map $(z,w)\mapsto(\rho w,z)$ from
$(M\times M,\omega\oplus\omega)$ to $(M\times M,(-\omega)\oplus\omega)$
takes $(K\times K,\Gamma_\rho)$ to $(\rho K\times K,\Delta)$,
where $\Delta$ is the diagonal. The equality follows from
\cite[Thm.~3.2]{RS} by interchanging the two arguments of the
Maslov index on both sides of the diagonal formula.
\end{remark}

We verify \ref{enu:ss1}--\ref{enu:ss4} for the product pair,
including the compact modifications.
The regular slopes $\tau,2\tau$ exclude intersections at infinity.
A real cylindrical almost complex structure on $M$ gives invariant
split data on $X$. For relative convexity use the exhaustion
$F(z,w)=F_0(z)+F_0(w)$ of \cite[Lem.~4.4]{RankOne}, where $F_0$
is real, radial, convex and nondecreasing, flat on a core containing
the nonconical part of $K$. The function $F$ is plurisubharmonic
and $\mathrm{d}^cF$ vanishes on both Lagrangians (on $B$ the two
terms cancel). The boundary maximum principle bounds both
components. For comparison with split folded data, choose $F_0$
flat wherever the strip data vary and interpolate the blocks to the
cylindrical structure outside a product sublevel containing the
intersections. This preserves $-\mathrm{d}F\circ J$ and the same
sublevel bound. Compact perturbations preserve the conditions at
infinity. Exactness excludes disk and sphere bubbles.

For the stable normal trivialization, the anti-diagonal identifies
the complex normal bundle with $TM$, trivial over $M\cong\C^n$.
The normal Lagrangian bundles are $TK$ along $K$ and the negative
eigenspaces of $\mathrm{d}\rho$ along $\widehat L$. Both bases are
contractible, so these bundles can be homotoped to the constant
real and imaginary planes in a unitary trivialization.
Thus $N=0$, also after the compact
invariant isotopies, by transport along those isotopies.

\subsubsection{Compatibility with the action filtration}\label{subsec:filtered-loc}
To apply the Seidel--Smith localization theorem in the filtered setting, we need to address
two issues. First, we show that the localization map respects the action filtration. Second,
we want to construct the regular \emph{invariant} Floer data required for localization while
preserving prescribed action gaps and the inclusion-induced maps.

For the rest of this section, let $(C,\partial)$ and $(C_{\fix},\partial_{\fix})$ denote the
finite-dimensional ordinary Floer cochain complexes over $\F$ in $X$ and $Z$, respectively.
We use the increasing-action convention and write $C^{>a_0}$ and $C_{\fix}^{>a_0}$ for the
subcomplexes spanned by generators of action greater than $a_0$.

For localization we work in the setting of \cref{subsec:ss-theorem}. We choose regular
invariant Floer data on $X$ independent of the Borel parameter and satisfying
\eqref{eq:normal-boundaries}, \ref{cond:H} and \ref{cond:J} in the normal chart. On $Z$ we
use the restricted data with $H^\sigma=0$. We restrict $\lambda_X$ to $Z$ and the invariant
primitives on $A$ and $B$ to $A^\sigma$ and $B^\sigma$, respectively. Thus each fixed
generator has the same action in both complexes.

With these choices, the ambient Borel complex over $R=\F[[u]]$ takes the form \cite[(26) and
Sec.~3f]{SS}
\[
    C_{\rm Borel}
    =\bigl(C[[u]],\partial+u(\mathrm{Id}+\sigma_*)\bigr),
    \qquad |u|=1.
\]
On the fixed locus we extend $\partial_{\fix}$ $R$-linearly to $C_{\fix}[[u]]$. Since
$\sigma$ acts trivially on $Z$ and $\F$ has characteristic two, this also gives the Borel
complex for the trivial action on $C_{\fix}$. In particular,
\[
    H^*(C_{\fix}[[u]])\cong H^*(C_{\fix})[[u]].
\]

\begin{lemma}[Filtered Seidel--Smith localization]\label[lemma]{lem:filtered-localization}
For every common regular cutoff $a_0$ and every sufficiently large $m$, the $m$-normalized
Seidel--Smith localization map $\Lambda^{(m)}$ induces the following commutative diagram
over $\mathbb K$
\[
\begin{array}{ccc}
 H^*_{\rm Borel}(C^{>a_0})\otimes_R\mathbb K &\longrightarrow& H^*_{\rm Borel}(C)\otimes_R\mathbb K\\
 {\scriptstyle\cong}\downarrow && {\scriptstyle\cong}\downarrow\\
 H^*(C_{\fix}^{>a_0})\otimes_{\F}\mathbb K &\longrightarrow& H^*(C_{\fix})\otimes_{\F}\mathbb K .
\end{array}
\]
The horizontal arrows are induced by inclusion.
\end{lemma}

\begin{proof}
We have the two subcomplexes
\[
    C^{>a_0}[[u]]\subset C_{\rm Borel},
    \qquad
    C_{\fix}^{>a_0}[[u]]\subset C_{\fix}[[u]].
\]
The inclusions induce the two horizontal arrows after inverting $u$.

Recall from \cite[Lems.~5, 10--11 and (66)--(68)]{SS} that the $m$-normalized localization
map $\Lambda^{(m)}$ is induced by the composition
\[
       C_{\rm Borel}
       \xrightarrow{\ \pi\ } C_{\rm equiv}
       \xrightarrow{\ Q_{\rm equiv}^{\,m}\ } C_{\rm equiv}
       \xrightarrow{\ \lambda_{\loc}\ } C_{\fix}[[u]],
\]
where $\pi$ is the canonical projection onto the equivariant quotient complex, $Q_{\rm
equiv}$ represents multiplication by $u$ on this quotient, and $\lambda_{\loc}$ is the bare
localization chain map. We show that each of these maps preserves the action filtration.

We first consider $\lambda_{\loc}$. Let $C_{\rm non}$ be the $\F$-vector space generated by
the free $\sigma$-orbits of generators of $C$. In the coordinates of \cite[(27)]{SS}, an
element of $C_{\rm equiv}$ is a pair $(b,c)$ with $b\in C_{\rm non}$ and $c\in
C_{\fix}[[u]]$. Following the notation of \cite{SS}, write
\[
       \partial_u\left(\sum_{j\geq0}a_ju^j\right)
       :=\sum_{j\geq0}a_{j+1}u^j.
\]
By the Floer version of \cite[(40), Sec.~3f]{SS},
\[
       \lambda_{\loc}(b,c)
       =c+X\partial_u(c)
       +S_1(\mathrm{Id}+U\partial_u)^{-1}D_2\partial_u^2(c).
\]
Here $X$ denotes Seidel and Smith's operator on $C_{\fix}[[u]]$.
The operators $U,D_2$ and the coefficients of $X,S_1$ are defined by counting nonconstant
Floer strips, possibly with additional constraints. Hence they strictly increase the action.
As $\partial_u$ preserves the action filtration, the above formula shows that
$\lambda_{\loc}$ preserves the action filtration. Moreover, every intermediate generator of
a broken trajectory starting above $a_0$ also has action greater than $a_0$. We may
therefore use the same consistent sections for $C^{>a_0}$ and $C_{\fix}^{>a_0}$ as for $C$
and $C_{\fix}$, respectively. This shows that the restriction of $\lambda_{\loc}$ agrees
with the bare localization chain map constructed in the subcomplexes.

We next consider $Q_{\rm equiv}$ and $\pi$. By \cite[(29)]{SS},
\[
       Q_{\rm equiv}=
       \begin{pmatrix}
              U&0\\
              D_1&u
       \end{pmatrix}.
\]
Since $D_1$ also strictly increases the action, $Q_{\rm equiv}$ preserves the action filtration.

As $\sigma_*$ preserves the action, we may choose the same preferred representatives for the
free orbits above $a_0$ in $C^{>a_0}$ and $C$. By \cite[Lem.~5]{SS}, the acyclic subcomplex
defining the quotient is generated over $R$ by the preferred representatives and their Borel
differentials. Hence the inclusion descends to the quotients and, in the coordinates of
\cite[(27)]{SS}, is again the inclusion. To see explicitly that $\pi$ preserves the action
filtration, recall
that eliminating a free pair requires inverting $U+u$ modulo the
constant term \cite[(28)]{SS}. The inverse is
\[
   (\mathrm{Id}+U\partial_u)^{-1}\partial_u
          =\sum_{j\ge0} U^j\partial_u^{j+1}.
\]
This sum is finite because $U$ strictly increases action on a finite
set of generators. Each term preserves the upper action subcomplex.

With these common choices, the normalized localization chain map for the upper action
subcomplexes is the restriction of the full map. Thus the diagram commutes already at the
chain level, even before inverting $u$.

It remains to prove that both vertical arrows become isomorphisms after inverting $u$. Fix
$m$ sufficiently large that the normalized localization chain map is $R$-linear, as in
\cite[Lem.~10 and Sec.~3f]{SS}. We write $\operatorname{gr}^a C:=C^{\geq a}/C^{>a}$ and
similarly for the other complexes, filtering power series coefficientwise. The ordinary
differentials vanish on $\operatorname{gr}^a C$ and $\operatorname{gr}^a C_{\fix}$ because
they strictly increase the action. The two associated graded complexes at action $a$ are
therefore
\[
\begin{aligned}
    \operatorname{gr}^a(C_{\rm Borel})
    &\cong \bigl((\operatorname{gr}^a C)[[u]],\,u(\mathrm{Id}+\sigma_*)\bigr),\\
    \operatorname{gr}^a(C_{\fix}[[u]])
    &\cong \bigl((\operatorname{gr}^a C_{\fix})[[u]],\,0\bigr).
\end{aligned}
\]
After inverting $u$, each free pair $x,\sigma_*x$ in the first complex is acyclic, since the
kernel and image of its differential are both spanned by $x+\sigma_*x$. Each fixed generator
contributes one copy of $\mathbb K$ on either side. On these generators the normalized
localization map sends $x$ to $u^m x$ modulo terms of higher action by \cite[(43) and
Sec.~3f]{SS}. Since $u^m$ is invertible in $\mathbb K$, the map induces an isomorphism on
the localized cohomology of each quotient at a fixed action.

For each action value $a$, the filtered localization map sends the short exact sequence
\[
    0\longrightarrow C^{>a}[[u]]\longrightarrow C^{\geq a}[[u]]
    \longrightarrow \operatorname{gr}^a(C_{\rm Borel})\longrightarrow 0
\]
to the corresponding sequence for $C_{\fix}[[u]]$. The induced long exact sequences in
cohomology remain exact after inverting $u$. Above the highest action both subcomplexes
vanish. If localization induces an isomorphism on cohomology for actions greater than $a$,
the result for the quotients at $a$ and the five lemma give the same conclusion for actions
at least $a$. Descending through the finitely many action values proves the claim for both
vertical arrows.
\end{proof}

\begin{lemma}[Regular invariant Floer data preserving action gaps]
\label[lemma]{lem:regular-invariant-data}
Let $A,B\subset X$ be graded exact Lagrangians satisfying
\ref{enu:ss1}--\ref{enu:ss4} with $N=0$, equipped with invariant primitives.
Suppose that $A\pitchfork B$ in $X$ and $A^\sigma\pitchfork B^\sigma$ in
$Z$. Choose ordinary regular Floer data with zero auxiliary Hamiltonian in
both $X$ and $Z$. Let $C_0$ be the resulting Floer cochain complex in $X$
and let $\mathcal T$ be a finite set of common regular action cutoffs.

Then one can deform $A$ and $B$ by compactly supported $\sigma$-invariant
Hamiltonian isotopies and choose regular invariant Floer data as in
\cref{lem:filtered-localization}, preserving the action gaps at all
$c\in\mathcal T$.
The Lagrangians $A^\sigma,B^\sigma$, their primitives and the Floer data in
$Z$ remain unchanged.

For the resulting complex $\widetilde C$ in $X$ and each $c\in\mathcal T$,
the following diagram commutes.
\begin{equation}\label{dia:filtered-continuation}
\begin{tikzcd}
    {H^*(\widetilde C^{>c})} & {H^*(\widetilde C)} \\
    {H^*(C_0^{>c})} & {H^*(C_0)}
    \arrow["{\widetilde\iota^{*}}", from=1-1, to=1-2]
    \arrow["\cong"', from=1-1, to=2-1]
    \arrow["\cong"', from=1-2, to=2-2]
    \arrow["{\iota_0^{*}}", from=2-1, to=2-2]
\end{tikzcd}
\end{equation}
Here the horizontal arrows are induced by inclusion and the vertical arrows
are graded continuation isomorphisms.
\end{lemma}

\begin{proof}
\step{1}{Adjust the normal Lagrangian planes}
Since $A^\sigma=A\cap Z$ and $B^\sigma=B\cap Z$ intersect transversely in
$Z=X^\sigma$, we may take $H^\sigma=0$ with a generic time-dependent almost
complex structure $J_t^\sigma$. We keep the chosen regular data
$(0,J_t^\sigma)$ in $Z$ throughout. By compactness at infinity, we can
choose a relatively compact open set $U\subset Z$ containing $A^\sigma\cap
B^\sigma$ and the images of all Floer strips in $Z$ with boundary on
$A^\sigma$ and $B^\sigma$ for these data.

The normal trivialization in \ref{enu:ss4} gives the equivariant chart
\eqref{eq:normal-chart} over a neighborhood of $\overline U$. In these
coordinates $(x,z)\in Z\times\C^r$, the involution sends $(x,z)$ to $(x,-z)$
and $Z$ is given by $z=0$. Let
\[
    L_A:=A^\sigma\times\R^r,\qquad L_B:=B^\sigma\times i\R^r
\]
be the product models in \eqref{eq:normal-boundaries}. We first deform $A$
and $B$ separately so that their tangent spaces agree with those of $L_A$
and $L_B$ along $A^\sigma\times\{0\}$ and $B^\sigma\times\{0\}$,
respectively, over a neighborhood of $\overline U$.

For $x\in A^\sigma$, let $\Lambda_s(x)$ be the homotopy in \ref{enu:ss4}
from the normal Lagrangian plane $N^-_{A,x}$ to $\R^r$, expressed in the
above trivialization. Lift it to a smooth family of unitary maps $U_s(x)$
with $U_0(x)=\mathrm{Id}$ and $U_s(x)\Lambda_0(x)=\Lambda_s(x)$. The
fibrewise quadratic Hamiltonian
\[
    H_s(x,z):=\tfrac12\omega_0\bigl(z,\dot U_s(x)U_s(x)^{-1}z\bigr)
\]
is invariant under $z\mapsto-z$ and has vanishing first jet at $z=0$. Its
linearized normal flow is $U_s(x)$.

Extend the coefficients of $H_s$ smoothly to a neighborhood of
$A^\sigma\cap\overline U$ in $Z$ and cut them off in the base direction
outside a smaller neighborhood of this set. Multiply by a radial cutoff in
$z$ equal to one for $|z|<\varepsilon/2$ and zero for $|z|>\varepsilon$. The
resulting Hamiltonian $\widetilde H_{A,s}$ satisfies, uniformly in
$s\in[0,1]$,
\[
    \norm{\widetilde H_{A,s}}_{C^0}=O(\varepsilon^2),\qquad
    \norm{\mathrm{d}\widetilde H_{A,s}}_{C^0}=O(\varepsilon).
\]
For the estimates in Step~2, we need the flows before and after the radial
cutoff to agree on a neighborhood of $(A^\sigma\cap U)\times\{0\}$
throughout the isotopy. Since the uncut Hamiltonian is quadratic in $z$, its
flow satisfies $|\dot z|\leq C|z|$ with $C$ independent of $\varepsilon$. By
Gr\"onwall's inequality, shrinking the initial tube radius by a fixed factor
ensures that the trajectories remain in $|z|<\varepsilon/2$, where the
radial cutoff is identically one.

For $B$ we use the homotopy from $N^-_{B,x}$ to $i\R^r$ over $B^\sigma$ to
construct $\widetilde H_{B,s}$ with the same estimates. Denote the images of
$A$ and $B$ under the respective time-one maps by $A_1$ and $B_1$. Both
flows fix $Z$ pointwise, so $A_1^\sigma=A^\sigma$ and $B_1^\sigma=B^\sigma$.
Their linearized normal flows give
\[
\begin{aligned}
    T_{(x,0)}A_1 &= T_{(x,0)}L_A = T_xA^\sigma\oplus\R^r
        && \text{for } x\in A^\sigma\cap U,\\
    T_{(x,0)}B_1 &= T_{(x,0)}L_B = T_xB^\sigma\oplus i\R^r
        && \text{for } x\in B^\sigma\cap U.
\end{aligned}
\]

\step{2}{Deform the one-form to zero}
We now deform $A_1$ and $B_1$ to Lagrangians $\widetilde A$ and
$\widetilde B$ that agree with $L_A$ and $L_B$, respectively, near $U$
as in \eqref{eq:normal-boundaries}.

Consider first $L_A$, whose fixed point set is $L_A^\sigma=A^\sigma\times\{0\}$.
Choose an equivariant Weinstein chart identifying $L_A$ with the zero
section of $T^*L_A$ near $(A^\sigma\cap\overline U)\times\{0\}$. In this
chart $A_1$ is the graph of a $\sigma$-invariant one-form $\alpha$ on a
neighborhood of this set in $L_A$. The form is closed because $A_1$ is
Lagrangian. Since the tangent spaces agree along the fixed part,
$\alpha(x,0)=0$ and $D\alpha(x,0)=0$ there.

Contracting $(x,z)$ to $(x,0)$ along the fibres of $L_A\to A^\sigma$ gives
the invariant primitive
\[
  S(x,z):=\int_0^1\alpha_{(x,tz)}(0,z)\,\mathrm{d}t,\qquad
  \mathrm{d}S=\alpha.
\]
Thus $S(x,0)=0$, $S=O(|z|^3)$ and $\mathrm{d}S=O(|z|^2)$. The constants are
independent of $\varepsilon$ since the flow in Step~1 agrees with the uncut
flow on the smaller tube.

Multiply $S$ by a compactly supported cutoff in the base variable $x\in
A^\sigma$ equal to one near $A^\sigma\cap\overline U$ and by an invariant
cutoff supported in $|z|<\varepsilon'$ and equal to one near $z=0$. Denote
the resulting function by $S_{\varepsilon'}$, taking $\varepsilon'$ small
enough that its support lies in the tube above. In cotangent coordinates
$(y,p)$ with $y=(x,z)\in L_A$, the translation
$(y,p)\mapsto(y,p-\mathrm{d}S_{\varepsilon'}(y))$ takes the graph of
$\alpha$ to the zero section on a smaller tube. An invariant cutoff in the
cotangent fibres at a comparable radius makes the translating Hamiltonian
compactly supported without changing its flow on the graph in the smaller
tube. Its $C^0$ norm is $O((\varepsilon')^3)$ and the $C^0$ norm of its
differential is $O((\varepsilon')^2)$.

Repeating the construction for $B_1$ near $L_B^\sigma=B^\sigma\times\{0\}$
gives \eqref{eq:normal-boundaries} with the same estimates. Since the
generating Hamiltonians have vanishing first jets along $A^\sigma$ and
$B^\sigma$, respectively, the isotopies fix these submanifolds pointwise and
preserve the normalized primitives there.

\step{3}{Action estimates}
Since $\mathcal T$ is finite, choose $\eta>0$ so that for each
$c\in\mathcal T$ the interval $[c-2\eta,c+2\eta]$ contains no action of the original pair
$(A,B)$. We show that $[c-\eta,c+\eta]$ remains free of actions throughout
the boundary isotopies. For each generating Hamiltonian $H_t$ in Steps~1
and~2, $\norm{H_t}_{C^1}\to 0$ uniformly in $t$ as the tube radii tend to
zero. Hence $\phi_H^t$ converges uniformly to the identity. The transported
primitives also converge uniformly. Indeed, Cartan's formula gives
\[
 \frac{\mathrm{d}}{\mathrm{d}t}(\phi_H^t)^*\lambda_X
 =\mathrm{d}\bigl((\lambda_X(X_{H_t})-H_t)\circ\phi_H^t\bigr).
\]
Since all isotopies are supported in a common compact set, the transported
primitive on $L_t:=\phi_H^t(L)$ satisfies
\[
    \norm{f_{L_t}\circ\phi_H^t-f_L}_{C^0}
    \leq C\int_0^t \bigl(\norm{\mathrm{d}H_s}_{C^0}+\norm{H_s}_{C^0}\bigr)
                 \,\mathrm{d}s\longrightarrow 0.
\]
If intersections with actions in $[c-\eta,c+\eta]$ existed for arbitrarily
small tube radii, compactness and the primitive estimate would give an
intersection of the original pair $(A,B)$ with action in the same interval,
a contradiction.

For the pair $(A^\sigma,B^\sigma)$ in $Z=X^\sigma$ we retain the Floer data
$(0,J_t^\sigma)$ of Step~1. In the chart \eqref{eq:normal-chart}, we first
extend these data to a neighborhood of $U\times\{0\}$ by setting
\[
    H_t^{\mathrm{prod}}(x,z):=0,\qquad
    J_t^{\mathrm{prod}}(x,z):=J_t^\sigma(x)\oplus i,
\]
where $i$ is the standard complex structure on the normal factor $\C^r$.
This product extension is $\sigma$-invariant and satisfies \ref{cond:H} and
\ref{cond:J} along $U\times\{0\}$. Keeping these conditions, we allow
generic invariant variations away from $Z$ to obtain regular Floer data on
$X$ as in \cite[Lem.~19]{SS}, with the auxiliary Hamiltonian
$\widetilde H_t$ sufficiently small in $C^1$ to keep all the intervals $[c-\eta,c+\eta]$
free of actions. The generators of the Floer complex in $Z$ remain the
intersections $A^\sigma\cap B^\sigma$. Their actions are unchanged because
the primitives on $A^\sigma$ and $B^\sigma$ are unchanged and $H^\sigma=0$.

The inclusions before and after perturbation are defined on different
complexes. We therefore use continuation from the new ambient complex
$\widetilde C$ back to $C_0$ to identify the induced maps on cohomology.

Let $G_{A,s}$ and $G_{B,s}$ generate the moving boundaries and let $H_{s,t}$
be the continuation Hamiltonian. For a continuation strip $w$ with input $x$
and output $y$, the action estimate with transported primitives gives
\[
\begin{aligned}
    \A(y)-\A(x)&\geq E(w)-\mathcal E,\\
    \mathcal E&:=\int_{\R}\left(\norm{G_{A,s}}_\infty+\norm{G_{B,s}}_\infty
       +\int_0^1\norm{\partial_s H_{s,t}}_\infty\,\mathrm{d}t\right)\mathrm{d}s.
\end{aligned}
\]

Indeed, differentiating the action with the transported primitives cancels
the boundary terms involving $\lambda_X$. In addition to the energy density
and the Hamiltonian variation, this leaves
$-G_{A,s}(w(s,0))+G_{B,s}(w(s,1))$.

By the estimates in Steps~1 and~2 and linear interpolation between zero and
$\widetilde H_t$, we can make the error $\mathcal E$ arbitrarily small in
both directions. For the chain homotopies from the composites to the
identity, contract each round trip by shortening the portion of the path
traversed in both directions. The same bound by the sum of the two errors
applies throughout the contraction. Choose the perturbations, including
those needed for regularity, so that the errors for both continuation maps
and both chain homotopies are less than $\eta$. Thus all these maps preserve
the upper subcomplexes for every $c\in\mathcal T$, giving
\eqref{dia:filtered-continuation}. This compares the inclusion maps for the
entire upper subcomplex even if additional generators appear during the
deformation.
\end{proof}

\subsection{Proof of the halving transfer}\label{subsec:halving-transfer}

\begin{lemma}[Isolation of a prescribed local summand]
\label[lemma]{lem:isolate-local-summand}
Suppose that the local cohomology groups at $c_q^{2k}$ and $c_q^k$ are
one-dimensional, with generators $e_q^{2k}$ and $e_q^k$, respectively. There
exist complexes $C$ in $X$ and $C_{\fix}$ in $Z$ satisfying the hypotheses
of \cref{lem:filtered-localization} and a common regular cutoff $a_+$ for
which the following diagrams commute.
\[
\begin{tikzcd}
    {H^*(C^{>a_+})} \arrow[r,"\iota^*"] \arrow[d,"\cong"']
        & {H^*(C)} \arrow[d,"\cong"] \\
    {\F e_q^{2k}} \arrow[r,"{j_{2k}^*}"'] & {B_{2k}^\vee}
\end{tikzcd}
\qquad
\begin{tikzcd}
    {H^*(C_{\fix}^{>a_+})} \arrow[r,"{\iota_{\fix}^*}"] \arrow[d,"\cong"']
        & {H^*(C_{\fix})} \arrow[d,"\cong"] \\
    {\F e_q^k} \arrow[r,"{j_k^*}"'] & {B_k^\vee}
\end{tikzcd}
\]
The vertical arrows are graded isomorphisms. The upper arrows are induced by
inclusion and the lower arrows are the restrictions of $j_{2k}^*$ and
$j_k^*$ to the indicated local summands.
\end{lemma}

\begin{proof}
By the action computation in \cref{subsec:folding}, the ambient and fixed
complexes have the same top action in product units,
$a:=a_{2H}(2ka_\gamma)=2a_H(ka_\gamma)$. Choose a common regular cutoff
$a_-<a$ isolating this level in both complexes.

Choose disjoint isolating neighborhoods of the intersections with action $a$
so that $\sigma$ permutes the neighborhoods. Since $x_q$ is fixed by
$\sigma$, its neighborhood is invariant. Let $\chi$ be a smooth invariant
cutoff supported in the neighborhood of $x_q$ and equal to one near $x_q$.
Move $A$ by the time-one flow of $-\delta\chi$ for small $\delta>0$. Near
$x_q$ the flow is the identity and the primitive increases by $\delta$.
Since the fixed pair inherits the restricted primitives, the action of $x_q$
rises to $a+\delta$ in both complexes. Compactness of the transition region,
disjoint from the intersection set, excludes new intersections there. Choose
$\delta$ smaller than both the original spectral gap and the energy cost of
Floer strips leaving the chosen isolating neighborhoods in either ordinary
problem. We now have two cutoffs
\[
       a_-<a<a_+:=a+\delta/2<a+\delta.
\]
The cutoff $a_-$ is used to compare the perturbed and unperturbed complexes
by continuation. The cutoff $a_+$ isolates the local summand at $x_q$ for
localization.

We next apply a $\sigma$-invariant Hamiltonian perturbation to make the two
Lagrangians transverse, choosing its size sufficiently small compared with
$\delta$ so that both $a_-$ and $a_+$ remain regular cutoffs. This can be
achieved by first perturbing the fixed parts inside $Z$, then adjusting
the normal tangent spaces at the fixed intersections, and finally
perturbing away from $Z$ in pairs of neighborhoods exchanged by $\sigma$.

We transport the invariant primitives chosen in \cref{subsec:folding} along
both Hamiltonian isotopies and choose ordinary regular Floer data with zero
auxiliary Hamiltonian on both sides. For each $\delta$, take the transverse
perturbation sufficiently small that the actions in each isolating
neighborhood differ from its perturbed level $a$ or $a+\delta$ by less than
$\delta/4$. This is possible by isolation and continuity of the transported
primitives. We take the perturbations to be $o(\delta)$ in the smooth
topology and the ordinary strip data to converge smoothly as $\delta\to0$.
Denote the resulting complexes in $X$ and
$Z$ by $C_\delta$ and $C_{\fix}$, graded using the $2H$ and $H$ models,
respectively.

We give the continuation argument in $X$. The inclusion factors as
\[
    C_\delta^{>a_+}\hookrightarrow C_\delta^{>a_-}\hookrightarrow C_\delta.
\]
The complex $C_\delta^{>a_-}$ splits as a direct sum of local complexes, and
$C_\delta^{>a_+}$ is the summand at $x_q$. Indeed, action differences in the
wider window are $O(\delta)$. As in the proof of \cref{lem:odd-image},
strips leaving an isolating neighborhood have a uniform positive energy
cost. Otherwise, translating a sequence of strips at the first exit and
passing to a zero-energy limit would give a stationary solution on the
boundary of the neighborhood, contrary to isolation.

We remove the perturbation $-\delta\chi$ by ordinary continuation, taking
the regular perturbation of the original pair equally small. The
continuation error is $O(\delta)$, and the same estimate holds for the
reverse continuation and the chain homotopies for the round trips. For
$\delta$ sufficiently small, these errors are less than the gap at $a_-$.
Only $a_-$ is needed in this comparison, since $a_+$ serves to isolate $x_q$
before the perturbation is removed. Using the ordinary comparison of
\cref{subsec:folding} gives the commutative diagram
\begin{equation}\label{dia:continuation}
\begin{tikzcd}
    {H^*(C_\delta^{>a_-})} & {H^*(C_\delta)} \\
    {E_{2k}^\vee} & {B_{2k}^\vee}
    \arrow["{\iota_{\delta,-}^*}", from=1-1, to=1-2]
    \arrow["\cong"', from=1-1, to=2-1]
    \arrow["\cong"', from=1-2, to=2-2]
    \arrow["{j_{2k}^*}", from=2-1, to=2-2]
\end{tikzcd}
\end{equation}
The horizontal arrows are induced by inclusion, and the vertical arrows are
continuation isomorphisms.

For continuation strips between generators in the wider window, the action
difference and the continuation error are both $O(\delta)$. The same
first-exit argument shows that continuation preserves each local summand
and restricts to local continuation on it. Restricting the left vertical
map in \eqref{dia:continuation} to $H^*(C_\delta^{>a_+})$ therefore
identifies the map induced by $C_\delta^{>a_+}\hookrightarrow C_\delta$ with
the restriction of $j_{2k}^*$ to $\F e_q^{2k}$.

The same argument in $Z$ gives the second diagram in the statement. By
\cref{subsec:folding}, the cutoff $a_-$ in $Z$ corresponds to $a_-/2$ in the
$H$ model, and $x_q$ determines the short chord starting at $q$. Thus the
inclusion induces the restriction of $j_k^*$ to $\F e_q^k$ even when the two
short chords have the same local degree.

Return to the transversely perturbed pair defining $C_\delta$ and
$C_{\fix}$. The compactly supported $\sigma$-invariant Hamiltonian isotopies
preserve \ref{enu:ss1}--\ref{enu:ss4} with $N=0$. We now apply
\cref{lem:regular-invariant-data} to this pair with both cutoffs $a_-$ and
$a_+$. Denote the resulting complex in $X$ by $C$. At $a_+$,
diagram~\eqref{dia:filtered-continuation} identifies the inclusion-induced
map for $C$ with that for $C_\delta$, giving the first diagram in the
statement. The Lagrangians and Floer data in $Z$ remain unchanged, so the
second diagram is unaffected.
\end{proof}

\begin{proof}[Proof of \cref{prop:halving}]
Choose $C$, $C_{\fix}$ and $a_+$ as in \cref{lem:isolate-local-summand}.
Suppose that $j_{2k}^*(e_q^{2k})=0$. By the first diagram in that lemma, the
inclusion $C^{>a_+}\hookrightarrow C$ induces the zero map $\iota^*$ on
ordinary cohomology.

\step{1}{Vanishing on Borel cohomology}
By \cref{lem:finite-slope,lem:isolate-local-summand} and \cref{prop:visible}\textup{(i)},
$H^*(C^{>a_+})$ and $H^*(C)$ are one-dimensional, concentrated in
degrees $d=\deg e_q^{2k}$ and $\beta$, respectively.

Let $\epsilon\colon C_{\rm Borel}\to C$ denote evaluation at $u=0$. Together
with multiplication by $u$, it gives the long exact sequence~\cite[(45),
(69)]{SS}
\[
  \cdots\to H^{j-1}_{\rm Borel}(C)\xrightarrow{\cdot u}H^j_{\rm Borel}(C)
  \xrightarrow{\epsilon^*}H^j(C)\to H^j_{\rm Borel}(C)
  \xrightarrow{\cdot u}H^{j+1}_{\rm Borel}(C)\to\cdots .
\]
Since $C$ is finite-dimensional, $C[[u]]$ is finite free over $R$ and each
total degree involves only finitely many powers of $u$. Thus
$H^*_{\rm Borel}(C)$ is finitely generated over $R$. By exactness, the dimensions over
$\F$ of the kernel and cokernel of multiplication by $u$ on this module sum
to $\dim_{\F}H^*(C)=1$. In the decomposition over the principal ideal domain
$R$, each copy of $R$ contributes one to this sum and each cyclic torsion
summand $R/(u^a)$, $a\ge1$, contributes two~\cite[Lem.~13]{SS}. Hence
$H^*_{\rm Borel}(C)$ is free of rank one, and $\epsilon^*$ induces a graded
isomorphism
\[
    H^*_{\rm Borel}(C)/uH^*_{\rm Borel}(C)\cong H^*(C).
\]
Let $x$ be the nonzero class in $H^\beta(C)$. A \emph{homogeneous lift} of
$x$ is a class $\widetilde x\in H^\beta_{\rm Borel}(C)$ satisfying
$\epsilon^*(\widetilde x)=x$. The graded isomorphism above ensures that such
a lift exists. By Nakayama's lemma, any such lift generates
$H^*_{\rm Borel}(C)$ over $R$. The same argument shows that
$H^*_{\rm Borel}(C^{>a_+})$ is free of rank one over $R$ with a generator
in degree $d$.

Since $\epsilon$ commutes with inclusion, the induced $R$-linear map
\[
    \iota_{\rm Bor}\colon H^*_{\rm Borel}(C^{>a_+})\longrightarrow H^*_{\rm Borel}(C)
\]
reduces modulo $u$ to $\iota^*=0$. Its image therefore lies in
$uH^*_{\rm Borel}(C)$, whose lowest degree is $\beta+1$. Since $\iota_{\rm Bor}$
preserves degree and $d\le\beta$, it vanishes on the generator and hence on
the entire module.

\step{2}{Apply filtered localization}
Invert $u$ and apply \cref{lem:filtered-localization} at $a_+$. The upper
horizontal map vanishes by Step~1. Since both vertical maps are
isomorphisms, the lower horizontal map
$\iota_{\fix}^*\otimes_{\F}\mathrm{Id}_{\mathbb K}$ also vanishes. Extension
of scalars from $\F$ to $\mathbb K$ is faithful, so $\iota_{\fix}^*=0$. The
second diagram in \cref{lem:isolate-local-summand} now gives
$j_k^*(e_q^k)=0$.
\end{proof}

\begin{remark}[Compatible Hamiltonians for successive halvings]
\label[remark]{rem:common-hamiltonians}
Let $r$ be a positive odd integer, let $\ell\ge 1$, and set $k_j:=2^j r$ for
$0\leq j\leq\ell$. To apply \cref{prop:halving} successively to the iterates
\[
    \gamma^{k_\ell},\ \gamma^{k_{\ell-1}},\ \ldots,\ \gamma^{k_0},
\]
we choose compatible finite-slope Hamiltonians as follows.

Since the chord spectrum $\mathcal S(\alpha,\Lambda)$ is locally finite and
there are only finitely many iterates under consideration, we can choose a
radial Hamiltonian $H$ with regular final slope $\tau>ra_\gamma$
sufficiently close to $ra_\gamma$ so that
\[
    (k_j a_\gamma,\,2^j\tau]\cap\mathcal S(\alpha,\Lambda)=\varnothing,
    \qquad 0\leq j\leq\ell.
\]
Set $H_j:=2^jH$. For each $1\leq j\leq\ell$, we apply \cref{prop:halving}
with $H_{j-1}$ and $2H_{j-1}=H_j$.

For each intermediate iterate $\gamma^{k_j}$, $1\leq j<\ell$, the same
Hamiltonian $H_j$ is used for the short chord in the comparison between
$k_{j+1}$ and $k_j$, and for the long chord in the comparison between $k_j$
and $k_{j-1}$. The auxiliary Floer data in these two comparisons may differ.

Whenever the local cohomology at $c_q^{k_j}$ has rank one, the filtered
continuation argument at the wider cutoff $a_-$ and the local energy
estimates in the proof of \cref{lem:isolate-local-summand} show that the
continuation isomorphisms preserve this summand and commute with the
inclusion-induced maps. Consequently, both comparisons identify the same
restriction
\[
    j_{k_j}^*\big|_{\F e_q^{k_j}}\colon \F e_q^{k_j}\longrightarrow B_{k_j}^\vee.
\]
This identification is particularly important when both local groups have
rank one and $\deg e_p^{k_j}=\deg e_q^{k_j}$, since the grading alone cannot
distinguish the two local generators.
\end{remark}

\pagebreak[3]
By applying the contrapositive of \cref{prop:halving} repeatedly,
we obtain the following criterion for determining the birth degree.

\begin{corollary}[A criterion for the birth degree]\label[corollary]{cor:ordered-birth}
Let $K=2^\ell r$ with $r$ odd and $\ell\ge1$. Suppose that $c_p^K$ and
$c_q^K$ both have local homology of rank one. For $0\le i\le\ell$, let
$e_p^{2^i r}$ and $e_q^{2^i r}$ denote the local cohomology generators at
$c_p^{2^i r}$ and $c_q^{2^i r}$, respectively. These generators are well
defined by \eqref{eq:smith}.
Assume that the real points can be labelled so that
\[
 \deg e_q^{2^i r}\le\deg e_p^{2^i r}\qquad(1\le i\le\ell).
\]
Then at action $Ka_\gamma$,
\[
 \beta=\deg e_q^K\le\deg e_p^K=\kappa.
\]
Moreover, in the models of \cref{rem:common-hamiltonians},
$j_k^*(e_q^k)\ne0$ for $k=2^i r$, $0\le i\le\ell$.
\end{corollary}

\begin{proof}
By \eqref{eq:smith}, if $r(c^2)=1$, then $r(c)\le1$ and $r(c)$ is odd,
so $r(c)=1$. Successive halvings therefore give local rank one at both
real points for every iterate $2^i r$, $0\le i\le\ell$.
At the odd iterate $r$, \cref{lem:odd-image} gives $j_r^*(e_q^r)\ne0$.
For $k=2^i r$ with $0\le i<\ell$, the iterate $\gamma^{2k}$ is visible.
Dualizing \eqref{eq:finite-sum} gives
\[
 E_{2k}^\vee=\F e_p^{2k}\oplus\F e_q^{2k}.
\]
Since $j_{2k}^*$ is a graded surjection onto $B_{2k}^\vee$, the birth
degree $\beta$ at $2ka_\gamma$ equals either $\deg e_p^{2k}$ or
$\deg e_q^{2k}$. Hence $\deg e_q^{2k}\le\beta$ by hypothesis.
The contrapositive of \cref{prop:halving} gives
\[
 j_k^*(e_q^k)\ne0\quad\Longrightarrow\quad j_{2k}^*(e_q^{2k})\ne0.
\]
Induction gives $j_k^*(e_q^k)\ne0$ for every $k=2^i r$, $0\le i\le\ell$.
In particular, $j_K^*(e_q^K)\ne0$ and $B_K^\vee$ is concentrated in
the birth degree at $Ka_\gamma$. Hence $\beta=\deg e_q^K$, and
\eqref{eq:local-connection} gives $\kappa=\deg e_p^K$.
\end{proof}


\section{Multiplicity of brake orbits}\label{sec:visible-count}
\subsection{Counting visible actions}
Throughout this section suppose that $Y$ is real dynamically convex
and carries finitely many prime brake orbits.
We compute the degrees of the bars crossing the two boundaries of the
action window and then count the visible actions inside it. Neither
step uses the halving transfer.

\begin{lemma}[Degrees at the CIJT cutoffs]\label[lemma]{lem:window}
For every sufficiently small $\eta>0$, there exist CIJT events with
arbitrarily large common index jump $R$ and action window $(C-\eta,C)$
such that
\[
 d(C-\eta)=R-n,\qquad d(C)=R.
\]
\end{lemma}
\begin{proof}
Let $a_0$ be the least visible action. For sufficiently small $\tau>0$,
we have $d(\tau)=0$ by \cite[Sec.~2.1.5]{KKK}, as $L$ is a disk.
Since the persistence maps
across invisible actions are isomorphisms, $d^-=0$ at $a_0$, and hence
$\kappa=1$. Choose a local class of degree one at $c^k$ with $c$ prime.
By \cref{prop:local}\textup{(i)} and \eqref{eq:growth},
$1\ge i_{L_0}(c^k)\ge k$. Thus $k=1$ and $i_{L_0}(c)=1$. Let $\gamma_0$ be the
double of $c$. By reflection and total rank two
(\cref{prop:local}\textup{(ii)} and \cref{prop:visible}\textup{(ii)}), both prime Reeb
chords of $\gamma_0$ have local homology of rank one in degree one.
We may take either chord as $c_0$.

We choose a CIJT event so that the last visible action before the window
$(C-\eta,C)$ is $(K_0-1)a_0$, where $K_0$ is the iteration number selected
for $\gamma_0$. This will determine $d(C-\eta)$ from the local homology
of an odd iterate of $c_0$. The difficulty is that a chord of action
less than $a_0$ may be invisible while some of its iterates are visible.

List the prime brake orbits with a visible iterate as $\gamma_i$, including
$\gamma_0$, and write $a_i:=a_{\gamma_i}$ and $P_i:=P_{\gamma_i}$. By local finiteness, for every
sufficiently small $0<\eta<\min_i a_i$ we have
\[
 sa_i<a_0+\eta\quad\Longrightarrow\quad sa_i\le a_0
 \qquad\text{for all $i$ and all integers $s\ge1$.}
\]
Take an integer $M>(a_0+\eta)/\min_i a_i$ and an even integer $D$ divisible by the
orders of all root-of-unity eigenvalues of the maps $P_i$.
Applying \hyperlink{lc:sequences}{\textup{(LC4)}} with
$2D\operatorname{lcm}(1,\ldots,M)$ in place of $D$, we choose a CIJT
event with arbitrarily large $R>n$ and $K_i=K_{\gamma_i}>M$ satisfying
\[
 2Ds\mid K_i\qquad\text{for every $i$ and every integer $1\le s\le M$.}
\]
In particular, $K_0-1$ is odd and coprime to $D$, hence admissible for $P_0$.
By \hyperlink{lc:adjacent}{\textup{(LC2)}} and \eqref{eq:admissible}, both Reeb chords of
$\gamma_0^{K_0-1}$ have local homology of rank one in degree
\[
 g:=i_{L_0}(c_0^{K_0-1})
   =R-(n-1)-i_{L_1}(c_0)-S^+_{P_0}(1)\le R-n.
\]
Thus $(K_0-1)a_0$ is visible and lies below $C-\eta$ since $\eta<a_0$.
Let $A$ be the last visible action below $C-\eta$, carried by an iterate of $\gamma_i$. Since $K_i a_i>C-\eta$, for some integer $s\ge1$ we have
\[
 (K_0-1)a_0\le A=(K_i-s)a_i<C-\eta.
\]
Writing $\delta_i:=C-K_i a_i\in(0,\eta)$, we obtain
$sa_i\le a_0+\delta_0-\delta_i<a_0+\eta$. Hence $sa_i\le a_0$ and $s\le M$.

Choose a prime Reeb chord $c_i$ of $\gamma_i$ such that $c_i^{K_i-s}$ is
visible. Since $2Ds\mid K_i$, the integer $\ell:=K_i/s-1$ is odd and
coprime to $D$. Every root-of-unity eigenvalue of $P_i^s$ has order
dividing $D$, so $\ell$ is admissible for $P_i^s$. Applying
\eqref{eq:admissible} to $c_i^{K_i-s}=(c_i^s)^\ell$ gives
\[
 \HW_*^{\loc}(c_i^{K_i-s};\F)\ne0
 \quad\Longrightarrow\quad \HW_*^{\loc}(c_i^s;\F)\ne0.
\]
Thus $sa_i$ is visible, so $sa_i=a_0$ by minimality. By \cref{prop:visible}\textup{(ii)},
$\gamma_i^s$ is the unique visible iterate at $a_0$, namely $\gamma_0$.
Since $\gamma_0$ is prime, $i=0$ and $s=1$. Therefore $A=(K_0-1)a_0$.
The bar born at $A$ persists to $C-\eta$, giving $d(C-\eta)=g$.

By \eqref{eq:earlier}--\eqref{eq:selected} and \cref{prop:local}\textup{(i)}, all births below $C$ have degree at most $R$, so $d(C)\le R$.
The first visible action above $C$ exists by \cref{prop:visible}\textup{(ii)}.
By \eqref{eq:later} and \cref{prop:local}\textup{(i)}, its killing degree
satisfies $d(C)+1\ge R+1$. Thus $d(C)=R$.
Since $g\le R-n$, the window contains a visible action. At the first
one, \eqref{eq:selected} gives $g+1\ge R-(n-1)$. Hence $d(C-\eta)=g=R-n$.
\end{proof}

\begin{corollary}\label[corollary]{cor:window-count}
Let $(C-\eta,C)$ be an action window as in \cref{lem:window}. List its
visible actions as $A_1<\cdots<A_N$, where
\[
 N:=\#\{A\in(C-\eta,C): A\text{ is a visible action}\}.
\]
Denote the killing and birth degrees at $A_s$ by $\kappa_s$ and $\beta_s$,
respectively. Then
\[
 \kappa_1=R-(n-1),\qquad \beta_N=R,
\]
and
\begin{equation}\label{eq:count}
 \#\mathcal P\ge N=n+\sum_{s=1}^N(\kappa_s-\beta_s).
\end{equation}
\end{corollary}
\begin{proof}
By \cref{lem:window}, the degree changes across the window, so $N\ge1$.
At the first and last visible actions we have
\[
 \kappa_1=d(C-\eta)+1=R-(n-1),\qquad \beta_N=d(C)=R.
\]
Summing \eqref{eq:birth-change} over the visible actions gives
\[
 n=d(C)-d(C-\eta)=\sum_{s=1}^N(1+\beta_s-\kappa_s).
\]
By \hyperlink{lc:action}{\textup{(LC3)}}, each prime brake orbit contributes at most
one visible action to the window. Hence $\#\mathcal P\ge N$.
\end{proof}

To obtain a lower bound for $N$ from \eqref{eq:count}, we seek conditions
ensuring that the birth degree is no greater than the killing degree,
i.e., $\beta_s\le\kappa_s$. \Cref{cor:ordered-birth} provides a sufficient
condition. Under $L_0$-nondegeneracy, this condition is readily verified
since the difference of the two $L_0$-indices is constant over even
iterates by \eqref{eq:evenlower}.

\begin{proof}[Proof of \cref{thm:transverse}]
Suppose that $\mathcal P$ is finite. For every prime brake orbit $\gamma$
with real points $p,q$ and every $k\ge1$, we claim that the birth and
killing degrees at action $ka_\gamma$ satisfy
\[
 \beta=\min\{i_{L_0}(c_p^k),i_{L_0}(c_q^k)\},\qquad
 \kappa=\max\{i_{L_0}(c_p^k),i_{L_0}(c_q^k)\}.
\]
Indeed, for either prime Reeb chord $c$ of $\gamma$, the local homology
of $c^k$ has rank one in degree $i_{L_0}(c^k)$ by
\cref{prop:local}\textup{(i)}. For odd $k$, the
two degrees agree by reflection, so $\beta=\kappa$ by \eqref{eq:local-connection}.
For even $k$, the claim follows from \cref{cor:ordered-birth} and \eqref{eq:evenlower}.

Now choose a window as in \cref{lem:window}.
Every prime brake orbit contributes exactly one visible action. These
actions are distinct by uniqueness of the visible iterate at each action,
so $N=\#\mathcal P$. At the selected even iterate of $\gamma_s$ carrying
$A_s$, the above formulas and \eqref{eq:evenlower} give
\[
 \kappa_s-\beta_s=\delta_{L_0}(\gamma_s)\ge0.
\]
Substitution in \eqref{eq:count} proves \eqref{eq:transverse-count}
and the lower bound.
\end{proof}

\begin{corollary}\label[corollary]{cor:equal-bases}
Under the hypotheses of \cref{thm:transverse}, suppose there are finitely many prime brake orbits. Then at least $n$ prime brake orbits have vanishing $L_0$-index discrepancy.

Moreover, there are exactly $n$ prime brake orbits if and only if the discrepancy vanishes for every prime brake orbit.
\end{corollary}
\begin{proof}
By \eqref{eq:transverse-count},
\[
 n=\sum_{\gamma\in\mathcal P}(1-\delta_{L_0}(\gamma)).
\]
Each positive summand equals one and occurs precisely when the discrepancy
vanishes. The equality criterion follows from \cref{thm:transverse}\textup{(ii)}.
\end{proof}

\subsection{Multiplicity without nondegeneracy}
In the nondegenerate case, the local homology of a Reeb chord $c$ is
concentrated in degree $i_{L_0}(c)$. In the degenerate case, its support
may contain interior degrees of the local grading interval, so the index
iteration formulas alone no longer suffice to compare the local degrees.

By \cref{prop:local}\textup{(iv)}, visibility is preserved under doubling.
In the opposite direction, the following lemma shows that nonvanishing
at either endpoint of the local grading interval is preserved under halving.
This will allow us to verify the degree inequalities in \cref{cor:ordered-birth}
at the first and last visible actions of a CIJT window.

\begin{lemma}\label[lemma]{lem:extreme}
Suppose that $c$ and its doubled Reeb chord $c^2$ are isolated. Then
\[
\begin{aligned}
 \HW^{\loc}_{i_{L_0}(c^2)}(c^2;\F)\ne 0
 &\quad\Longrightarrow\quad
 \HW^{\loc}_{i_{L_0}(c)}(c;\F)\ne 0,\\[4pt]
 \HW^{\loc}_{i_{L_0}(c^2)+\nu_{L_0}(c^2)}(c^2;\F)\ne 0
 &\quad\Longrightarrow\quad
 \HW^{\loc}_{i_{L_0}(c)+\nu_{L_0}(c)}(c;\F)\ne 0.
\end{aligned}
\]
In either case, both local wrapped Floer homology groups have total rank one, i.e.,
\[
 r(c)=r(c^2)=1.
\]
\end{lemma}
\begin{proof}
Let $L_c$ denote the germ of $\phi_H^1(\widehat L)$ at the endpoint
$z_+$ of the Hamiltonian lift of $c$. We choose $H$ and the cotangent
coordinates at $z_+$ as in \cite[proof of Lem.~6.1]{RankOne}. The point $z_+$ is also the midpoint
of the Hamiltonian lift of $c^2$ for $2H$. The local intersection models
at $z_+$ for $c$ and $c^2$ are $(L_c,\widehat L)$ and $(L_c,\rho L_c)$,
respectively.

In these $\rho$-invariant cotangent coordinates $T^*U$, we have
$L_c=\operatorname{Gr}(\mathrm{d}f)$. Let $B:=\rho|_U$ and write
$U=U^+\oplus U^-$ for the decomposition into the positive and negative
eigenspaces of $B$. Since $\rho$ is anti-symplectic and preserves both
Lagrangian summands, it takes the form
\[
 \rho(u,\eta)=(Bu,-B^*\eta).
\]

We use fiber translations to reduce both intersection problems to those
of exact graphs and zero sections. For $c$, write $f_+(u_+):=f(u_+,0)$ and extend $f_+$ constantly in the
$U^-$-direction. Since $\widehat L=0_{U^+}\times T_0^*U^-$, translation
by $-\mathrm{d}(f-f_+)$ preserves $\widehat L$ and takes the pair
$(L_c,\widehat L)$ to
\[
 \bigl(\operatorname{Gr}(\mathrm{d}f_+)\times 0_{U^-},\;
       0_{U^+}\times T_0^*U^-\bigr).
\]
The intersection in the second factor is transverse.
For $c^2$, since $\rho L_c=\operatorname{Gr}(\mathrm{d}(-f\circ B))$,
translation by $\mathrm{d}(f\circ B)$ takes the pair $(L_c,\rho L_c)$ to
\[
 \bigl(\operatorname{Gr}(\mathrm{d}g),0_U\bigr),\qquad g:=f+f\circ B.
\]
In particular, $g$ is $B$-invariant and $g|_{U^+}=2f_+$.

We next compare the reduced generating functions of $g$ and $2f_+$
on their respective Hessian kernels.
Put $T:=\ker D^2g(0)$. Since $g$ is $B$-invariant, $D^2g(0)$ is block
diagonal with respect to the decomposition $U=U^+\oplus U^-$. Hence
\[
 \ker D^2(g|_{U^+})(0)=T\cap U^+.
\]
Choose a $B$-invariant inner product on $U$ and put $V:=T^\perp$.
Since $T$ is $B$-invariant, so is $V$. Let $\pi_V:U\to V$ denote the
orthogonal projection. The restrictions of $D^2g(0)$ to $V$ and
$V\cap U^+$ are nondegenerate. By the implicit function theorem,
there is a unique local solution $v=\psi(w)$ of
\[
 \pi_V\nabla g(w+v)=0,\qquad w\in T,\quad v\in V.
\]
Since $\pi_V$ commutes with $B$ and $\nabla g$ is $B$-equivariant,
uniqueness gives $\psi(Bw)=B\psi(w)$.
Thus, for $w\in T\cap U^+$, $\psi(w)\in V\cap U^+$ and solves
the projected critical equation for $g|_{U^+}$. Therefore, the reduced function
$G(w):=g(w+\psi(w))$ restricts to the reduced function
for $2f_+$ on $T\cap U^+$.

Use the graded local generating-function comparison of
\cite[Lem.~3.9]{RankOne}, separately for each chord.
Writing $C_j$ for the local critical groups and using invariance
under positive scaling, we have
\begin{equation}\label{eq:reduced-critical-groups}
 \begin{aligned}
 \HW^{\loc}_{i_{L_0}(c^2)+j}(c^2;\F)&\cong C_j(G,0;\F),\\
 \HW^{\loc}_{i_{L_0}(c)+j}(c;\F)&\cong C_j(G|_{T\cap U^+},0;\F).
 \end{aligned}
\end{equation}
The dimensions of $T$ and $T\cap U^+$ are $\nu_{L_0}(c^2)$ and $\nu_{L_0}(c)$,
respectively. If the two nullities agree, then $T\cap U^+=T$.
In this case the two local wrapped Floer homology groups on the left
are isomorphic for every $j\in\Z$.

Nonvanishing of the top critical group on the Hessian
kernel forces a strict local maximum and rank one
\cite[Prop.~2.6(i)]{Maz}. Applying the same criterion to the negative
function and using local Morse duality gives the corresponding
minimum criterion. Restriction to $T\cap U^+$ preserves either
extremum, hence the corresponding endpoint and rank one.
If $T\cap U^+=\{0\}$, its only critical group is in degree zero,
so both endpoint assertions hold.
\end{proof}

\begin{proof}[Proof of \cref{prop:local}\textup{(iii)} for even $k$]
Let $P$ be the restricted linearized return map of $c^2$ and $F_m$ the endpoint of the
linearized flow along $c^m$ on $\xi$. In the real trivialization of
\cref{subsec:indices}, write $U:=\operatorname{diag}(\mathrm{Id},-\mathrm{Id})$
for the matrix of $\mathrm{d}\rho|_\xi$ at both endpoints. Then
$\Fix U=L_0$ and $P^m=UF_m^{-1}UF_m$ (see \cite[Def.~4.8]{ZWZ}).
Thus for every $m\mid k$,
\[
 \nu_{L_0}(c^m)=\dim\bigl(L_0\cap\ker(P^m-\mathrm{Id})\bigr)
 =\dim\bigl(L_0\cap\ker(P-\mathrm{Id})\bigr)
\]
by admissibility. Write $k=2^\ell r$ with $r$ odd. Since $r$ is admissible
for $P$, the odd case of \cref{prop:local}\textup{(iii)} gives
\eqref{eq:admissible} for $r$.
Each successive doubling from $c^r$ to $c^k$ preserves the nullity.
Thus $T\cap U^+=T$ at each step, and the two critical groups in
\eqref{eq:reduced-critical-groups} coincide. Composing the resulting graded
isomorphisms with \eqref{eq:admissible} for $r$ gives
\eqref{eq:admissible} for $k$.
\end{proof}

By \eqref{eq:selected}, a local class at an endpoint of the CIJT interval
lies at the corresponding endpoint of its local grading interval. We can
therefore apply \cref{lem:extreme} to the first and last visible actions.
The proof of the following proposition uses the halving transfer via
\cref{cor:ordered-birth}.

\begin{proposition}[Purity of the first and last visible actions]\label[proposition]{prop:edge}
In every window of \cref{lem:window} the following hold.
\begin{enumerate}[label=\textup{(\roman*)},nosep]
\item At each visible action, if $\kappa=R-(n-1)$ or $\beta=R$, then $\beta\le\kappa$.
\item The first and last visible actions are pure and satisfy
\begin{equation}\label{eq:pure-edges}
 \kappa_1=\beta_1=R-(n-1),\qquad \kappa_N=\beta_N=R .
\end{equation}
They are carried by distinct prime brake orbits.
\end{enumerate}
\end{proposition}
\begin{proof}
\textup{(i)} Assume that $\kappa=R-(n-1)$ or $\beta=R$. Suppose for
contradiction that $\beta>\kappa$, and let $\gamma^K$ be the selected
iterate. By \eqref{eq:selected}, at least one of the two chords has
nonzero local homology at an endpoint of its local grading interval.
\Cref{lem:extreme} and \cref{prop:visible}\textup{(ii)} therefore imply that both
chords have local homology of rank one. Label the two real points $p,q$
so that
\[
 \deg e_q^K=\kappa<\beta=\deg e_p^K.
\]
Both local groups retain rank one under halving by \eqref{eq:smith}.

Let $j$ range over the even iteration numbers in the successive
halvings $K,K/2,\ldots$ up to the first odd iterate.
If $\kappa=R-(n-1)$, then by \eqref{eq:selected} and local support,
\[
 \deg e_q^K=i_{L_0}(c_q^K)=R-(n-1)\le i_{L_0}(c_p^K).
\]
Applying \cref{lem:extreme} at each halving and \eqref{eq:evenlower} for even iterates gives
\[
 \deg e_q^j=i_{L_0}(c_q^j)\le i_{L_0}(c_p^j)\le \deg e_p^j.
\]
Similarly, if $\beta=R$, the local homology at $p$ reaches the upper
endpoint of its local grading interval at $K$. It reaches its own upper endpoint at every halving. By \eqref{eq:evenlower}--\eqref{eq:evenkernel}, the upper index at $q$ is at most the upper index at $p$ for each such $j$. Hence again
\[
 \deg e_q^j\le i_{L_0}(c_q^j)+\nu_{L_0}(c_q^j)
 \le i_{L_0}(c_p^j)+\nu_{L_0}(c_p^j)=\deg e_p^j.
\]
In either case \cref{cor:ordered-birth} gives $\beta=\deg e_q^K=\kappa$,
contradicting $\beta>\kappa$.

\textup{(ii)} By \cref{cor:window-count}, $\kappa_1=R-(n-1)$ and $\beta_N=R$.
Part~\textup{(i)} gives $\beta_1\le R-(n-1)$ and $\kappa_N\ge R$.
The opposite inequalities follow from \eqref{eq:selected} and local
support. Since $R-(n-1)<R$ for $n\ge2$, the two visible actions are distinct.
By \hyperlink{lc:action}{\textup{(LC3)}}, each prime brake orbit contributes at most
one visible action to the window. Hence the first and last visible actions are carried by distinct
prime brake orbits.
\end{proof}

\begin{proof}[Proof of \cref{thm:three}]
Assume there are only finitely many prime brake orbits. Take a window
as in \cref{lem:window}. By \cref{prop:edge}\textup{(ii)}, the first and last
visible actions are distinct and each contributes one to the degree change across the window.
Hence
\[
 \sum_{s=2}^{N-1}(1+\beta_s-\kappa_s)=n-2>0.
\]
There must be a visible action strictly between them. Thus
$\#\mathcal P\ge N\ge3$.
\end{proof}

\begin{remark}\label[remark]{rem:five}
When $n=3$, the local degrees in the CIJT window lie in $\{R-2,R-1,R\}$.
Thus $\beta>\kappa$ would imply either $\kappa=R-2$ or $\beta=R$,
contradicting \cref{prop:edge}\textup{(i)}. Hence $\beta\le\kappa$ at
every visible action in the window.

Moreover, if the window contains exactly three visible actions, then
\eqref{eq:count} gives $\beta_s=\kappa_s$ for every $s$.
Since the degree of the filtered group increases by one at each visible
action, the three pairs $(\kappa_s,\beta_s)$, in increasing action order, are
\[
 (R-2,R-2),\qquad (R-1,R-1),\qquad (R,R).
\]
This is in particular the case when there are exactly three prime brake orbits.
\end{remark}

It is natural to ask whether the above argument can be extended to
establish the conjectured lower bound of $n$ prime brake orbits in higher
dimensions. The following two remarks illustrate the difficulties arising
from the rank-one counting argument and the structure of local wrapped
Floer homology, respectively.

\begin{remark}[Limitations of the rank-one counting argument]
For $n\ge4$, the CIJT interval contains at least two interior degrees.
Consequently, \cref{prop:edge}\textup{(i)} does not exclude the possibility that
\[
 R-(n-1)<\kappa<\beta<R.
\]
For example, the three successive pairs
\begin{equation}\label{eq:obstruction}
 (\kappa,\beta)=(R-(n-1),R-(n-1)),\quad (R-(n-2),R-1),\quad (R,R)
\end{equation}
satisfy \eqref{eq:count} and both endpoint rules. An ordinary
filtered chain complex realizing these data starts with an incoming
cycle $x$ of degree $R-n$. At the first action add two generators
of degree $R-(n-1)$ with differential $x$ on both. At the second add a
generator of degree $R-(n-2)$ killing their sum and a cycle $z$ of
degree $R-1$. At the third add two generators of degree $R$ with
differential $z$ on both. Every regular sublevel in this window has
rank one.

By \eqref{eq:count}, the bound $N\ge n$ is equivalent to
$\sum_{s=1}^N(\kappa_s-\beta_s)\ge0$ in the chosen window.
For $n=4$, if $N<4$, then $N=3$ by the proof of \cref{thm:three}.
By \cref{prop:edge}\textup{(ii)}, $\beta_1=R-3$ and $\kappa_3=R$.
Since the filtered degree is constant between consecutive visible
actions, $\kappa_{s+1}=\beta_s+1$. Hence
\[
 (\kappa_2,\beta_2)=(R-2,R-1).
\]
Thus the three pairs are necessarily those in \eqref{eq:obstruction}.
\end{remark}

\begin{remark}[A local model with two nonzero critical degrees]
One may ask whether the two interior degrees occurring in
\eqref{eq:obstruction} can be realized by the local generating-function
model in the proof of \cref{lem:extreme}. We give an example illustrating
this possibility.

Put $m:=n-1\ge3$. For $(x,z)\in\R^{m-1}\times\R$, let
\[
 G(x,z):=z\bigl(3z^2-|x|^2\bigr),\qquad B(x,z):=(-x,z).
\]
Since $G$ is $B$-invariant, we have $G=f+f\circ B$ with $f:=G/2$.
The gradient of $G$ is $(-2zx,9z^2-|x|^2)$ and vanishes only at the
origin. Since $D^2G(0)=0$, the reduced generating function is $G$ itself.

Since $G$ is homogeneous, its zero sublevel set in the closed unit ball
is the cone $CK_G$ over
\[
 K_G:=\{G\le0\}\cap S^{m-1}.
\]
On the unit sphere, $G=z(4z^2-1)$. Thus $K_G$ is the disjoint
union of a contractible cap $z\le-1/2$ and a band $0\le z\le1/2$
homotopy equivalent to $S^{m-2}$. Hence
\[
 C_j(G,0;\F)\cong H_j(CK_G,K_G;\F)\cong
 \begin{cases}
  \F,& j=1,m-1,\\
  0,& \text{otherwise}.
 \end{cases}
\]
After a shift by $R-(n-1)$, the two nonzero degrees are $R-(n-2)$ and
$R-1$, precisely the two interior degrees in \eqref{eq:obstruction}.

Moreover, in the notation of the proof of \cref{lem:extreme}, we have
$T=\R^m$ and $T\cap U^+=\Fix B$. The restriction of $G$ to this subspace
is $3z^3$ and hence has trivial local critical groups. Thus the model
also illustrates how a rank-two local homology group could vanish under
halving.

This calculation does not determine which of the two degrees is the
birth degree, nor does it realize the local data at both real points
of a brake orbit. Neither example gives a counterexample to the conjecture.
\end{remark}


\section{Stability of brake orbits}\label{sec:stability}
Throughout this section, we work under the hypotheses of \cref{thm:stability}.
By \cref{prop:edge}\textup{(ii)}, the first and last
visible actions in each window of \cref{lem:window} are distinct.
We first use their separation in degree to exclude hyperbolic
orbits, then reverse their order to detect irrational ellipticity.

\subsection{Hyperbolic brake orbits}
Let $\gamma_h$ be a hyperbolic prime brake orbit. Since $\gamma_h$ is
strongly nondegenerate as a closed Reeb orbit, all iterates of both
prime Reeb chords $c_p$ and $c_q$ are nondegenerate. Thus their local
wrapped Floer homology groups have rank one by \cref{prop:local}\textup{(i)}.
By \cref{prop:visible}\textup{(ii)}, $\gamma_h^k$ is the unique visible iterated brake
orbit of action $ka_{\gamma_h}$ for every $k\ge1$.

\begin{proposition}[Uniform isolation of hyperbolic visible actions]\label[proposition]{prop:gap}
There exists $\delta_{\gamma_h}>0$ such that for every $k\ge1$ and
every visible action $B\ne ka_{\gamma_h}$,
\[
                  |B-ka_{\gamma_h}|\ge\delta_{\gamma_h}.
\]
\end{proposition}

\begin{proof}
\step{1}{Obtain a uniform crossing energy bound by reflection}
We reflect a Floer strip for $kH$ to obtain a Floer cylinder for $2kH$,
to which we apply the crossing energy theorem for closed Reeb orbits.
For the reflection we
need a time-independent almost complex structure $J$ that is admissible
in the sense of \cite[Sec.~3.1]{CGGM} and satisfies
\begin{equation}\label{eq:real-J}
                 \mathrm{d}\rho\,J=-J\,\mathrm{d}\rho.
\end{equation}
We use this almost complex structure only for the unperturbed energy
estimate. Regular Floer data will be chosen separately for each $k$
in Step~2.

On the cylindrical end, consider the splitting
\[
 T\widehat W\big|_{[1,\infty)\times Y}
 =\operatorname{span}\{r\partial_r,R_\alpha\}\oplus\xi.
\]
The lifted involution fixes $r\partial_r$, reverses $R_\alpha$ and
preserves $\xi$. Choose a $\rho$-invariant Riemannian metric $g$
for which the two summands are orthogonal and
\[
 g(r\partial_r,r\partial_r)=g(R_\alpha,R_\alpha)=r,\qquad
 g(r\partial_r,R_\alpha)=0.
\]
On $\xi$ take $r$ times a $\rho$-invariant metric on $\xi|_Y$ obtained
by averaging. Extend $g$ over the compact core using the collar and a
$\rho$-invariant partition of unity. Define $A$ and its polar factor $J$ by
\[
 g(Au,v)=\omega(u,v),\qquad J:=A(-A^2)^{-1/2}.
\]
Since $A$ is skew-adjoint and invertible, $-A^2$ is positive definite.
Thus $J^2=-\mathrm{Id}$ and $\omega(u,Jv)=g((-A^2)^{1/2}u,v)$, so
$J$ is $\omega$-compatible. Since $g$ is invariant and $\rho^*\omega=-\omega$,
we have $\mathrm{d}\rho\,A=-A\,\mathrm{d}\rho$. Equivariance of
$(-A^2)^{-1/2}$ gives \eqref{eq:real-J}.

On the end the two summands are also $\omega$-orthogonal and hence
$A$-invariant. Since $\omega(r\partial_r,R_\alpha)=r$, the choice of $g$ gives
\[
 A(r\partial_r)=R_\alpha,\qquad A(R_\alpha)=-r\partial_r.
\]
Thus $J$ preserves $\xi$ and $J(r\partial_r)=R_\alpha$, as required.

To meet the additional requirement of the crossing energy theorem, choose
a smooth radial profile $h$ as in \cref{subsec:finite-models}, with
$h''>0$ on $(1,r_{\max})$, $h''=0$ for $r\ge r_{\max}$ and $h'''\ge0$ on
$[1,r_0]$ for some $1<r_0<r_{\max}$. After multiplying $h$ by a sufficiently
large positive constant, we may assume that $h'(r_0)>a_{\gamma_h}$.
The radial Hamiltonian $H:=h(r)$ is semi-admissible in the sense of
\cite[Sec.~2.1]{CGGM} and has final slope $\tau:=h'(r_{\max})>a_{\gamma_h}$.
Since $h'(1)=0$ and $h'$ is strictly increasing on $(1,r_{\max})$,
there is a unique $r_*\in(1,r_0)$ such that
\[
 h'(r_*)=a_{\gamma_h},\qquad h''(r_*)>0,\qquad
 h'''\ge0\ \text{on }[1,r_*+\epsilon]
\]
for some $\epsilon>0$.

Since our finiteness assumption concerns only prime brake orbits, it does
not directly imply local finiteness of the full closed Reeb action spectrum
$\mathcal S(\alpha)$. However, this spectrum has measure zero
by \cite[Lem.~2.2]{Irie}. We may therefore choose the rescaling of $h$
above so that
$2k\tau\notin\mathcal S(\alpha)$ for every $k\ge1$.
In particular, $k\tau\notin\mathcal S(\alpha,\Lambda)$ for every $k$,
since each Reeb chord doubles to a closed Reeb orbit of twice its length
by \eqref{eq:chord-doubling}.

For $kH$, the Hamiltonian lifts $\widetilde c_p^k,\widetilde c_q^k$ of $c_p^k,c_q^k$ lie at radius $r_*$.
Let $u$ be a Floer strip for the unperturbed data $(kH,J)$ with boundary
on $\widehat L$. On $\R\times(\R/2\Z)$ define
\[
 v(s,t):=
 \begin{cases}
   u(s,t), & 0\le t\le 1,\\
   \rho u(s,2-t), & 1\le t\le 2.
 \end{cases}
\]
By the $\rho$-invariance of $H$ and \eqref{eq:real-J}, both halves solve
the same Floer equation. Since $\widehat L=\Fix(\rho)$, the two maps
agree along the seams $t=1$ and $t=0\equiv 2$. Thus $v$ is a weak
solution of the Floer equation and hence is smooth by elliptic regularity.
The map $\widetilde v(s,t):=v(2s,2t)$ is a period-one Floer cylinder
for $2kH$. A change of variables and the $\rho$-invariance of the metric
$\omega(\cdot,J\cdot)$ give
\[
 E(\widetilde v)=E(v)=2E(u).
\]
If $u$ is asymptotic at either end to $\widetilde c_p^k$ or
$\widetilde c_q^k$, then $\widetilde v$ is asymptotic at the same end
to the Hamiltonian lift of $\gamma_h^k$ at radius $r_*$.
Since $\gamma_h$ is hyperbolic, it is locally maximal as
an invariant set. Applying the crossing energy theorem
\cite[Thm.~4.1]{CGGM} to $2H$ and the closed Reeb orbit $\gamma_h$ of
period $2a_{\gamma_h}$, we obtain
\[
                          2E(u)\ge\sigma
\]
for every such strip of positive energy, with $\sigma>0$ independent of $k$.

\step{2}{Pass the energy bound to regular Floer data}
In the closed-orbit setting, assuming that all closed Reeb orbits are
isolated, \cite[Cor.~4.2]{CGGM} gives a uniform positive lower bound
on the action drop in the Floer differential to or from the iterates
of the lifted orbit, independent of the iteration number and the choice
of auxiliary data. Our finiteness assumption concerns only prime brake
orbits and guarantees isolation of the Reeb chords. Moreover, regular
perturbations need not preserve the reflection symmetry. We therefore
give a separate compactness argument for Floer strips with boundary
on $\widehat L$.

Fix $k$ and perturb $(kH,J)$ to regular Floer data, keeping $kH$ fixed
near the two lifted Hamiltonian chords $\widetilde c_p^k,\widetilde c_q^k$
and both $kH$ and $J$ fixed for $r\ge r_{\max}$. For sufficiently small
perturbations, every Floer strip asymptotic to either chord and nonconstant
in $s$ has energy at least $\sigma/4$. The required smallness
may depend on $k$, whereas the energy bound is uniform in $k$.

If the bound failed, we could find regular data $(H_j,J_j)\to(kH,J)$
and such strips $u_j$ with $0<E(u_j)<\sigma/4$. Pass to a subsequence with the same
distinguished chord $x$ at the same end.
Choose a $C^0$-ball about $x$ in path space whose closure contains no other
$kH$-chord. Translate each $u_j$ so that, starting from that end,
it first exits the ball at $s=0$.

The no-escape argument in the proof of \cref{lem:finite-slope} confines
the strips to a common compact set. Exactness excludes sphere and disk
bubbling.
By local Floer compactness (cf. the proof of \cite[Lem.~4.2]{ML}), a subsequence converges
in $C^\infty_{\mathrm{loc}}$ to a Floer strip $u$ for $(kH,J)$. The limit
meets the boundary of the ball at $s=0$ and stays in its closure toward
the chosen end. Finite energy and isolation force convergence
to $x$ there. Thus $0<E(u)\le\sigma/4$, contradicting Step~1.

\step{3}{Exclude neighboring visible actions}
Assume by contradiction that there are positive integers $k_j$ and
visible actions $B_j$ with $0<\lvert B_j-k_ja_{\gamma_h}\rvert\to0$
as $j\to\infty$. Local finiteness of the Reeb chord spectrum implies
that $k_j\to\infty$. We may choose $B_j$ to minimize
$\lvert B-k_ja_{\gamma_h}\rvert$ over all visible actions $B\ne k_ja_{\gamma_h}$.
Choose an interval $(s_j^-,s_j^+)$ with regular endpoints containing
exactly these two visible actions, with $s_j^+-s_j^-\to0$ as $j\to\infty$.
Recall that the final slope is $\tau=h'(r_{\max})>a_{\gamma_h}$.
Thus $0<s_j^-<s_j^+<k_j\tau$ for all sufficiently large $j$.

For $s\in[s_j^-,s_j^+]$, let $r\in(1,r_{\max})$ be determined by
$k_jh'(r)=s$. By \eqref{eq:fold-action-profile},
\[
 a_{k_jH}(s)=k_j a_H(s/k_j)=k_j\bigl(rh'(r)-h(r)\bigr),\qquad
 a_{k_jH}'(s)=r\le r_{\max}.
\]
Set $a_j^\pm:=a_{k_jH}(s_j^\pm)$. Since $r_{\max}$ is independent of $j$,
for all sufficiently large $j$ we have
\[
 a_j^+-a_j^-\le r_{\max}(s_j^+-s_j^-)<\frac{\sigma}{4}.
\]
By \cref{prop:visible}\textup{(i)}, \cref{lem:finite-slope} and the action-window exact sequence,
\begin{equation}\label{eq:hyperbolic-window-bound}
 \dim_{\F}\HF_*^{[a_j^-,\,a_j^+)}(k_jH)
 \le \dim_{\F}\HF_*^{<a_j^-}(k_jH)
       +\dim_{\F}\HF_*^{<a_j^+}(k_jH)=2.
\end{equation}
For each such $j$, choose a regular cutoff $a_j\in(a_j^-,a_j^+)$
separating the two visible action levels and a regular perturbation as
in Step~2 preserving all three cutoffs and the separation of the
unperturbed action levels. For $k_jH$ we have the exact sequence
\[
 \cdots\to\HF_*^{[a_j^-,\,a_j)}
 \to\HF_*^{[a_j^-,\,a_j^+)}
 \to\HF_*^{[a_j,\,a_j^+)}
 \xrightarrow{\partial}\HF_{*-1}^{[a_j^-,\,a_j)}\to\cdots .
\]
By \cref{prop:visible}\textup{(ii)} and the local comparison in \cref{subsec:finite-models},
each subwindow has homology of rank two. Since $a_j^+-a_j^-<\sigma/4$, Step~2 excludes
differentials in the window to or from the two generators at
$\gamma_h^{k_j}$, so $\partial=0$ in this exact sequence.
Exactness gives
\[
 \dim_{\F}\HF_*^{[a_j^-,\,a_j^+)}(k_jH)
 =\underbrace{2}_{\gamma_h^{k_j}}+\underbrace{2}_{B_j}
 =4,
\]
contradicting \eqref{eq:hyperbolic-window-bound}.
\end{proof}

\begin{proof}[Proof of \cref{thm:stability}\textup{(i)}]
Suppose that $\gamma_h$ is hyperbolic. Choose a CIJT window of length
$\eta<\delta_{\gamma_h}$ as in \cref{lem:window}. Since every iterate
of $\gamma_h$ is visible, this window contains $K_{\gamma_h}a_{\gamma_h}$.
By \cref{prop:gap}, it contains no other visible action, contradicting
\cref{prop:edge}\textup{(ii)}.
\end{proof}

\subsection{Irrationally elliptic brake orbits}\label{subsec:irrational}
Motivated by the reversal argument in \cite[Prop.~5.2]{LLW25}, we will
prove \cref{thm:stability}\textup{(ii)} by choosing two CIJT events for
which the prime brake orbits carrying the first and last visible actions
exchange positions. Li, Liu and Wang assume exactly $n$ prime closed Reeb
orbits. Here we assume only finitely many prime brake orbits and need
both events to satisfy the divisibility conditions in the proof of
\cref{lem:window}. We first show that the visible iterates in both
windows come from the same prime brake orbits.

For a prime brake orbit $\gamma$, let $p(\gamma)$ be the least common
multiple of the orders of the roots of unity among the eigenvalues of
$P_\gamma$, with $p(\gamma):=1$ if there are none. Let $c$ be either of
its two prime Reeb chords. For every even integer $D\ge2$ divisible by
$p(\gamma)$ and every $k\ge1$, we have
\begin{equation}\label{eq:common-iteration}
 \HW^{\loc}_{i_{L_0}(c^{kD})+j}(c^{kD};\F)
 \cong \HW^{\loc}_{i_{L_0}(c^D)+j}(c^D;\F)
 \qquad (j\in\Z).
\end{equation}
Indeed, every root of unity in the spectrum of $P_\gamma^D$ equals $1$,
so every $k\ge1$ is admissible for $P_\gamma^D$. Thus
\eqref{eq:common-iteration} follows from \cref{prop:local}\textup{(iii)}
applied to $c^D$.

Set $D_\gamma:=2p(\gamma)$. Following
\cite[Sec.~4.1.1]{CGG}, we call $\gamma$ \emph{virtually visible} if
$\gamma^{D_\gamma}$ is visible. (Here visibility is defined via local
wrapped Floer homology of Reeb chords, whereas in \cite{CGG} it is defined
via local symplectic homology of closed orbits.)
Denote the set of virtually visible prime brake orbits by
$\mathcal P_{\mathrm{vir}}$. By \eqref{eq:common-iteration}, for every
positive multiple $K$ of $D_\gamma$, the iterate $\gamma^K$ is visible
if and only if $\gamma\in\mathcal P_{\mathrm{vir}}$.

Recall that in the proof of \cref{lem:window}, $D$ is an even common
multiple of all $p(\gamma_i)$. Thus $2D\mid K_i$ implies $D_{\gamma_i}\mid K_i$.
By \hyperlink{lc:action}{\textup{(LC3)}} and \cref{prop:visible}\textup{(ii)}, the map
$\gamma\mapsto K_\gamma a_\gamma$ is therefore a bijection from
$\mathcal P_{\mathrm{vir}}$ onto the visible actions in each such window.
Hence \eqref{eq:count} gives
\[
 \#\mathcal P\ge\#\mathcal P_{\mathrm{vir}}=N
 =n+\sum_{s=1}^N(\kappa_s-\beta_s).
\]

\begin{lemma}[Reversal of the action order]\label[lemma]{lem:reverse-events}
There are two CIJT events as in the proof of \cref{lem:window} such
that, after labelling the virtually visible prime brake orbits
$\gamma_1,\ldots,\gamma_N$, the visible actions in the two windows satisfy
\[
 \begin{aligned}
 K_1a_1&<K_2a_2<\cdots<K_Na_N,\\
 K'_Na_N&<K'_{N-1}a_{N-1}<\cdots<K'_1a_1.
 \end{aligned}
\]
Here $a_i:=a_{\gamma_i}$ and $K_i,K'_i$ are the respective iteration
numbers selected for $\gamma_i$.
\end{lemma}
\begin{proof}
Extend the list to all prime brake orbits $\gamma_1,\ldots,\gamma_r$
with a visible iterate. Write $P_i:=P_{\gamma_i}$ and $\Delta_i:=\Delta_{\gamma_i}$.
By \eqref{eq:ratio}, $a_i=\sigma\Delta_i$ for a common $\sigma>0$.
Fix $\eta,M,D$ as in the proof of \cref{lem:window}
and put $L:=2D\operatorname{lcm}(1,\ldots,M)$.

Let $v:=\bigl((1/\Delta_i)_i,(\alpha/\Delta_i)_{i,\alpha}\bigr)\in\R^d$,
where $0<\alpha<1$ and $e^{2\pi\mathrm{i}\alpha}$ ranges over the eigenvalues
of $P_i$ on the unit circle other than $1$. The origin is recurrent under
translation by $v$ on $\R^d/\Z^d$. Indeed, by compactness some subsequence
$q_jv$ converges on the torus, so $(q_{2j}-q_j)v\to0$.
Given $\delta>0$, take $\varepsilon>0$ with
$L\varepsilon\max\{2,\Delta_1,\ldots,\Delta_r\}<\delta$.
There are arbitrarily large $q\in\N$ and integers $p_i,b_{i,\alpha}$ with
$|q/\Delta_i-p_i|<\varepsilon$ and $|q\alpha/\Delta_i-b_{i,\alpha}|<\varepsilon$.
Setting $R:=Lq$, $K_i:=Lp_i$ and $m_{i,\alpha}:=Lb_{i,\alpha}$ gives
\begin{equation}\label{eq:elliptic-returns}
 |K_i\Delta_i-R|<\delta,\qquad |K_i\alpha-m_{i,\alpha}|<\delta.
\end{equation}

Fix $\delta>0$ sufficiently small with $\delta<\eta/2$ and
$2\sigma\delta<\eta$. Every solution of \eqref{eq:elliptic-returns} with
$R,K_i\in L\N$, $R>n$ and $K_i>M$ gives a CIJT event as in the proof of
\cref{lem:window}. Indeed, \hyperlink{lc:mean}{\textup{(LC1)}} and
\hyperlink{lc:sequences}{\textup{(LC4)}} hold by construction.
Since $|K_i a_i-\sigma R|<\sigma\delta<\eta/2$ and $\eta<\min_i a_i$,
we can choose a common window of length $\eta$ satisfying
\hyperlink{lc:action}{\textup{(LC3)}} with both endpoints regular by
local finiteness of the chord spectrum.
For sufficiently small $\delta$, \eqref{eq:elliptic-returns} also implies
\hyperlink{lc:adjacent}{\textup{(LC2)}} by integrality and the iteration
formulas of Long--Zhu \cite[Thm.~2.1]{LongZhu02} and Liu--Zhang
\cite[Sec.~4]{LZ}.

Choose the first event with both errors in \eqref{eq:elliptic-returns}
below $\delta/2$ and label the
virtually visible orbits so that $A_1<\cdots<A_N$, where $A_i:=K_i a_i$.
By \cref{prop:edge}\textup{(ii)}, $N\ge2$.
Choose $0<\delta_0<\delta/2$ with $2\sigma\delta_0<\min_{1\le i<N}(A_{i+1}-A_i)$.
Choose another solution $(\widetilde R,\widetilde K_i,\widetilde m_{i,\alpha})$
of \eqref{eq:elliptic-returns} with $\delta$ replaced by $\delta_0$.
We take the differences (cf.~\cite[proof of Lem.~6.1]{FZ26})
\[
 R':=\widetilde R-R,\qquad K'_i:=\widetilde K_i-K_i,\qquad
 m'_{i,\alpha}:=\widetilde m_{i,\alpha}-m_{i,\alpha}.
\]
For $\widetilde R$ large enough, $R'>n$ and $K'_i>M$.
The differences preserve divisibility by $L$ and satisfy
\eqref{eq:elliptic-returns}, giving a second CIJT event. For $1\le i<N$,
\[
 K'_i a_i-K'_{i+1}a_{i+1}
 =\widetilde K_i a_i-\widetilde K_{i+1}a_{i+1}+A_{i+1}-A_i
 >A_{i+1}-A_i-2\sigma\delta_0>0.
\]
This proves the asserted reversal.
\end{proof}

\begin{proof}[Proof of \cref{thm:stability}\textup{(ii)}]
\leavevmode
\step{1}{Determine the periodic indices}
Fix either of the two prime brake orbits $\gamma$ that exchange the first
and last positions in \cref{lem:reverse-events}. Interchanging the two
CIJT events if necessary, assume that $Ka_\gamma$ is the first visible
action in the first window and $K'a_\gamma$ is the last visible action
in the second. Denote the corresponding common index jumps by $R$ and
$R'$, respectively.
Choose a prime Reeb chord $c$ of $\gamma$ with $\HW_*^{\loc}(c^K;\F)\ne0$.
By \eqref{eq:selected}, the local grading interval of $c^K$
is contained in $[R-(n-1),R]$.
Hence \cref{prop:local}\textup{(i)} and \eqref{eq:pure-edges} give
$i_{L_0}(c^K)=R-(n-1)$.
Moreover,
\[
 \HW^{\loc}_{i_{L_0}(c^{K'})}(c^{K'};\F)\ne0
\]
by \eqref{eq:common-iteration} with $D=D_\gamma$ and $j=0$, since
$D_\gamma$ divides both $K$ and $K'$.
Thus $i_{L_0}(c^{K'})=R'$ by \eqref{eq:pure-edges}.
As $K,K'$ are even, \eqref{eq:even-periodic} gives
\begin{equation}\label{eq:elliptic-index-width}
 \bigl(\mu_-(\gamma^{K'})-2R'\bigr)-\bigl(\mu_-(\gamma^K)-2R\bigr)=2(n-1).
\end{equation}

Write $\mu_+$ for the upper Conley--Zehnder index.
By \hyperlink{lc:mean}{\textup{(LC1)}},
\[
 \bigl|\widehat\mu_{\CZ}(\gamma^K)-2R\bigr|
 =2|K\Delta_\gamma-R|<\eta<1,
\]
and similarly for $K'$ and $R'$. The mean index bounds
\cite[(3.5)]{LLW25} and integrality give
\[
 \mu_-(\gamma^K)\ge 2R-(n-1),\qquad
 \mu_-(\gamma^{K'})\le\mu_+(\gamma^{K'})\le 2R'+(n-1).
\]
Equality holds throughout by \eqref{eq:elliptic-index-width}.
Thus $\gamma^{K'}$ is nondegenerate.
Since $p(\gamma)\mid K'$, no eigenvalue of $P=P_\gamma$ is a root of
unity. Hence $\gamma$ is strongly nondegenerate.

\step{2}{Prove irrational ellipticity}
Write $\mu:=\mu_-=\mu_+$ for the Conley--Zehnder index of the iterates of $\gamma$.
By \hyperlink{lc:adjacent}{\textup{(LC2)}} and Step~1,
\[
 \mu(\gamma^{K+1})-\mu(\gamma^K)
 =2R+\mu(\gamma)-\bigl(2R-(n-1)\bigr)
 =\mu(\gamma)+n-1.
\]
Applying the splitting-number estimate in
\cite[proof of Thm.~1.7, Step~3, (5.14)--(5.18)]{LLW25}
with $k_1=K$ and $\theta=2\pi\alpha$, we obtain
\[
 n-1\le
 \sum_{\substack{0<\alpha<1/2,\ \alpha\notin\mathbb Q\\
                  e^{2\pi\mathrm{i}\alpha}\in\sigma(P)}}
 \dim_{\C}\ker(P-e^{2\pi\mathrm{i}\alpha}\mathrm{Id})
 \le n-1.
\]
Since conjugate eigenspaces have equal dimension, equality implies that
$P$ is semisimple with all eigenvalues on the unit circle.
Hence the powers of $P$ have compact closure in the symplectic group.
By \cite[Prop.~2.5.8]{MS17}, $P$ is symplectically conjugate to a unitary
(equivalently, orthogonal symplectic) matrix. Since every unitary matrix
is unitarily diagonalizable, $P$ is symplectically conjugate to a direct
sum of irrational rotations.
\end{proof}

\begin{remark}[Rotation angles]\label[remark]{rem:rotation-angles}
For either of the two prime brake orbits $\gamma$ obtained in the proof of
\cref{thm:stability}\textup{(ii)}, let $2\pi\alpha_1,\ldots,2\pi\alpha_{n-1}$,
with $0<\alpha_j<1$, be the angles of the rotation blocks of $P_\gamma$.
Then
\[
 \alpha_i+\alpha_j\ne1\qquad(1\le i,j\le n-1).
\]
Indeed, for $K$ as in Step~1, the index difference in Step~2 and the
precise iteration formula \cite[Thm.~2.1]{LongZhu02} give
\[
 n-1=\sum_{j=1}^{n-1}
 \bigl(2\lceil(K+1)\alpha_j\rceil-2\lceil K\alpha_j\rceil-1\bigr).
\]
Each summand is at most one. Hence
\[
 \lceil(K+1)\alpha_j\rceil-\lceil K\alpha_j\rceil=1
 \qquad(1\le j\le n-1).
\]
Since $\alpha_j$ is irrational, replacing it by $1-\alpha_j$ changes
the left-hand side to zero. Thus $1-\alpha_j$ cannot occur among the $\alpha_i$
(cf.~\cite[proof of Thm.~1.7, (5.15), (5.21) and Claim~1]{LLW25}).
\end{remark}

\appendix
\addtocontents{toc}{\protect\setcounter{tocdepth}{1}}
\section{The origin of the halving transfer in the hyperbolic case}
\label[appendix]{app:indices}
We explain how comparing the connecting homomorphisms at even and odd
iterates of a hyperbolic brake orbit led us to the halving transfer.

Suppose, contrary to \cref{thm:stability}\textup{(i)}, that $Y$ is real
dynamically convex and carries only finitely many prime brake orbits,
including a hyperbolic orbit $\gamma_h$ with real points $p,q$.
By hyperbolicity, both local homology groups have rank one at every
iterate. At action $ka_{\gamma_h}$, write $x_p^k,x_q^k$ for their generators
and $z_k$ for the generator of the incoming bar. In the finite-slope version
of \eqref{eq:local-connection}, the connecting homomorphism $\partial_k$
maps onto $\langle z_k\rangle$ and its kernel represents the new bar.

Take a CIJT window as in \cref{lem:window} and let $K$ be the selected
even iteration number of $\gamma_h$. By \cref{prop:gap}, we may choose
the window so short that $Ka_{\gamma_h}$ is its only visible action.
\Cref{cor:window-count} then gives
\[
 \kappa_1=R-(n-1)<R=\beta_1.
\]
(The proofs of these three results do not use the halving transfer.)
Since both local summands have rank one, \eqref{eq:local-connection}
gives, after labelling the real points,
\[
 \partial_K x_p^K=0,\qquad \partial_K x_q^K=z_K .
\]
Thus $x_p^K$ alone represents the new bar, as in
\cref{fig:hyperbolic-halving}\textup{(a)}.

Write $K=2^\ell r$ with $r$ odd. Reversal exchanges $x_p^r$ and $x_q^r$
and commutes with $\partial_r$ (see the proof of \cref{lem:odd-image}).
Since $\partial_r$ is onto and reversal fixes $z_r$ over $\F$,
\[
 \partial_r x_p^r=\partial_r x_q^r=z_r,\qquad
 \ker\partial_r=\langle x_p^r+x_q^r\rangle .
\]
Both generators kill the incoming bar and their sum represents the
new bar (\cref{fig:hyperbolic-halving}\textup{(b)}).

\begingroup
\setlength{\intextsep}{6pt plus 1pt minus 2pt}
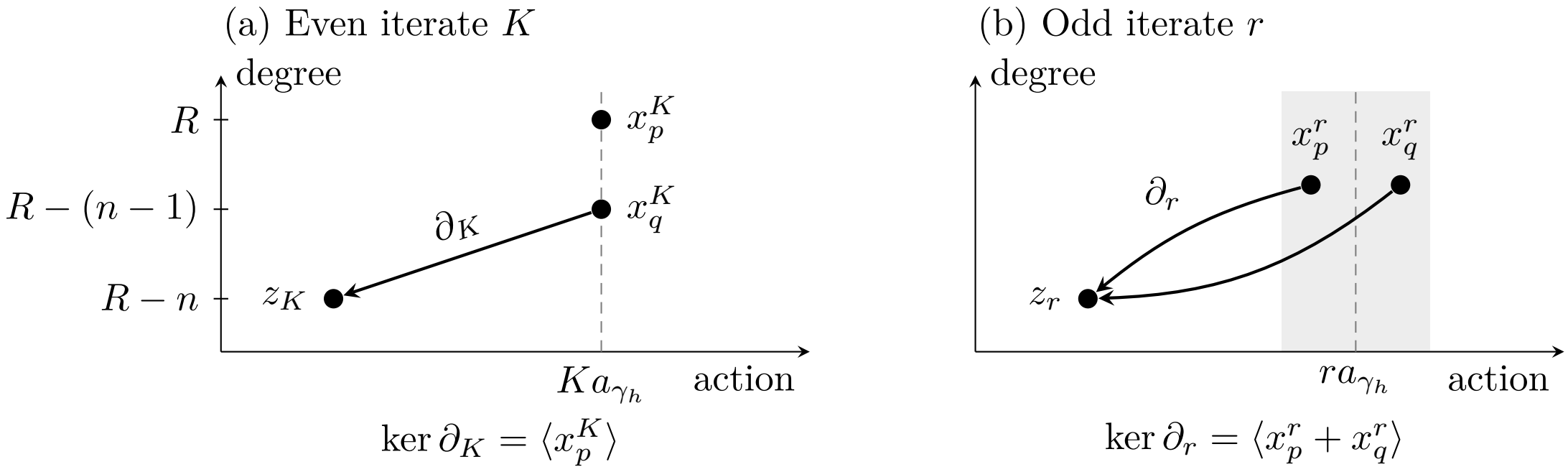
\begin{figure}[!htbp]
\centering
\begin{tikzpicture}[x=0.96cm,y=0.80cm,>=stealth,
  every node/.style={font=\small},arrow/.style={->,thick},
  dot/.style={circle,fill=black,inner sep=1.8pt}]
  \begin{scope}
    \node[anchor=west] at (-0.12,4.10) {\textup{(a)} Even iterate $K$};
    \draw[->] (0,0.35)--(5.65,0.35) node[below left] {action};
    \draw[->] (0,0.35)--(0,3.53) node[right] {degree};
    \draw[densely dashed,gray] (3.65,0.35)--(3.65,3.35);
    \node[below] at (3.65,0.35) {$Ka_{\gamma_h}$};
    \draw (-0.07,3.02) node[left] {$R$} -- (0.07,3.02);
    \draw (-0.07,1.99) node[left] {$R-(n-1)$} -- (0.07,1.99);
    \draw (-0.07,0.96) node[left] {$R-n$} -- (0.07,0.96);
    \node[dot,label=left:$z_K$] (zk) at (1.08,0.96) {};
    \node[dot,label=right:$x_q^K$] (qk) at (3.65,1.99) {};
    \node[dot,label=right:$x_p^K$] (pk) at (3.65,3.02) {};
    \draw[arrow] (qk)--(zk) node[midway,above,sloped] {$\partial_K$};
    \node at (2.68,-0.69) {$\ker\partial_K=\langle x_p^K\rangle$};
  \end{scope}
  \begin{scope}[xshift=6.95cm]
    \node[anchor=west] at (-0.12,4.10) {\textup{(b)} Odd iterate $r$};
    \fill[black!7] (2.94,0.35) rectangle (4.36,3.35);
    \draw[->] (0,0.35)--(5.65,0.35) node[below left] {action};
    \draw[->] (0,0.35)--(0,3.53) node[right] {degree};
    \draw[densely dashed,gray] (3.65,0.35)--(3.65,3.35);
    \node[below] at (3.65,0.35) {$ra_{\gamma_h}$};
    \node[dot,label=left:$z_r$] (zr) at (1.08,0.96) {};
    \node[dot,label=above:$x_p^r$] (pr) at (3.22,2.27) {};
    \node[dot,label=above:$x_q^r$] (qr) at (4.08,2.27) {};
    \draw[arrow,bend right=12] (pr) to (zr);
    \draw[arrow,bend left=18] (qr) to (zr);
    \node at (1.80,2.17) {$\partial_r$};
    \node at (2.68,-0.69) {$\ker\partial_r=\langle x_p^r+x_q^r\rangle$};
  \end{scope}
\end{tikzpicture}
\caption{The connecting homomorphisms for the same hyperbolic brake
orbit at the selected even iterate $K=2^\ell r$ and its odd part $r$.
Arrows indicate nonzero components. The shaded band in (b) represents
a single action level.}
\label{fig:hyperbolic-halving}
\end{figure}
\endgroup

Thus both configurations in \cref{fig:hyperbolic-halving} necessarily
occur along the same orbit, although the two local ranks remain one.
This led us to ask whether, at each halving from $K$ to $r$,
\[
 \partial_{2k}x_p^{2k}=0 \quad\Longrightarrow\quad \partial_kx_p^k=0
\]
with the same initial point $p$. An affirmative answer at every step
would give $\partial_r x_p^r=0$, contradicting reversal. This question
motivated the halving transfer in \cref{prop:halving}.

\section{The H\"ormander index and negative real multipliers}
\label[appendix]{app:negative}
Let $\gamma$ be a prime brake orbit with real points $p,q$. Set $m:=n-1$.
For $x=p,q$, put $U_x:=\mathrm{d}\rho|_{\xi_x}$, so that
$\Fix U_x=T_x\Lambda$.
Let $F:\xi_p\to\xi_q$ and $G:\xi_q\to\xi_p$ denote the linearized Reeb
flow on $\xi$ along $c_p$ and $c_q$, respectively. By reversibility,
$G=U_pF^{-1}U_q$. The restricted linearized return maps satisfy
\[
 P_p=GF,\qquad P_q=FG=FP_pF^{-1},\qquad
 U_xP_xU_x=P_x^{-1}\quad(x=p,q).
\]
We use the real capping trivialization of \cref{subsec:indices} and its
reflected extensions to iterates. For a nondegenerate closed Reeb orbit,
we write $\mu_{\CZ}=\mu_-$ for its Conley--Zehnder index.

\subsection{The H\"ormander index formula}
We use the convention of Robbin and Salamon \cite[Thm.~3.5]{RS}.
For four Lagrangian planes $V_0,V_1,\Lambda_0,\Lambda_1$ in a real
symplectic vector space, let $\lambda$ be a Lagrangian path from
$\Lambda_0$ to $\Lambda_1$. The H\"ormander index
\[
 s_{\RS}(V_0,V_1;\Lambda_0,\Lambda_1)
 :=\mu_{\RS}(\lambda,V_1)-\mu_{\RS}(\lambda,V_0)
\]
is independent of the choice of $\lambda$ and changes sign when the
two pairs are interchanged. For a real symmetric form $B$, write
$\operatorname{sign} B:=m^+(B)-m^-(B)$, where $m^\pm(B)$ are its
positive and negative indices of inertia.

Frauenfelder and van Koert \cite{FvK} express the H\"ormander index
of a symmetric periodic orbit and its iterates in terms of Chebyshev
polynomials. We give the graph calculation in our $L$-index convention
to keep track of the endpoint correction when comparing two real points.

\begin{lemma}[A H\"ormander index formula]\label[lemma]{lem:graph-inertia}
Let $\Phi$ be a symplectic path on $V=\R^{2m}$ from $\mathrm{Id}$ to $M$ and let
$L$ be a Lagrangian plane. Suppose that $1\notin\sigma(M)$ and
$ML\cap L=\{0\}$. Then the form
$B_M(u,w):=\omega(u,(M-\mathrm{Id})^{-1}w)$ on $L$ is symmetric
and nondegenerate, and
\begin{equation}\label{eq:finite-hormander}
 \mu_{\CZ}(\Phi)-i_L(\Phi)=m-m^+(B_M)=m^-(B_M).
\end{equation}
Here $i_L(\Phi)=\mu_{\RS}(\Phi L,L)-m/2$.
\end{lemma}
\begin{proof}
In $(V\oplus V,\Omega)$ with $\Omega=-\omega\oplus\omega$, let $\Delta$
be the diagonal and $\Gamma_\Phi$ the path of graphs from $\Delta$ to
$\Gamma_M$. By \cite[Thm.~3.2 and Rem.~5.4]{RS},
\[
 \mu_{\RS}(\Gamma_\Phi,\Delta)=\mu_{\CZ}(\Phi),\qquad
 \mu_{\RS}(\Gamma_\Phi,L\times L)=\mu_{\RS}(\Phi L,L).
\]
Since $ML\cap L=\{0\}$, the nullity in the definition of $i_L$
in \cref{subsec:indices} vanishes. Thus
\[
 \begin{aligned}
 \mu_{\CZ}(\Phi)-i_L(\Phi)
 &=\mu_{\RS}(\Gamma_\Phi,\Delta)-\mu_{\RS}(\Gamma_\Phi,L\times L)+\frac m2\\
 &=s_{\RS}(L\times L,\Delta;\Delta,\Gamma_M)+\frac m2.
 \end{aligned}
\]

The assumptions imply that $\Gamma_M$ is transverse to both $\Delta$
and $L\times L$. Hence $L\times L$ is the graph of a linear map
$T\colon\Delta\to\Gamma_M$ in the splitting $\Delta\oplus\Gamma_M$.
The form $Q(x,y):=\Omega(x,Ty)$ on $\Delta$ is symmetric since
$L\times L$ is Lagrangian. The nondegenerate pairing of $\Delta$ with $\Gamma_M$ gives
\[
 \ker Q=\ker T=\Delta\cap(L\times L).
\]
We now interchange the two pairs and use the path from $L\times L$
to $\Delta$ given by
\[
 \lambda_t=\{x+(1-t)Tx:x\in\Delta\},\qquad 0\le t\le1.
\]
Each $\lambda_t$ is transverse to $\Gamma_M$, so
$\mu_{\RS}(\lambda,\Gamma_M)=0$. Relative to $\Delta$, the graph form
is $(1-t)Q$. The graph formula \cite[Thm.~2.3]{RS} applies also to
singular forms and gives
\[
 \mu_{\RS}(\lambda,\Delta)
 =\frac12\bigl(\operatorname{sign}0-\operatorname{sign}Q\bigr)
 =-\frac12\operatorname{sign}Q.
\]
Consequently,
\[
 \begin{aligned}
 s_{\RS}(L\times L,\Delta;\Delta,\Gamma_M)
 &=-s_{\RS}(\Delta,\Gamma_M;L\times L,\Delta)\\
 &=\mu_{\RS}(\lambda,\Delta)-\mu_{\RS}(\lambda,\Gamma_M)
 =-\frac12\operatorname{sign}Q.
 \end{aligned}
\]

For $u\in L$, put $z_u:=(M-\mathrm{Id})^{-1}u$ and
$x_u:=(Mz_u,Mz_u)\in\Delta$. Since $x_u-(z_u,Mz_u)=(u,0)$,
we have $Tx_u=-(z_u,Mz_u)$. The isomorphism $x\mapsto x+Tx$ from
$\Delta$ onto $L\times L$ fixes $\ker Q$ pointwise and sends $x_u$
to $(u,0)$. Since the diagonal in $L\times L$ and $L\times\{0\}$
are complementary, $u\mapsto x_u$ maps $L$ isomorphically onto a
complement of $\ker Q$ in $\Delta$. For $u,w\in L$, the isotropy of $\Gamma_M$ gives
\[
 Q(x_u,x_w)=\Omega(x_u+Tx_u,Tx_w)
 =\Omega((u,0),-(z_w,Mz_w))=\omega(u,z_w)=B_M(u,w).
\]
Thus $B_M$ is symmetric and nondegenerate, and
$\operatorname{sign}Q=\operatorname{sign}B_M$. It follows that
\[
 \mu_{\CZ}(\Phi)-i_L(\Phi)
 =\frac{m-\operatorname{sign}B_M}{2}=m^-(B_M),
\]
which proves \eqref{eq:finite-hormander}.
\end{proof}

\subsection{The index difference at the two real points}
For $x=p,q$, let $E_x^{u,-}$ be the sum of the real generalized
eigenspaces of $P_x$ for eigenvalues less than $-1$ and set
$Q_x^-(v,w):=-\omega(v,U_xw)$ on $E_x^{u,-}$.
Then $r_\gamma:=\dim E_p^{u,-}$ counts the negative real reciprocal
pairs off the unit circle with algebraic multiplicity.

\begin{proposition}
\label[proposition]{prop:signature-difference}
If $-1\notin\sigma(P_p)$, the forms $Q_p^-,Q_q^-$ are symmetric
and nondegenerate. For all $j\ge1$,
\[
 i_{L_0}(c_p^{2j})-i_{L_0}(c_q^{2j})
 =\operatorname{sign} Q_p^-=-\operatorname{sign} Q_q^- .
\]
In particular, the $L_0$-index discrepancy is $\delta_{L_0}(\gamma)=|\operatorname{sign} Q_p^-|$.
\end{proposition}
\begin{proof}
\step{1}{Compare two reference planes}
By \eqref{eq:evenlower} it suffices to take $j=1$. Write $P:=P_p$ and
$U:=U_p$. Pulling the data at $q$ back by $F$ gives the restricted
linearized return map $P$
and the reflection $F^{-1}U_qF=UP$. The two full paths give the same
lift after this pullback. Indeed, in the reflected trivializations let
$\widetilde F,\widetilde G$ be the lifts of the two half-flights.
Conjugating $\widetilde F\widetilde G$ by $\widetilde F^{-1}$ gives
$\widetilde G\widetilde F$. Thus we compare the indices of one path
relative to $\Fix U$ and $\Fix(UP)$.

Put $E:=E_p^{u,-}$ and $V_-:=E\oplus UE$. By symplecticity, generalized
eigenspaces pair trivially unless their eigenvalues are reciprocal.
Indeed the symplectic adjoint of $P$ is $P^{-1}$, so the generalized
eigenspace decomposition pairs $E$ nondegenerately with $UE$.
Both summands are isotropic. Thus $V_-$ is symplectic and $Q_p^-$ is
nondegenerate. Symmetry follows from anti-symplecticity of $U$.
The same argument applies at $q$. Both reflections preserve the
splitting $V_-\oplus V_-^\omega$, so their fixed planes split as well.
We may use a direct sum path to $P$ since a change of lift adds the
same loop index to both real indices. The indices are additive under direct sums.

\step{2}{Cancel the complementary contribution}
On $V_-^\omega$ the spectrum avoids the negative real axis.
Let $K:=\log P$ on this summand, using the principal logarithm.
Taking symplectic adjoints and using $\log(P^{-1})=-K$ shows that
$K$ is Hamiltonian. Likewise $UKU=-K$. The symplectic maps
$S_s:=\exp(-sK/2)$ commute with $P$ and satisfy $S_1US_1^{-1}=UP$.
For $L_s:=S_s(\Fix U\cap V_-^\omega)$ on this summand,
\[
 PL_s\cap L_s=S_s(P L_0\cap L_0).
\]
The initial and final intersection dimensions are constant. Homotopy
invariance of the Robbin--Salamon index and the constant nullity
correction give equal indices, even when $1\in\sigma(P)$.

\step{3}{Compute the negative real contribution}
Assume $E\ne0$. Put $T:=P|_E$ and, for $R=U$ or $UP$, set
$Q_R(x,y):=-\omega(x,Ry)$ on $E$. Then
\[
 Q_U=Q_p^-,\qquad Q_{UP}=F^*Q_q^-=Q_U(\cdot,T\cdot).
\]
The map $x\mapsto x+Rx$ carries $E$ isomorphically onto $\Fix R$ in
$V_-$. This plane is transverse to its image under $P$, since
$P(x+Rx)=Tx+RT^{-1}x$ and $T-T^{-1}$ is invertible.
For the form of \cref{lem:graph-inertia} with $M=P|_{V_-}$ we obtain
\[
\begin{aligned}
 B_M(x+Rx,y+Ry)
 &= Q_R\bigl(x,[(T-\mathrm{Id})^{-1}-(T^{-1}-\mathrm{Id})^{-1}]y\bigr)\\
 &= Q_R\bigl(x,(T+\mathrm{Id})(T-\mathrm{Id})^{-1}y\bigr).
\end{aligned}
\]
Here $T$ is self-adjoint for $Q_R$ by $RP=P^{-1}R$.
The spectrum of $(T+\mathrm{Id})(T-\mathrm{Id})^{-1}$ lies in $(0,1)$.
Its straight segment to $\mathrm{Id}$ consists of invertible
$Q_R$-self-adjoint maps. Hence $m^-(B_M)=m^-(Q_R)$ for each plane.
Similarly the segment from $T$ to $-\mathrm{Id}$ shows that
$m^-(Q_{UP})=m^+(Q_U)$. Subtracting the two instances of
\eqref{eq:finite-hormander} cancels the common periodic index and gives
\[
 i_{L_0}(c_p^2)-i_{L_0}(c_q^2)
 =m^-(Q_{UP})-m^-(Q_U)=\operatorname{sign}Q_p^- .
\]
Interchanging the points proves the other equality.
\end{proof}

\begin{corollary}\label[corollary]{cor:negative-count}
Under the hypothesis of \cref{prop:signature-difference},
\[
 0\le \delta_{L_0}(\gamma)\le r_\gamma,\qquad \delta_{L_0}(\gamma)\equiv r_\gamma\pmod 2 .
\]
If $r_\gamma>0$, equality $\delta_{L_0}(\gamma)=r_\gamma$ holds precisely when
$Q_p^-$ is definite.
\end{corollary}
\begin{proof}
The inertia indices sum to $r_\gamma$ and differ by $\delta_{L_0}(\gamma)$ in absolute value.
\end{proof}

\begin{remark}\label[remark]{rem:exclude-minus-one}
Under $L_0$-nondegeneracy the hypothesis on $-1$ is automatic.
If $\ker(P_p+\mathrm{Id})$ were nonzero, it would be $U_p$-invariant.
On this kernel $U_pP_p=-U_p$, so one of the two reflections would have
a nonzero fixed vector there. This would contradict transversality of
$c_p^2$ or $c_q^2$. Hence in the finite case of \cref{thm:transverse},
\[
 \#\mathcal P=n+\sum_{\gamma\in\mathcal P}|\operatorname{sign}Q_p^-|,
\]
where $p$ is either real point of each $\gamma$. Even for $r_\gamma>0$, opposite signs can cancel to give $\delta_{L_0}(\gamma)=0$.
\end{remark}


\addtocontents{toc}{\protect\setcounter{tocdepth}{2}}
\aideclarationheading*{Acknowledgements}
\begingroup
\rightskip=0pt plus 2em
Xiaorui Li acknowledges support from the National Natural Science Foundation
of China (Grant~No.~12601202) and the Natural Science Foundation of Shandong
Province (Grant~No.~ZR2026QC1029).
\par\endgroup

\aideclarationheading*{Declaration of AI assistance}
After completing the proof of the rank-one property recalled in \cref{prop:visible}\textup{(i)},
the authors sought to establish lower bounds for the number of brake
orbits by counting visible actions in a CIJT window. The behavior of
hyperbolic brake orbits under iteration led the authors to the idea of
the halving transfer (see \cref{app:indices}).
Through a series of discussions with ChatGPT
6.2-Astra (OpenAI), the authors arrived at the precise formulation and
proof of \cref{prop:halving}.

During the preparation of this manuscript, ChatGPT 6.3-Astra (OpenAI)
assisted the authors in preparing the figures, refining the exposition
and mathematical arguments, and reorganizing the proofs of the main
theorems within a unified framework. The authors take full responsibility for
the mathematical correctness and final content of this work.

\begingroup
\urlstyle{same}
\newcommand{\etalchar}[1]{$^{#1}$}

\endgroup

\end{sloppypar}

\begin{thebibliography}{{\c C}GGM26}
  \providebibliographyfont{name}{}%
  \providebibliographyfont{lastname}{}%
  \providebibliographyfont{title}{\emph}%
  \providebibliographyfont{jtitle}{\btxtitlefont}%
  \providebibliographyfont{etal}{\emph}%
  \providebibliographyfont{journal}{}%
  \providebibliographyfont{volume}{}%
  \providebibliographyfont{ISBN}{\MakeUppercase}%
  \providebibliographyfont{ISSN}{\MakeUppercase}%
  \providebibliographyfont{url}{\url}%
  \providebibliographyfont{numeral}{}%
  \expandafter\btxselectlanguage\expandafter {\btxfallbacklanguage}

\btxselectlanguage {american}
\bibitem [{ABL93}]{ABL93}
\btxnamefont {A. \btxlastnamefont {Ambrosetti}}, \btxnamefont {V.
  \btxlastnamefont {Benci}}\btxandcomma {} \btxandlong {}\ \btxnamefont {Y.
  \btxlastnamefont {Long}}\btxauthorcolon\ \btxjtitlefont {\btxifchangecase {A
  note on the existence of multiple brake orbits}{A note on the existence of
  multiple brake orbits}}.
\newblock \btxjournalfont {Nonlinear Anal.}, 21(9):643--649, 1993.
\newblock {\latintext
  \btxurlfont{https://doi.org/10.1016/0362-546X(93)90061-V}}.

\bibitem [{AS10}]{AS}
\btxnamefont {M. \btxlastnamefont {Abouzaid}} \btxandlong {}\ \btxnamefont {P.
  \btxlastnamefont {Seidel}}\btxauthorcolon\ \btxjtitlefont {\btxifchangecase
  {An open string analogue of {Viterbo} functoriality}{An open string analogue
  of {Viterbo} functoriality}}.
\newblock \btxjournalfont {Geom. Topol.}, 14(2):627--718, 2010.
\newblock \arxivref{0712.3177}.

\bibitem [{{\c C}GG26}]{CGG}
\btxnamefont {E. \btxlastnamefont {{\c C}ineli}}, \btxnamefont
  {V.\btxfnamespacelong L. \btxlastnamefont {Ginzburg}}\btxandcomma {}
  \btxandlong {}\ \btxnamefont {B.\btxfnamespacelong Z. \btxlastnamefont
  {G{\"u}rel}}\btxauthorcolon\ \btxtitlefont {\btxifchangecase {Closed orbits
  of dynamically convex {Reeb} flows: towards the {HZ}- and multiplicity
  conjectures}{Closed orbits of dynamically convex {Reeb} flows: towards the
  {HZ}- and multiplicity conjectures}}, 2026.
\newblock \arxivref{2410.13093}, v4.

\bibitem [{{\c C}GGM26}]{CGGM}
\btxnamefont {E. \btxlastnamefont {{\c C}ineli}}, \btxnamefont
  {V.\btxfnamespacelong L. \btxlastnamefont {Ginzburg}}, \btxnamefont
  {B.\btxfnamespacelong Z. \btxlastnamefont {G{\"u}rel}}\btxandcomma {}
  \btxandlong {}\ \btxnamefont {M. \btxlastnamefont
  {Mazzucchelli}}\btxauthorcolon\ \btxjtitlefont {\btxifchangecase {Invariant
  sets and hyperbolic closed {Reeb} orbits}{Invariant sets and hyperbolic
  closed {Reeb} orbits}}.
\newblock \btxjournalfont {Adv. Math.}, 484:110709, 2026.
\newblock {\latintext \btxurlfont{https://doi.org/10.1016/j.aim.2025.110709}}.

\bibitem [{FK16}]{FK16}
\btxnamefont {U. \btxlastnamefont {Frauenfelder}} \btxandlong {}\ \btxnamefont
  {J. \btxlastnamefont {Kang}}\btxauthorcolon\ \btxjtitlefont {\btxifchangecase
  {Real holomorphic curves and invariant global surfaces of section}{Real
  holomorphic curves and invariant global surfaces of section}}.
\newblock \btxjournalfont {Proc. Lond. Math. Soc.}, 112(3):477--511, 2016.
\newblock {\latintext \btxurlfont{https://doi.org/10.1112/plms/pdw003}}.

\bibitem [{FM23}]{FM}
\btxnamefont {U. \btxlastnamefont {Frauenfelder}} \btxandlong {}\ \btxnamefont
  {A. \btxlastnamefont {Moreno}}\btxauthorcolon\ \btxjtitlefont
  {\btxifchangecase {On doubly symmetric periodic orbits}{On doubly symmetric
  periodic orbits}}.
\newblock \btxjournalfont {Celestial Mech. Dynam. Astronom.}, 135:20, 2023.
\newblock {\latintext \btxurlfont{https://doi.org/10.1007/s10569-023-10135-6}}.

\bibitem [{FvK14}]{FvK}
\btxnamefont {U. \btxlastnamefont {Frauenfelder}} \btxandlong {}\ \btxnamefont
  {O. van \btxlastnamefont {Koert}}\btxauthorcolon\ \btxjtitlefont
  {\btxifchangecase {The {H\"ormander} index of symmetric periodic orbits}{The
  {H\"ormander} index of symmetric periodic orbits}}.
\newblock \btxjournalfont {Geom. Dedicata}, 168:197--205, 2014.
\newblock {\latintext \btxurlfont{https://doi.org/10.1007/s10711-012-9825-y}}.

\bibitem [{FZ17}]{FZ17}
\btxnamefont {Z. \btxlastnamefont {Fan}} \btxandlong {}\ \btxnamefont {D.
  \btxlastnamefont {Zhang}}\btxauthorcolon\ \btxjtitlefont {\btxifchangecase
  {Stability of the brake orbits on reversible symmetric compact convex
  hypersurfaces in {$\mathbf{R}^{2n}$}}{Stability of the brake orbits on
  reversible symmetric compact convex hypersurfaces in {$\mathbf{R}^{2n}$}}}.
\newblock \btxjournalfont {J. Fixed Point Theory Appl.}, 19(1):503--527, 2017.
\newblock {\latintext \btxurlfont{https://doi.org/10.1007/s11784-016-0363-3}}.

\bibitem [{FZ26}]{FZ26}
\btxnamefont {Z. \btxlastnamefont {Fan}} \btxandlong {}\ \btxnamefont {Z.
  \btxlastnamefont {Zhao}}\btxauthorcolon\ \btxtitlefont {\btxifchangecase {A
  mean index criterion for multiple closed characteristics}{A mean index
  criterion for multiple closed characteristics}}, 2026.
\newblock Preprint, \arxivref{2611.30783}, v1.

\bibitem [{GGP15}]{GGP15}
\btxnamefont {R. \btxlastnamefont {Giamb{\`o}}}, \btxnamefont {F.
  \btxlastnamefont {Giannoni}}\btxandcomma {} \btxandlong {}\ \btxnamefont {P.
  \btxlastnamefont {Piccione}}\btxauthorcolon\ \btxjtitlefont {\btxifchangecase
  {Multiple brake orbits in {$m$}-dimensional disks}{Multiple brake orbits in
  {$m$}-dimensional disks}}.
\newblock \btxjournalfont {Calc. Var. Partial Differential Equations},
  54(3):2553--2580, 2015.
\newblock {\latintext \btxurlfont{https://doi.org/10.1007/s00526-015-0875-5}}.

\bibitem [{GGP20}]{GGP20}
\btxnamefont {R. \btxlastnamefont {Giamb{\`o}}}, \btxnamefont {F.
  \btxlastnamefont {Giannoni}}\btxandcomma {} \btxandlong {}\ \btxnamefont {P.
  \btxlastnamefont {Piccione}}\btxauthorcolon\ \btxtitlefont {\btxifchangecase
  {Multiple orthogonal geodesic chords and a proof of {Seifert}'s conjecture on
  brake orbits}{Multiple orthogonal geodesic chords and a proof of {Seifert}'s
  conjecture on brake orbits}}, 2020.
\newblock \arxivref{2002.09687}, revised 2022.

\bibitem [{GL26}]{RankOne}
\btxnamefont {R. \btxlastnamefont {Gao}} \btxandlong {}\ \btxnamefont {X.
  \btxlastnamefont {Li}}\btxauthorcolon\ \btxtitlefont {\btxifchangecase
  {Rank-one filtered wrapped {Floer} homology with applications to the
  multiplicity of brake orbits}{Rank-one filtered wrapped {Floer} homology with
  applications to the multiplicity of brake orbits}}, 2026.
\newblock Companion preprint.

\bibitem [{HLO{\etalchar{+}}25}]{HLOSY25}
\btxnamefont {X. \btxlastnamefont {Hu}}, \btxnamefont {L. \btxlastnamefont
  {Liu}}, \btxnamefont {Y. \btxlastnamefont {Ou}}, \btxnamefont
  {P.\btxfnamespacelong A.\btxfnamespacelong S. \btxlastnamefont
  {Salom{\~a}o}}\btxandcomma {} \btxandlong {}\ \btxnamefont {G.
  \btxlastnamefont {Yu}}\btxauthorcolon\ \btxjtitlefont {\btxifchangecase {A
  symplectic dynamics approach to the spatial isosceles three-body problem}{A
  symplectic dynamics approach to the spatial isosceles three-body problem}}.
\newblock \btxjournalfont {J. Eur. Math. Soc.}, 2025.
\newblock {\latintext \btxurlfont{https://doi.org/10.4171/JEMS/1678}},
  Published online first.

\bibitem [{HWY20}]{HWY20}
\btxnamefont {X. \btxlastnamefont {Hu}}, \btxnamefont {L. \btxlastnamefont
  {Wu}}\btxandcomma {} \btxandlong {}\ \btxnamefont {R. \btxlastnamefont
  {Yang}}\btxauthorcolon\ \btxjtitlefont {\btxifchangecase {{Morse} index
  theorem of {Lagrangian} systems and stability of brake orbit}{{Morse} index
  theorem of {Lagrangian} systems and stability of brake orbit}}.
\newblock \btxjournalfont {J. Dynam. Differential Equations}, 32(1):61--84,
  2020.
\newblock {\latintext \btxurlfont{https://doi.org/10.1007/s10884-018-9711-x}}.

\bibitem [{Iri15}]{Irie}
\btxnamefont {K. \btxlastnamefont {Irie}}\btxauthorcolon\ \btxjtitlefont
  {\btxifchangecase {Dense existence of periodic {Reeb} orbits and {ECH}
  spectral invariants}{Dense existence of periodic {Reeb} orbits and {ECH}
  spectral invariants}}.
\newblock \btxjournalfont {J. Mod. Dyn.}, 9:357--363, 2015.
\newblock {\latintext \btxurlfont{https://doi.org/10.3934/jmd.2015.9.357}}.

\bibitem [{KK26}]{KimKwonSmith}
\btxnamefont {J. \btxlastnamefont {Kim}} \btxandlong {}\ \btxnamefont {M.
  \btxlastnamefont {Kwon}}\btxauthorcolon\ \btxjtitlefont {\btxifchangecase
  {Volume growth via real {Lagrangians} in {Milnor} fibers of {Brieskorn}
  polynomials}{Volume growth via real {Lagrangians} in {Milnor} fibers of
  {Brieskorn} polynomials}}.
\newblock \btxjournalfont {Israel J. Math.}, 271:851--881, 2026.
\newblock {\latintext \btxurlfont{https://doi.org/10.1007/s11856-025-2798-y}}.

\bibitem [{KKK22}]{KKK}
\btxnamefont {J. \btxlastnamefont {Kim}}, \btxnamefont {S. \btxlastnamefont
  {Kim}}\btxandcomma {} \btxandlong {}\ \btxnamefont {M. \btxlastnamefont
  {Kwon}}\btxauthorcolon\ \btxjtitlefont {\btxifchangecase {Equivariant wrapped
  {Floer} homology and symmetric periodic {Reeb} orbits}{Equivariant wrapped
  {Floer} homology and symmetric periodic {Reeb} orbits}}.
\newblock \btxjournalfont {Ergodic Theory Dynam. Systems}, 42(5):1708--1763,
  2022\ifbtxprintISSN {, \mbox{\btxISSN~\btxISSNfont {0143-3857}}}.
\newblock {\latintext \btxurlfont{https://doi.org/10.1017/etds.2020.144}}.

\bibitem [{LLW25}]{LLW25}
\btxnamefont {X. \btxlastnamefont {Li}}, \btxnamefont {H. \btxlastnamefont
  {Liu}}\btxandcomma {} \btxandlong {}\ \btxnamefont {W. \btxlastnamefont
  {Wang}}\btxauthorcolon\ \btxtitlefont {\btxifchangecase {Two irrationally
  elliptic closed orbits of {Reeb} flows on the boundary of star-shaped domain
  in {$\mathbb{R}^{2n}$}}{Two irrationally elliptic closed orbits of {Reeb}
  flows on the boundary of star-shaped domain in {$\mathbb{R}^{2n}$}}}, 2025.
\newblock \arxivref{2510.06597}.

\bibitem [{LLZ21}]{LLZ21}
\btxnamefont {C. \btxlastnamefont {Liu}}, \btxnamefont {Y. \btxlastnamefont
  {Long}}\btxandcomma {} \btxandlong {}\ \btxnamefont {D. \btxlastnamefont
  {Zhang}}\btxauthorcolon\ \btxjtitlefont {\btxifchangecase {Index iteration
  theory for brake orbit type solutions and applications}{Index iteration
  theory for brake orbit type solutions and applications}}.
\newblock \btxjournalfont {Anal. Theory Appl.}, 37(2):129--156, 2021.
\newblock {\latintext \btxurlfont{https://doi.org/10.4208/ata.2021.pr80.05}}.

\bibitem [{Lon02}]{Long02}
\btxnamefont {Yiming \btxlastnamefont {Long}}\btxauthorcolon\ \btxtitlefont
  {Index Theory for Symplectic Paths with Applications}, \btxvolumelong {}\
  \btxvolumefont {207} \btxofserieslong {}\ \btxtitlefont {Progress in
  Mathematics}.
\newblock \btxpublisherfont {Birkh\"auser}, 2002.
\newblock {\latintext \btxurlfont{https://doi.org/10.1007/978-3-0348-8175-3}}.

\bibitem [{LX26}]{LiuXie}
\btxnamefont {P. \btxlastnamefont {Liu}} \btxandlong {}\ \btxnamefont {D.
  \btxlastnamefont {Xie}}\btxauthorcolon\ \btxtitlefont {\btxifchangecase
  {Multiplicity of brake {Reeb} orbits on real prequantization
  bundles}{Multiplicity of brake {Reeb} orbits on real prequantization
  bundles}}, 2026.
\newblock \arxivref{2610.29917}, v2.

\bibitem [{LZ02}]{LongZhu02}
\btxnamefont {Y. \btxlastnamefont {Long}} \btxandlong {}\ \btxnamefont {C.
  \btxlastnamefont {Zhu}}\btxauthorcolon\ \btxjtitlefont {\btxifchangecase
  {Closed characteristics on compact convex hypersurfaces in
  {$\mathbf{R}^{2n}$}}{Closed characteristics on compact convex hypersurfaces
  in {$\mathbf{R}^{2n}$}}}.
\newblock \btxjournalfont {Ann. of Math. (2)}, 155(2):317--368, 2002.
\newblock {\latintext
  \btxurlfont{https://annals.math.princeton.edu/2002/155-2/p01}}.

\bibitem [{LZ14a}]{LZ}
\btxnamefont {C. \btxlastnamefont {Liu}} \btxandlong {}\ \btxnamefont {D.
  \btxlastnamefont {Zhang}}\btxauthorcolon\ \btxjtitlefont {\btxifchangecase
  {{Iteration theory of $L$-index and multiplicity of brake orbits}}{{Iteration
  theory of $L$-index and multiplicity of brake orbits}}}.
\newblock \btxjournalfont {J. Differential Equations}, 257:1194--1245, 2014.
\newblock {\latintext \btxurlfont{https://doi.org/10.1016/j.jde.2014.05.006}}.

\bibitem [{LZ14b}]{LZEven}
\btxnamefont {C. \btxlastnamefont {Liu}} \btxandlong {}\ \btxnamefont {D.
  \btxlastnamefont {Zhang}}\btxauthorcolon\ \btxjtitlefont {\btxifchangecase
  {Seifert conjecture in the even convex case}{Seifert conjecture in the even
  convex case}}.
\newblock \btxjournalfont {Comm. Pure Appl. Math.}, 67:1563--1604, 2014.
\newblock {\latintext \btxurlfont{https://doi.org/10.1002/cpa.21525}}.

\bibitem [{LZ19}]{LZ19}
\btxnamefont {Z. \btxlastnamefont {Liu}} \btxandlong {}\ \btxnamefont {D.
  \btxlastnamefont {Zhang}}\btxauthorcolon\ \btxjtitlefont {\btxifchangecase
  {Brake orbits on compact symmetric dynamically convex reversible
  hypersurfaces on {$\mathbb{R}^{2n}$}}{Brake orbits on compact symmetric
  dynamically convex reversible hypersurfaces on {$\mathbb{R}^{2n}$}}}.
\newblock \btxjournalfont {Discrete Contin. Dyn. Syst.}, 39(7):4187--4206,
  2019.
\newblock {\latintext \btxurlfont{https://doi.org/10.3934/dcds.2019169}}.

\bibitem [{LZZ06}]{LZZ06}
\btxnamefont {Y. \btxlastnamefont {Long}}, \btxnamefont {D. \btxlastnamefont
  {Zhang}}\btxandcomma {} \btxandlong {}\ \btxnamefont {C. \btxlastnamefont
  {Zhu}}\btxauthorcolon\ \btxjtitlefont {\btxifchangecase {Multiple brake
  orbits in bounded convex symmetric domains}{Multiple brake orbits in bounded
  convex symmetric domains}}.
\newblock \btxjournalfont {Adv. Math.}, 203(2):568--635, 2006.
\newblock {\latintext \btxurlfont{https://doi.org/10.1016/j.aim.2005.05.005}}.

\bibitem [{Maz13}]{Maz}
\btxnamefont {M. \btxlastnamefont {Mazzucchelli}}\btxauthorcolon\
  \btxjtitlefont {\btxifchangecase {{Symplectically degenerate maxima via
  generating functions}}{{Symplectically degenerate maxima via generating
  functions}}}.
\newblock \btxjournalfont {Math. Z.}, 275:715--739, 2013.
\newblock {\latintext \btxurlfont{https://doi.org/10.1007/s00209-013-1157-6}}.

\bibitem [{ML26}]{ML}
\btxnamefont {A. \btxlastnamefont {Moreno}} \btxandlong {}\ \btxnamefont {A.
  \btxlastnamefont {Limoge}}\btxauthorcolon\ \btxjtitlefont {\btxifchangecase
  {{A relative Poincar\'e--Birkhoff theorem}}{{A relative Poincar\'e--Birkhoff
  theorem}}}.
\newblock \btxjournalfont {Bull. Lond. Math. Soc.}, 58:e70426, 2026.
\newblock {\latintext \btxurlfont{https://doi.org/10.1112/blms.70426}}.

\bibitem [{MS17}]{MS17}
\btxnamefont {D. \btxlastnamefont {McDuff}} \btxandlong {}\ \btxnamefont {D.
  \btxlastnamefont {Salamon}}\btxauthorcolon\ \btxtitlefont {{Introduction to
  Symplectic Topology}}.
\newblock \btxpublisherfont {Oxford University Press}, \btxeditionnumlong
  {3}{}, 2017.
\newblock {\latintext
  \btxurlfont{https://doi.org/10.1093/oso/9780198794899.001.0001}}.

\bibitem [{RS93}]{RS}
\btxnamefont {J. \btxlastnamefont {Robbin}} \btxandlong {}\ \btxnamefont {D.
  \btxlastnamefont {Salamon}}\btxauthorcolon\ \btxjtitlefont {\btxifchangecase
  {The {Maslov} index for paths}{The {Maslov} index for paths}}.
\newblock \btxjournalfont {Topology}, 32(4):827--844, 1993\ifbtxprintISSN {,
  \mbox{\btxISSN~\btxISSNfont {0040-9383}}}.
\newblock {\latintext
  \btxurlfont{https://doi.org/10.1016/0040-9383(93)90052-W}}.

\bibitem [{Sei48}]{Seifert48}
\btxnamefont {H. \btxlastnamefont {Seifert}}\btxauthorcolon\ \btxjtitlefont
  {\btxifchangecase {{Periodische Bewegungen mechanischer
  Systeme}}{{Periodische Bewegungen mechanischer Systeme}}}.
\newblock \btxjournalfont {Math. Z.}, 51:197--216, 1948.
\newblock {\latintext \btxurlfont{https://doi.org/10.1007/BF01291002}}.

\bibitem [{Sei00}]{Sei}
\btxnamefont {P. \btxlastnamefont {Seidel}}\btxauthorcolon\ \btxjtitlefont
  {\btxifchangecase {{Graded Lagrangian submanifolds}}{{Graded Lagrangian
  submanifolds}}}.
\newblock \btxjournalfont {Bull. Soc. Math. France}, 128:103--149, 2000.
\newblock {\latintext \btxurlfont{https://doi.org/10.24033/bsmf.2365}}.

\bibitem [{SS10}]{SS}
\btxnamefont {P. \btxlastnamefont {Seidel}} \btxandlong {}\ \btxnamefont {I.
  \btxlastnamefont {Smith}}\btxauthorcolon\ \btxjtitlefont {\btxifchangecase
  {{Localization for involutions in Floer cohomology}}{{Localization for
  involutions in Floer cohomology}}}.
\newblock \btxjournalfont {Geom. Funct. Anal.}, 20:1464--1501, 2010.
\newblock {\latintext \btxurlfont{https://doi.org/10.1007/s00039-010-0099-y}}.

\bibitem [{SZ26}]{SZ26}
\btxnamefont {E. \btxlastnamefont {Shelukhin}} \btxandlong {}\ \btxnamefont {J.
  \btxlastnamefont {Zhang}}\btxauthorcolon\ \btxtitlefont {\btxifchangecase
  {Hyperbolic to infinitely many geodesics on spheres}{Hyperbolic to infinitely
  many geodesics on spheres}}, 2026.
\newblock Preprint, \arxivref{2612.21428}.

\bibitem [{Szu89}]{Szulkin89}
\btxnamefont {A. \btxlastnamefont {Szulkin}}\btxauthorcolon\ \btxjtitlefont
  {\btxifchangecase {An index theory and existence of multiple brake orbits for
  star-shaped {Hamiltonian} systems}{An index theory and existence of multiple
  brake orbits for star-shaped {Hamiltonian} systems}}.
\newblock \btxjournalfont {Math. Ann.}, 283(2):241--255, 1989.
\newblock {\latintext \btxurlfont{https://doi.org/10.1007/BF01446433}}.

\bibitem [{vG88}]{VanGroesen88}
\btxnamefont {E.\btxfnamespacelong W.\btxfnamespacelong C. van \btxlastnamefont
  {Groesen}}\btxauthorcolon\ \btxjtitlefont {\btxifchangecase {Analytical
  mini-max methods for {Hamiltonian} brake orbits of prescribed
  energy}{Analytical mini-max methods for {Hamiltonian} brake orbits of
  prescribed energy}}.
\newblock \btxjournalfont {J. Math. Anal. Appl.}, 132(1):1--12, 1988.
\newblock {\latintext
  \btxurlfont{https://doi.org/10.1016/0022-247X(88)90039-X}}.

\bibitem [{WW10}]{WehrheimWoodward}
\btxnamefont {K. \btxlastnamefont {Wehrheim}} \btxandlong {}\ \btxnamefont
  {C.\btxfnamespacelong T. \btxlastnamefont {Woodward}}\btxauthorcolon\
  \btxjtitlefont {\btxifchangecase {Quilted {Floer} cohomology}{Quilted {Floer}
  cohomology}}.
\newblock \btxjournalfont {Geom. Topol.}, 14:833--902, 2010.
\newblock {\latintext \btxurlfont{https://doi.org/10.2140/gt.2010.14.833}}.

\bibitem [{ZL13}]{ZL13}
\btxnamefont {D. \btxlastnamefont {Zhang}} \btxandlong {}\ \btxnamefont {C.
  \btxlastnamefont {Liu}}\btxauthorcolon\ \btxjtitlefont {\btxifchangecase
  {Multiplicity of brake orbits on compact convex symmetric reversible
  hypersurfaces in {$\mathbb{R}^{2n}$} for {$n\geq4$}}{Multiplicity of brake
  orbits on compact convex symmetric reversible hypersurfaces in
  {$\mathbb{R}^{2n}$} for {$n\geq4$}}}.
\newblock \btxjournalfont {Proc. Lond. Math. Soc.}, 107(1):1--38, 2013.
\newblock {\latintext \btxurlfont{https://doi.org/10.1112/plms/pds077}}.

\bibitem [{ZL14}]{ZL14}
\btxnamefont {D. \btxlastnamefont {Zhang}} \btxandlong {}\ \btxnamefont {C.
  \btxlastnamefont {Liu}}\btxauthorcolon\ \btxjtitlefont {\btxifchangecase
  {Multiple brake orbits on compact convex symmetric reversible hypersurfaces
  in {$\mathbb{R}^{2n}$}}{Multiple brake orbits on compact convex symmetric
  reversible hypersurfaces in {$\mathbb{R}^{2n}$}}}.
\newblock \btxjournalfont {Ann. Inst. H. Poincar\'e C Anal. Non Lin\'eaire},
  31(3):531--554, 2014.
\newblock {\latintext
  \btxurlfont{https://doi.org/10.1016/j.anihpc.2013.03.010}}.

\bibitem [{ZWZ18}]{ZWZ}
\btxnamefont {Y. \btxlastnamefont {Zhou}}, \btxnamefont {L. \btxlastnamefont
  {Wu}}\btxandcomma {} \btxandlong {}\ \btxnamefont {C. \btxlastnamefont
  {Zhu}}\btxauthorcolon\ \btxjtitlefont {\btxifchangecase {The {H\"ormander}
  index in the finite-dimensional case}{The {H\"ormander} index in the
  finite-dimensional case}}.
\newblock \btxjournalfont {Front. Math. China}, 13:725--761, 2018.
\newblock \arxivref{1805.04674}.

\end{thebibliography}
\end{document}